\documentclass[11pt,oneside,reqno]{article}
\usepackage[margin=1.3in]{geometry}
\usepackage[title]{appendix}
\usepackage{titlesec}
\usepackage{amsmath,amsthm,amssymb,color,bm}
\usepackage{mathtools}
\usepackage[authoryear,round]{natbib}
\usepackage{booktabs}
\usepackage{needspace}
\usepackage{doi}

\usepackage{tikz}
\RequirePackage{amsfonts,mathrsfs,dsfont,mathtools,thmtools}
\RequirePackage{hyperref}
\hypersetup{colorlinks=true,citecolor=blue,urlcolor=blue,linkcolor=blue}
\usepackage[capitalize]{cleveref}
\crefformat{singleappendix}{#2Appendix#3}
\Crefformat{singleappendix}{#2Appendix#3}
\RequirePackage{graphicx}

\crefname{equation}{}{}
\crefformat{equation}{\textup{(#2#1#3)}}
\crefrangeformat{equation}{\textup{(#3#1#4)--(#5#2#6)}}
\crefdefaultlabelformat{#2\textup{#1}#3}
\crefname{lemma}{Lemma}{Lemmas}
\crefname{conj}{Conjecture}{Conjectures}
\crefname{page}{p.}{pp.}
\usepackage[normalem]{ulem}

\usepackage{bbm}
\usepackage{enumitem}
\usetikzlibrary{arrows, automata}
\usetikzlibrary{calc}
\usetikzlibrary{positioning}
\usepackage{cancel}

\numberwithin{equation}{section}
\allowdisplaybreaks[4]

\theoremstyle{plain}
\newtheorem{theorem}{Theorem}[section]

\newtheorem{proposition}{Proposition}[section]
\newtheorem{lemma}{Lemma}[section]

\theoremstyle{definition}

\newtheorem{remark}{Remark}[section]

\newtheorem{conj}{Conjecture}[section]

\makeatletter

\newcount\minute
\newcount\hour
\newcount\hourMins
\def\now{%
\minute=\time%
\hour=\time \divide \hour by 60%
\hourMins=\hour \multiply\hourMins by 60%
\advance\minute by -\hourMins%
\zeroPadTwo{\the\hour}:\zeroPadTwo{\the\minute}%
}
\def\zeroPadTwo#1{\ifnum #1<10 0\fi#1}

\renewcommand{\cite}{\citet}

\def\^#1{\ifmmode {\mathaccent"705E #1} \else {\accent94 #1} \fi}
\def\~#1{\ifmmode {\mathaccent"707E #1} \else {\accent"7E #1} \fi}

\edef\-#1{\noexpand\ifmmode {\noexpand\bar{#1}} \noexpand\else \-#1\noexpand\fi}
\def\>#1{\vec{#1}}
\def\.#1{\dot{#1}}

\def\atop{\@@atop}
\def\*#1{\mathscr{#1}}

\renewcommand{\leq}{\leqslant}
\renewcommand{\le}{\leqslant}
\renewcommand{\geq}{\geqslant}
\renewcommand{\ge}{\geqslant}

\newcommand{\ind}{\mathbf 1}

\newcommand{\IP}{\mathbbm{P}}

\newcommand{\Cov}{\mathop{\mathrm{Cov}}}

\newcommand{\E}{\mathbb{E}}
\newcommand{\R}{\mathbb{R}}
\DeclareMathOperator{\tr}{tr}

\newcommand{\IR}{\mathbb{R}}

\def\be#1{\begin{equation*}#1\end{equation*}}
\def\ben#1{\begin{equation}#1\end{equation}}
\def\bes#1{\begin{equation*}\begin{split}#1\end{split}\end{equation*}}
\def\besn#1{\begin{equation}\begin{split}#1\end{split}\end{equation}}

\def\norm#1{\Vert#1\Vert}

\def\abs#1{\vert#1\vert}

\def\mid{\vert}

\def\beqn#1\eeqn{\begin{align}#1\end{align}}
\def\beq#1\eeq{\begin{align*}#1\end{align*}}

\usepackage{latexsym}
\usepackage{amscd}
\usepackage{epsf}

\def\P{{\IP}}

\newcommand{\HS}{\mathrm{HS}}
\newcommand{\op}{\mathrm{op}}

\newcommand{\mcl}[1]{\mathcal{#1}}

\renewcommand\section{\@startsection {section}{1}{\z@}%
{-3.5ex \@plus -1ex \@minus -.2ex}%
{1.3ex \@plus.2ex}%
{\center\small\sc\mathversion{bold}}}

\def\subsection#1{\@startsection {subsection}{2}{0pt}%
{-3.5ex \@plus -1ex \@minus -.2ex}%
{1ex \@plus.2ex}%
{\bf\mathversion{bold}}{#1}}

\def\subsubsection#1{\@startsection{subsubsection}{3}{0pt}%
{\medskipamount}%
{-10pt}%
{\normalsize\itshape}{\kern-2.2ex. #1.}}

\def\blfootnote{\xdef\@thefnmark{}\@footnotetext}

\makeatother

\newcommand{\pathrevisioncolor}{%
  \color{red}\hypersetup{linkcolor=red,citecolor=red,urlcolor=red}}

\makeatletter
\@namedef{path@newbib@PathKMT1975}{}
\@namedef{path@newbib@PathKMT1976}{}
\@namedef{path@newbib@PathChatterjee2012}{}
\@namedef{path@newbib@PathBG2016}{}
\@namedef{path@newbib@PathKrishnapur2020}{}
\let\path@original@bibitem\bibitem
\renewcommand{\bibitem}[2][]{%
  \par
  \ifcsname path@newbib@#2\endcsname
    \pathrevisioncolor
  \else
    \normalcolor\hypersetup{linkcolor=blue,citecolor=blue,urlcolor=blue}%
  \fi
  \path@original@bibitem[#1]{#2}}
\makeatother

\begin{document}
\author{Zhi-Jun Cai and Xiao Fang}
\date{\it The Chinese University of Hong Kong \\[2ex]  }
\title{Third-moment $p$-Wasserstein bounds for self-normalized central limit theorems}
\maketitle
\begin{abstract}
In the (multivariate) central limit theorem for standardized sums, it is known that the optimal $O(n^{-1/2})$ rate in $p$-Wasserstein distance, $p \geq 1$, is attainable if the summands have finite $(p+2)$th moments, which is also necessary in general. In this paper, we show that, for self-normalized sums, finite third moments suffice to attain this rate for every fixed $p \geq 1$. The proof combines an adaptation of recent $p$-Wasserstein bounds for sums of bounded random vectors with a truncation argument and a new $p$-Wasserstein bound for self-normalized sums containing a large Gaussian component. We also discuss connections with Cram\'er-type moderate deviation results, particularly those for Hotelling's $T^2$-statistic.
\end{abstract}

\section{Introduction and main results}

Quantitative central limit theorems (CLTs) in $p$-Wasserstein
distance have attracted considerable interest in recent years,
partly because of their connections with Cram\'er-type moderate
deviations (\cite{komlos1975approximation} and \cite{mason2012quantile}), optimal transport and
functional inequalities (\cite{LeNoPe15}),  and Gaussian couplings and strong
approximations (\cite{cattaneo2025yurinskii}). A fundamental question is
to determine the moment assumptions under which the optimal
$O(n^{-1/2})$ rate can be attained. For standardized sums, classical
results establish this rate under a finite $(p+2)$th absolute moment
assumption which is also necessary in general: see \cite{rio2009upper} and \cite{bobkov2018berry} for the one-dimensional
case and \cite{Bonis2020} and \cite{fang2026sharp} for multivariate extensions.

To illustrate using the one-dimensional setting, let $X_1,\ldots,X_n$ be independent and identically distributed random variables with mean zero and variance one, and let
\[
    W_n=\frac{1}{\sqrt n}\sum_{i=1}^n X_i
    .
\]
For $p\geq 1$, \cite{bobkov2018berry} proved that
\besn{\label{eq:bobkov}
    \mathcal{W}_p(\mathcal{L}(W_n), N(0,1))
    \leq \frac{C_p}{\sqrt n}
          \bigl(\mathbb{E}|X_1|^{p+2}\bigr)^{1/p},
}
where $C_p$ is a constant depending only on $p$.
Here, for two probability measures $\mu$ and $\nu$ on $\mathbb{R}^d$ with finite $p$th moments, their $p$-Wasserstein distance, $p\geq 1$, is defined by
\ben{\label{eq:pWass}
\mcl W_{p}(\mu,\nu) 
:= \inf_{\pi \in \Pi(\mu,\nu)} 
\Biggl( 
\int_{\mathbb{R}^d \times \mathbb{R}^d} 
|x-y|^p \, d\pi(x,y) 
\Biggr)^{1/p},
}
where $\Pi(\mu,\nu)$ denotes the collection of all couplings of $\mu$ and $\nu$ and $|\cdot|$ denotes the Euclidean norm when applied to vectors.
We also write $\mcl W_{p}(X, Y):=\mcl W_{p}(\mcl{L}(X), \mcl{L}(Y))$.
The dependence on the absolute moment in \cref{eq:bobkov} is sharp in general for the $n^{-1/2}$ rate; see \cite[Theorem~5.1]{rio2009upper}.
Thus, the moment order increases with the
Wasserstein order $p$.

In one dimension, self-normalization, a technique used in statistical
inference when the population variance is unknown, is known to reduce
the moment assumptions required for Cram\'er-type moderate deviations [\cite{shao1999cramer,jing2003self}]. Such estimates yield
$p$-Wasserstein bounds through quantile coupling [\cite{mason2012quantile}].
In higher dimensions, similar reductions in moment assumptions have
been established for Hotelling's $T^2$-statistic by
\cite{liu2013cramer} and, in work concurrent with ours, by \cite{jing2026geometric} and \cite{liu2026sharp}. 
These results, however, concern only
the Euclidean norm of the associated random vector and therefore do
not directly imply $p$-Wasserstein bounds for the full vector (the converse direction is possible, see \cref{subsec:cramer}).

These observations naturally raise the question of whether a similar
reduction in moment assumptions is possible for Wasserstein
approximation of the full vector. We show that this is indeed the
case for self-normalized sums, but not for the Studentized vector underlying
Hotelling's $T^2$-statistic (cf. \cref{rem:Hotelling}). More precisely, we obtain the following result.

Let $X_{1},\dots,X_{n}$ be independent random vectors in $\R^{d}$
such that $\E (X_{i})=0$ and $\E\abs{X_{i}}^{3}<\infty$
for all $1\le i\le n$.  Put
\begin{equation}\label{eq:def-Tn}
S_n=\sum_{i=1}^n X_i,\qquad V_n=\sum_{i=1}^nX_iX_i^{\top},\qquad T_n=\bigl(V_n^{\dagger}\bigr)^{1/2}S_n,
\end{equation}
where $\cdot^\top$ denotes the transpose and $V_n^\dagger$ is the Moore--Penrose generalized inverse of $V_n$. Let
\begin{equation}\label{eq:Sigma}
\Sigma_{n}=\sum_{i=1}^n\Cov(X_i)\quad\text{and}\quad \bar{\Sigma}_{n}=\frac{1}{n}\sum_{i=1}^n\Cov(X_i).
\end{equation}
We assume that $\Sigma_{n}\succ0$. Define 
\begin{equation}\label{eq-defi-beta}
\beta=\frac1n\sum_{i=1}^n\E\abs{\bar{\Sigma}_{n}^{-1/2}X_i}^3.
\end{equation}

\begin{theorem}\label{thm:main}
Under the above setting,
for each fixed $1\le p<\infty$, there exist positive constants
$c_{p}$ and $C_{p}$ depending only on $p$ such that
\begin{equation}\label{eq-main-01}
\mathcal{W}_{p}(\mathcal{L}(T_{n}), N(0, I_d))\le C_{p}\frac{\beta}{\sqrt{n}}
+C_{p}\sqrt{n}\exp\Big\{-\frac{c_{p}n}{\beta^{2}}\Big\}
\qquad\text{whenever }\beta\le c_{p}\sqrt{n}.
\end{equation}
\end{theorem}

\begin{remark}\label{rem:badevent}
In fact, the exponentially small remainder term in \cref{eq-main-01} comes from a sup bound on a bad event using $|T_n|\leq\sqrt n$ (cf. the term $I_4$ in \cref{eq-ta-01}). A more precise statement (which is useful for probability approximations) is that, for each fixed $1\leq p<\infty$,
there exist positive constants $c_p$ and $C_p$, depending only on
$p$, such that, whenever $\beta\leq c_p\sqrt n$, one can construct
a copy $T_n^{(p)}$ of $T_n$, a vector $Z_p\sim N(0,I_d)$,
and an event $\mathcal{E}_p$ on a common probability space satisfying
\[
\mathbb P(\mathcal{E}_p^c)
\leq C_p\exp\left\{-\frac{c_p n}{\beta^2}\right\},
\qquad
\left\|(T_n^{(p)}-Z_p)\ind_{\mathcal{E}_p}\right\|_{L^p}
\leq C_p\frac{\beta}{\sqrt n},
\]
where $\|U\|_p=(\E|U|^p)^{1/p}$ denotes the $L^p$-norm of the random vector $U$.
\end{remark}

\begin{remark}\label{rem:Hotelling}
Let $\bar X_n=S_n/n$ and define
\ben{\label{eq:Hotelling}
M_n=\sum_{i=1}^n(X_i-\bar X_n)(X_i-\bar X_n)^\top
    =V_n-\frac{S_nS_n^\top}{n},
\qquad
H_n=(M_n^\dagger)^{1/2}S_n.
}
The Studentized vector is defined to be
$\sqrt{(n-1)/n}\,H_n$. 
The $p$-Wasserstein bound established for the self-normalized vector
$T_n$ in Theorem~\ref{thm:main} need not hold for $H_n$, even when
the observations $X_i$ are bounded.
The reason is that its moments need not exist. To see this in dimension one,
let
\[
X=\varepsilon\bigl(1+e^{-1/U}\bigr),
\]
where $U$ is uniform on $(0,1)$ and $\varepsilon$ is an independent
Rademacher random variable. Then $X$ is centered and bounded. Let $n\geq 2$ and $X_1,\ldots,X_n$ be independent copies of $X$.
For every $t\geq1$, the event
\[
\{\varepsilon_i=1,\ U_i<t^{-1},\ 1\leq i\leq n\}
\]
has probability $(2t)^{-n}$. On this event,
$S_n\geq n$ and $0<M_n\leq ne^{-2t}$, so
$|H_n|\geq\sqrt n\,e^t.$
Consequently, for every $q>0$,
\[
\mathbb E|H_n|^q
\geq n^{q/2}e^{qt}(2t)^{-n}\longrightarrow\infty
\qquad\text{as }t\to\infty.
\] 
Although this obstruction precludes finite $p$-Wasserstein bounds for $H_n$, it does not prevent moderate deviation estimates
for the Euclidean norm; see Remark~\ref{subsec:cramer}.
\end{remark}

\paragraph{Proof strategy.}
The proof of \cref{thm:main} consists of two approximation steps (cf. \cref{prop:Tn-W} and \cref{gs:prop}). \cref{prop:Tn-W} uses standard methods (although in a nontrivial way), while \cref{gs:prop} combines Lindeberg's swapping argument for self-normalized sums containing a large Gaussian component with a transport inequality from \cite{goldfeld2024limit} (see \cref{gs:flux-lemma}), which controls the $p$-Wasserstein distance in terms of the 
dual Sobolev norm
of the difference between the target and Gaussian densities. We explain the proof strategy in more detail below.

First, a truncation
argument decomposes each observation into a bounded component and a
centered remainder $Y_i$, with the latter retaining the large
observations but contributing only a sufficiently small proportion of the total
covariance. Setting
\[
B=\Sigma_n-\sum_{i=1}^n\mathbb E(Y_iY_i^\top),
\]
we first approximate $T_n$ by
\[
W_0=
\left(B+\sum_{i=1}^nY_iY_i^\top\right)^{-1/2}
\left(G+\sum_{i=1}^nY_i\right),
\qquad
G\sim N(0,B),
\]
where $G$ is independent of the remainders. Conditional on the
remainders $Y_i$, the bounded components are independent and centered.
We freeze the empirical quadratic form at its conditional expectation
and apply a $p$-Wasserstein bound for bounded sums (see \cite{fang2023p} and the earlier work by \cite{Bonis2020}) to replace their
sum by a Gaussian vector (cf. \cref{lem:aux-gaussian}). A further covariance comparison yields
$W_0$ (cf. \cref{lem:aux-matrix}). 

Second, we prove a normal approximation bound for \(W_0\), whose numerator contains a large independent Gaussian component and denominator contains the covariance of the Gaussian component. Using Lindeberg's swapping argument, we successively absorb each remaining observation $Y_i$ into this Gaussian component while replacing its quadratic contribution to the denominator by its expectation, obtaining a sequence of intermediate random vectors (cf. \cref{eq-wa-01,eq-wa-02,eq-wa-03}). To apply the transportation inequality in \cref{gs:flux-lemma}, we bound each successive density difference in the dual Sobolev norm (cf. Step 1 of the proof of \cref{gs:prop}). Centering and covariance matching when replacing $Y_i$ with a Gaussian vector cancel the first- and second-order terms in the differences, leaving two remainder terms to be estimated (cf. \cref{eq-wa-24}). 
The self-normalized exponential moment bound in \cref{lem:aux-remainder} yields the third-moment bound for each Lindeberg replacement in Step 2 of the proof of \cref{gs:prop}. Finally, the triangle inequality for the dual Sobolev norm and \cref{gs:flux-lemma} yield the \(p\)-Wasserstein bound (cf. \cref{eq-wa-05,eq-wa-05a}).

\medskip

It is possible to make the dependence on $p$ in \cref{thm:main} explicit by refining its proof.
Preliminary arguments\footnote{https://github.com/Zhi-Jun-Cai/self-normalized-gaussian-bounds} indicate the linear growth in $p$, which we formulate as a conjecture below. The bound is stated in a form similar to that in \cref{rem:badevent} to facilitate its application to Cram\'er-type moderate deviations below.
\begin{conj}
\label{conj:linear-p}
Under the assumptions of \cref{thm:main}, there exist absolute constants
$C, c>0$ such that, for each $1\le p\le cn/\beta^2$,
one can couple a copy $T_n^{(p)}$ of the original vector $T_n$
with $Z_p\sim N(0,I_d)$ and find an event $\mathcal E_p$ satisfying
\begin{align}
    1-\mathbb P(\mathcal E_p)
       &\leq  C\exp\{-cn/\beta^2\},
       \label{eq:conj-bad}\\
    \bigl\|\,(T_n^{(p)}-Z_p)\ind_{\mathcal E_p}\bigr\|_{L^p}
       &\le C p\beta/\sqrt{n}.
       \label{eq:conj-linear-p}
\end{align}
\end{conj}


\begin{remark}[Connection to Cram\'er-type moderate deviation results]\label{subsec:cramer}
\cite{fang2023p} developed an approach to translate $p$-Wasserstein bounds into relative error bounds for comparing probabilities outside general shapes in $\IR^d$, provided Mills ratio bounds are available for that shape. Applying the approach to centered balls in $\IR^d$ and assuming Conjecture~\ref{conj:linear-p}, we deduce in \cref{sec:moderateproof} that there exist positive absolute constants $C,c$ such that, for every $d\ge1$ and $x\ge0$ satisfying
$\beta(1+x)^3/\sqrt{n}\le c$,
\begin{equation}\label{eq:ball-md}
    \left|
        \frac{\mathbb P(|T_n|>x)}
             {\mathbb P(|Z|>x)}-1
    \right|
    \le \frac{C\beta}{\sqrt{n}}(1+x)
       \left\{\log\left(\frac{e\sqrt{n}}{\beta}\right)+(1+x)^2\right\},
\end{equation}
where $Z\sim N(0, I_d)$.
The same bound holds for Hotelling's $T^2$-statistic due to the relation $|H_n|^2=|T_n|^2/(1-|T_n|^2/n)$ on the event $\{M_n\succ 0\}$ (cf. \cref{eq:Hotelling}).
This recovers the range of \cite{liu2026sharp} for the left-hand side of \cref{eq:ball-md} to vanish and supplements the explicit dimensional dependence (they assumed fixed dimension instead). On the other hand, we have an additional logarithmic term in \cref{eq:ball-md}. Preliminary arguments\footnote{https://github.com/Zhi-Jun-Cai/self-normalized-gaussian-bounds} indicate that the additional logarithmic term in \cref{eq:ball-md} can be removed by a separately proved absolute error bound.
\end{remark}

\begin{remark}
A direct analysis of centered-ball probabilities may yield sharper
dependence on both $n$ and $d$ under a finite fourth-moment
assumption. In particular, it would be interesting to investigate
whether the methods developed for quadratic forms and Gaussian
approximation on centered balls
\citep{fang2023cramer,fang2024large,naumov2026effective}
can be adapted to the present self-normalized setting.
We leave this question for future work.
\end{remark}

\paragraph{Organization.} The remainder of the paper is organized as follows. In \cref{sec:2},
we derive \cref{thm:main} from \cref{prop:Tn-W,gs:prop}, which we
prove in \cref{sec:3}. In \cref{sec:moderateproof}, we derive the
Cram\'er-type moderate deviation bound \eqref{eq:ball-md} from
\cref{conj:linear-p}. The \cref{app:lemma3.5} contains the proof
of \cref{lem:aux-multiplier}.

\paragraph{Notation.} Throughout this paper, we use the following notation. 
For a matrix $A$, we write
$\norm{A}_{\HS}$ and $\norm{A}_{\op}$
for its Hilbert--Schmidt and operator norms, respectively. We generally use $C$ to denote positive absolute constants (except in the proof of \cref{lem:aux-multiplier} in the \cref{app:lemma3.5}) and $C_p$ to denote positive constants which depend only on $p$ (similarly for other subscripts). Their values may vary from line to line. For clarity, we will recall this convention a few times below.

\paragraph{Statement of AI use.}  The authors formulated the research problem and conjectured the main result. The proof was discovered with the help of GPT 6 Pro. The authors refined the arguments and verified the proofs presented
in the final manuscript. They take full responsibility for the mathematical content of the
paper.

\paragraph{Acknowledgements.} Fang X. was partially supported by Hong Kong RGC GRF 14304822, 14303423, 14302124, 14304125 and a CUHK direct grant.

\section{Proof of \cref{thm:main}}\label{sec:2}

It suffices to consider $p\ge2$, since
$\mathcal{W}_{p}\le \mathcal{W}_{2}$ for $1\le p<2$.
We first perform a truncation.
Let
\[
\mathcal{I}
=\bigl\{1\le i\le n:
\P(\abs{\bar{\Sigma}_{n}^{-1/2}X_{i}}\le128p\beta)
\ge1/2\bigr\}.
\]
For $i\in\mathcal{I}$, define
\[
Y_{i}=
\begin{cases}
\E\bigl(X_{i}\mid
\abs{\bar{\Sigma}_{n}^{-1/2}X_{i}}\le 128p\beta\bigr),
& \abs{\bar{\Sigma}_{n}^{-1/2}X_{i}}\le 128p\beta,\\
X_{i}, & \abs{\bar{\Sigma}_{n}^{-1/2}X_{i}}>128p\beta.
\end{cases}
\]
For $i\notin\mathcal I$, set $Y_i=X_i$.

Truncation is a commonly employed technique in handling self-normalized sums. For example, a related truncation argument was used by \cite[Section~3]{hall2004exact}, who retained an extreme
observation in both the numerator and the
quadratic normalization while approximating the truncated sum conditionally by a Gaussian.
Here the conditional-mean replacement is chosen to ensure
that the bounded components remain centered after
conditioning on all the remainders.
Indeed, it follows from the definition that
\ben{\label{eq:conditionalcenter}
\E(X_i \mid Y_i)=Y_i.
}
Consequently, conditional on $(Y_1,\ldots,Y_n)$, the vectors
$X_i-Y_i$ are independent and centered, allowing their sum
to be approximated by a Gaussian vector in the proof of
\cref{prop:Tn-W}.
From $\E X_i=0$ and \cref{eq:conditionalcenter}, we have $\E Y_i=0$.

The cutoff $128p\beta$ is chosen so that \eqref{eq-tt-03}
below gives
$\sum_{i=1}^n\mathbb E|\Sigma_n^{-1/2}Y_i|^2\le1/(64p)$,
as required by the condition \cref{eq-ww-02} of \cref{gs:prop}.
Indeed, for $i\notin \mathcal I$, we have $\P(\abs{\bar{\Sigma}_{n}^{-1/2}X_{i}}\le128p\beta)<1/2$, $Y_{i}=X_{i}$, and hence
\begin{align}\label{eq-tt-01}
\begin{aligned}
  \E\abs{&\bar{\Sigma}_{n}^{-1/2}Y_{i}}^{2}
=\E\abs{\bar{\Sigma}_{n}^{-1/2}X_{i}}^{2}\\
&\le (128p\beta)^{2}
\P(\abs{\bar{\Sigma}_{n}^{-1/2}X_{i}}\le128p\beta)
+\E\bigl[
\abs{\bar{\Sigma}_{n}^{-1/2}X_{i}}^{2}
\ind_{\{\abs{\bar{\Sigma}_{n}^{-1/2}X_{i}}>128p\beta\}}
\bigr]\\
&\le 2\E\bigl[
\abs{\bar{\Sigma}_{n}^{-1/2}X_{i}}^{2}
\ind_{\{\abs{\bar{\Sigma}_{n}^{-1/2}X_{i}}>128p\beta\}}
\bigr],  
\end{aligned}
\end{align}
where we used
$\P(\abs{\bar{\Sigma}_{n}^{-1/2}X_{i}}\le128p\beta)<1/2$ in the last inequality. 
For $i\in \mathcal I$,
from $\P(\abs{\bar{\Sigma}_{n}^{-1/2}X_{i}}\le128p\beta)\ge1/2$
and $\E [X_{i}]=0$, we obtain
\begin{align}\label{eq-tt-02}
\begin{aligned}
  &\E\abs{\bar{\Sigma}_{n}^{-1/2}Y_{i}}^{2}\\
&\quad=\P(\abs{\bar{\Sigma}_{n}^{-1/2}X_{i}}\le128p\beta)
\abs{\E(\bar{\Sigma}_{n}^{-1/2}X_{i}\mid
\abs{\bar{\Sigma}_{n}^{-1/2}X_{i}}\le128p\beta)}^{2}\\
&\quad\quad+\E\bigl[
\abs{\bar{\Sigma}_{n}^{-1/2}X_{i}}^{2}
\ind_{\{\abs{\bar{\Sigma}_{n}^{-1/2}X_{i}}>128p\beta\}}
\bigr]\\
&\quad=\frac{
\abs{\E\bigl[
\bar{\Sigma}_{n}^{-1/2}X_{i}
\ind_{\{\abs{\bar{\Sigma}_{n}^{-1/2}X_{i}}>128p\beta\}}
\bigr]}^{2}
}{
\P(\abs{\bar{\Sigma}_{n}^{-1/2}X_{i}}\le128p\beta)
}+\E\bigl[
\abs{\bar{\Sigma}_{n}^{-1/2}X_{i}}^{2}
\ind_{\{\abs{\bar{\Sigma}_{n}^{-1/2}X_{i}}>128p\beta\}}
\bigr]\\
&\quad\le
\bigg(
1+\frac{
\P(\abs{\bar{\Sigma}_{n}^{-1/2}X_{i}}>128p\beta)
}{
\P(\abs{\bar{\Sigma}_{n}^{-1/2}X_{i}}\le128p\beta)
}
\bigg)
\E\bigl[
\abs{\bar{\Sigma}_{n}^{-1/2}X_{i}}^{2}
\ind_{\{\abs{\bar{\Sigma}_{n}^{-1/2}X_{i}}>128p\beta\}}
\bigr]\\
&\quad\le 2\E\bigl[
\abs{\bar{\Sigma}_{n}^{-1/2}X_{i}}^{2}
\ind_{\{\abs{\bar{\Sigma}_{n}^{-1/2}X_{i}}>128p\beta\}}
\bigr].  
\end{aligned}
\end{align}
Combining \eqref{eq-tt-01} and \eqref{eq-tt-02}, we have
\begin{align}\label{eq-tt-03}
  \sum_{i=1}^{n}
\E\abs{\Sigma_{n}^{-1/2}Y_{i}}^{2}
\le \frac{2}{n}\sum_{i=1}^{n}\E\bigl[
\abs{\bar{\Sigma}_{n}^{-1/2}X_{i}}^{2}
\ind_{\{\abs{\bar{\Sigma}_{n}^{-1/2}X_{i}}>128p\beta\}}
\bigr]\leq \frac{2\beta}{128p\beta}
=\frac{1}{64p}.  
\end{align}
Put
\[
B=\Sigma_{n}-\sum_{i=1}^{n}\E Y_{i}Y_{i}^{\top}.
\]
It follows from \eqref{eq-tt-03} that
\[
\Bigl(1-\frac{1}{64p}\Bigr)\Sigma_{n}
\preceq B\preceq\Sigma_{n}.
\]
Let $G\sim N(0,B)$ be independent of
$Y_{1},\dots,Y_{n}$, and define
\begin{equation}\label{eq:def-W}
W_{0}=
\Bigl(B+\sum_{i=1}^{n}Y_{i}Y_{i}^{\top}\Bigr)^{-1/2}
\Bigl(G+\sum_{i=1}^{n}Y_{i}\Bigr).
\end{equation}
By the triangle inequality, we have
\begin{align}\label{eq-we-01}
    \mathcal{W}_{p}(T_{n},Z)\leq \mathcal{W}_{p}(T_{n},W_{0})+\mathcal{W}_{p}(W_{0},Z),\quad Z\sim N(0, I_d).
\end{align}
The following proposition provides an upper bound for $\mathcal{W}_{p}(T_{n},W_{0}).$
\begin{proposition}\label{prop:Tn-W}
Let $p\geq 2$, and let $Y_{1},\dots,Y_{n}$ and $W_{0}$
be constructed as above.
Then,
there exist positive constants $c_{p}$ and $C_{p}$ depending only
on $p$ such that
\begin{equation}\label{eq:Tn-W}
\mathcal{W}_{p}(T_{n},W_{0})
\le C_{p}\frac{\beta}{\sqrt{n}}
+C_{p}\sqrt{n}\exp\{-c_{p}n/\beta^{2}\}
\end{equation}
whenever $\beta\le c_{p}\sqrt{n}$.
\end{proposition}

We will use the following proposition to obtain an upper bound for $\mathcal{W}_{p}(W_{0},Z)$.
\begin{proposition}\label{gs:prop}
Let $p\ge2$, and let $\eta_{1},\dots,\eta_{n}$ be independent
centered random vectors in $\R^{d}$. Put
\begin{equation}\label{eq-ww-01}
\Gamma_{i}=\operatorname{Cov}(\eta_{i}),\qquad
\Theta=\sum_{i=1}^{n}\Gamma_{i},\qquad
D=I_{d}-\Theta,\qquad
\gamma=\sum_{i=1}^{n}\E\abs{\eta_{i}}^{3}.
\end{equation}
Assume that
\begin{equation}\label{eq-ww-02}
\operatorname{tr}\Theta\le\frac{1}{64p},
\qquad \gamma<\infty.
\end{equation}
Let $Z_{0}\sim N(0,I_{d})$ be independent of
$\eta_{1},\dots,\eta_{n}$.
For every deterministic invertible matrix
$A\in\R^{d\times d}$, define
\begin{equation}\label{eq-ww-03}
W_{A}
=F\Bigl(A,D+\sum_{i=1}^{n}\eta_{i}\eta_{i}^{\top}\Bigr)
\Bigl(D^{1/2}Z_{0}+\sum_{i=1}^{n}\eta_{i}\Bigr),
\end{equation}
where
\ben{\label{eq:FAQ}
F(A,Q)=(AQA^{\top})^{-1/2}A.
}
Then, for $Z\sim N(0,I_{d})$,
\begin{equation}\label{eq-ww-04}
\sup_{\substack{A\in\R^{d\times d}\\ \det A\ne0}}
\mathcal{W}_{p}(W_{A},Z)
\le C_{p}\gamma,
\end{equation}
where $C_{p}>0$ is a constant depending only on $p$.
\end{proposition}

To apply \cref{gs:prop},
let 
\[
\eta_{i}=\Sigma_{n}^{-1/2}Y_{i},
\qquad
D=\Sigma_{n}^{-1/2}B\Sigma_{n}^{-1/2},
\qquad
A=\Sigma_n^{1/2}.
\]
The random vectors $\eta_{1},\dots,\eta_{n}$
are independent and centered.
By the definition of $D$, \eqref{eq-tt-03},
and conditional Jensen's inequality, we have
\begin{equation}\label{eq-wz-01}
\begin{aligned}
D
&=I_{d}-\sum_{i=1}^{n}\operatorname{Cov}(\eta_{i}),\\
\operatorname{tr}\Bigl(
\sum_{i=1}^{n}\operatorname{Cov}(\eta_{i})
\Bigr)
&=\sum_{i=1}^{n}\E\abs{\eta_{i}}^{2}
\le\frac{1}{64p},\\
\sum_{i=1}^{n}\E\abs{\eta_{i}}^{3}
&\le
\sum_{i=1}^{n}
\E\abs{\Sigma_{n}^{-1/2}X_{i}}^{3}
=\frac{\beta}{\sqrt{n}}.
\end{aligned}
\end{equation}
Let $Z_{0}\sim N(0,I_{d})$ be independent of
$Y_{1},\dots,Y_{n}$.
Since $\Sigma_{n}^{1/2}D\Sigma_{n}^{1/2}=B$,
the random vector $\Sigma_{n}^{1/2}D^{1/2}Z_{0}$
has distribution $N(0,B)$.
Moreover,
\[
\Sigma_{n}^{1/2}
\Bigl(D+\sum_{i=1}^{n}\eta_{i}\eta_{i}^{\top}\Bigr)
\Sigma_{n}^{1/2}
=
B+\sum_{i=1}^{n}Y_{i}Y_{i}^{\top}.
\]
Thus, by \eqref{eq:def-W} and \eqref{eq:FAQ},
we obtain
\begin{equation}\label{eq-wz-02}
\begin{aligned}
W_{0}
&\overset{\mathrm{d}}{=}
\Bigl(B+\sum_{i=1}^{n}Y_{i}Y_{i}^{\top}\Bigr)^{-1/2}
\Sigma_{n}^{1/2}
\Bigl(D^{1/2}Z_{0}+\sum_{i=1}^{n}\eta_{i}\Bigr)\\
&=
F\Bigl(
\Sigma_{n}^{1/2},
D+\sum_{i=1}^{n}\eta_{i}\eta_{i}^{\top}
\Bigr)
\Bigl(D^{1/2}Z_{0}+\sum_{i=1}^{n}\eta_{i}\Bigr).
\end{aligned}
\end{equation}
Applying Proposition~\ref{gs:prop} and using \eqref{eq-wz-01}
and \eqref{eq-wz-02}, we obtain
\begin{equation}\label{eq-wz-03}
\mathcal{W}_{p}(W_{0},Z)
\le C_p\sum_{i=1}^n\E\abs{\eta_i}^3
\le C_p\frac{\beta}{\sqrt n}.
\end{equation} Combining \eqref{eq-we-01}, \cref{prop:Tn-W} and \eqref{eq-wz-03}, we complete the proof of Theorem \ref{thm:main}.

\section{Proofs of Propositions \ref{prop:Tn-W} and \ref{gs:prop}}\label{sec:3}
\subsection{Proof of Proposition \ref{prop:Tn-W}}

To prove \cref{prop:Tn-W}, we first establish several preliminary lemmas.
The following Rosenthal-type moment inequality and Bernstein-type
tail bound follow from Theorems~4.1 and~3.4 of
\cite{Pinelis94}, respectively.
\begin{lemma}\label{lem:aux-concentration}
Let $X_{1},\dots,X_{n}$ be independent centered random variables
taking values in a real separable Hilbert space with norm $\abs{\cdot}$.
Suppose that $\abs{X_{i}}\le a$ almost surely for all
$1\le i\le n$, where $a>0$.
Then there exist absolute constants $C,c>0$ such that,
for every $q\ge2$,
\[
\Bigl\|\sum_{i=1}^{n}X_{i}\Bigr\|_{q}
\le C\Bigl\{
\Bigl(q\sum_{i=1}^{n}\E\abs{X_{i}}^{2}\Bigr)^{1/2}
+qa
\Bigr\},
\]
and, for every $t>0$,
\[
\P\Bigl(\Bigl|\sum_{i=1}^{n}X_{i}\Bigr|>t\Bigr)
\le C\exp\Bigl\{
-\frac{ct^{2}}{\sum_{i=1}^{n}\E\abs{X_{i}}^{2}+at}
\Bigr\},
\]
where $\|X\|_q:=(\E|X|^q)^{1/q}$.
\end{lemma}

The following lemma, which essentially follows from \cite{fang2023p}, gives a bound on the $p$-Wasserstein distance
between a sum of independent bounded random vectors and a standard
Gaussian vector.
\begin{lemma}
\label{lem:aux-gaussian}
Let $X_{1},\dots,X_{n}$ be independent centered random vectors
in $\R^{d}$ satisfying
\[
\sum_{i=1}^{n}\operatorname{Cov}(X_{i})=I_{d},
\qquad
\abs{X_{i}}\le a\quad\text{almost surely}
\]
for some $a>0$.
Let $Z\sim N(0,I_{d})$.
Then, for every $p\ge2$,
\[
\mathcal{W}_{p}\Bigl(\sum_{i=1}^{n}X_{i},Z\Bigr)
\le C_{p}\Bigl\{
\sum_{i=1}^{n}\E\abs{X_{i}}^{3}
+\Bigl(\sum_{i=1}^{n}\E\abs{X_{i}}^{4}\Bigr)^{1/2}
+a^{2}
\Bigr\},
\]
where $C_{p}>0$ is a constant depending only on $p$.
\end{lemma}
\begin{proof}
Let $(X_{1}^{\prime},\dots,X_{n}^{\prime})$ be an
independent copy of $(X_{1},\dots,X_{n})$.
 Put
\[
W=\sum_{i=1}^{n}X_{i},\qquad
\Delta_{i}=X_{i}^{\prime}-X_{i},\qquad
\mathscr{F}=\sigma(X_{1},\dots,X_{n}).
\]
Let $I$ be uniform on $\{1,\dots,n\}$ and independent of all these
variables, and set $W^{\prime}=W-X_{I}+X_{I}^{\prime}$.
Then $(W,W^{\prime})$ is an exchangeable pair satisfying
\[
\E(W^{\prime}-W\mid\mathscr{F})=-\frac{1}{n}W.
\]
For a matrix $M$, write
\be{
\norm{M}_{p,\HS}:= \big\|\|M\|_{\HS}\big\|_p.
}
Applying \cite[Theorem~2.1]{fang2023p}, we have
\begin{equation}\label{eq-aa-02}
\mathcal{W}_{p}(W,Z)
\le C\int_{0}^{\infty}e^{-t}
\Bigl\{
\norm{R_{t}}_{p}
+\frac{\norm{M}_{p,\HS}}{\eta_{t}}
+\frac{\norm{N_{t}}_{p,\HS}}{\eta_{t}^{3}}
\Bigr\}\,\mathrm{d}t,
\end{equation}
where, for $t>0$, $\eta_{t}=\sqrt{(e^{2t}-1)/p},$
\begin{align*}
    R_{t}&=\E\Bigl(
\sum_{i=1}^{n}\Delta_{i}
\ind_{\{\abs{\Delta_{i}}>\eta_{t}\}}
\Bigm|\mathscr{F}\Bigr)
,\qquad
M=\frac{1}{2}\sum_{i=1}^{n}
\bigl\{X_{i}X_{i}^{\top}-\operatorname{Cov}(X_{i})\bigr\},\\
N_{t}&=\E\Bigl(
\sum_{i=1}^{n}\Delta_{i}\Delta_{i}^{\top}\abs{\Delta_{i}}^{2}
\ind_{\{\abs{\Delta_{i}}\le\eta_{t}\}}
\Bigm|\mathscr{F}\Bigr).
\end{align*}
 We estimate the three terms in
\eqref{eq-aa-02} separately. 
For every $u>0$, the random vectors
$\Delta_{i}\ind_{\{\abs{\Delta_{i}}>u\}}$ are independent and
centered, since each $\Delta_{i}$ has a symmetric distribution.
Moreover, we have
\[
\abs{\Delta_{i}}\ind_{\{\abs{\Delta_{i}}>u\}}
\le\frac{\abs{\Delta_{i}}^{2}}{u}
\le\frac{4a^{2}}{u}
\]
and
\begin{align}\label{eq-aa-03}
  \sum_{i=1}^{n}\E\bigl[
\abs{\Delta_{i}}^{2}\ind_{\{\abs{\Delta_{i}}>u\}}
\bigr]
\le\frac{1}{u^{2}}\sum_{i=1}^{n}\E\abs{\Delta_{i}}^{4}
\le\frac{C}{u^{2}}\sum_{i=1}^{n}\E|X_{i}|^{4}.  
\end{align}
Thus, applying conditional Jensen's inequality and 
Lemma~\ref{lem:aux-concentration} with $q=p$, and then using \eqref{eq-aa-03}, we have
\begin{equation}\label{eq-aa-04}
\norm{R_{t}}_{p}\leq  \Bigl\|
\sum_{i=1}^{n}\{\Delta_{i}
\ind_{\{\abs{\Delta_{i}}>\eta_{t}\}}
\}\Bigr\|_{p}
\le C_{p}\eta_{t}^{-1}\Big(\Big(\sum_{i=1}^{n}\E|X_{i}|^{4}\Big)^{1/2}+a^{2}\Big).
\end{equation}
Note that
\[
\sum_{i=1}^{n}\E\norm{
X_{i}X_{i}^{\top}-\operatorname{Cov}(X_{i})
}_{\HS}^{2}\leq\sum_{i=1}^{n}\E\norm{
X_{i}X_{i}^{\top}}_{\HS}^{2}  \le \sum_{i=1}^{n}\E|X_{i}|^{4},
\quad
\norm{X_{i}X_{i}^{\top}-\operatorname{Cov}(X_{i})}_{\HS}
\le2a^{2}.
\]
Applying Lemma~\ref{lem:aux-concentration} in the space of matrices
with the Hilbert--Schmidt norm yields
\begin{equation}\label{eq-aa-05}
\norm{M}_{p,\HS}\le C_{p}\Big(\Big(\sum_{i=1}^{n}\E|X_{i}|^{4}\Big)^{1/2}+a^{2}\Big).
\end{equation}

To estimate $N_{t}$, for $u>0$ define
\[
\Psi_{i}(u)=\Delta_{i}\Delta_{i}^{\top}\abs{\Delta_{i}}^{2}
\ind_{\{\abs{\Delta_{i}}\le u\}}.
\]
Since $\abs{\Delta_{i}}\le2a$, we have
\begin{align*}
\sum_{i=1}^{n}\E\norm{
\Psi_{i}(u)-\E\Psi_{i}(u)
}_{\HS}^{2}
&\le\sum_{i=1}^{n}\E\bigl[
\abs{\Delta_{i}}^{8}\ind_{\{\abs{\Delta_{i}}\le u\}}
\bigr]
\le Cu^{4}\sum_{i=1}^{n}\E|X_{i}|^{4},\\
\norm{\Psi_{i}(u)-\E\Psi_{i}(u)}_{\HS}
&\le8u^{2}a^{2}.
\end{align*}
By conditional Jensen's inequality and 
Lemma~\ref{lem:aux-concentration}, we have
\begin{align}\label{eq-aa-06}
\begin{aligned}
  \norm{N_{t}}_{p,\HS}
&\le
\Bigl\|\sum_{i=1}^{n}
\bigl\{\Psi_{i}(\eta_{t})-\E\Psi_{i}(\eta_{t})\bigr\}
\Bigr\|_{p,\HS}
+\Bigl\|\sum_{i=1}^{n}\E\Psi_{i}(\eta_{t})\Bigr\|_{\HS}\\
&\le C_{p}\eta_{t}^{2}\Big(\Big(\sum_{i=1}^{n}\E|X_{i}|^{4}\Big)^{1/2}+a^{2}\Big)
+\sum_{i=1}^{n}\E\bigl[
\abs{\Delta_{i}}^{4}
\ind_{\{\abs{\Delta_{i}}\le\eta_{t}\}}\bigr].  
\end{aligned}
\end{align}
For every $y>0$, the change of variables $u=\eta_{t}$ gives
\[
\int_{0}^{\infty}\frac{e^{-t}}{\eta_{t}^{3}}
\ind_{\{y\le\eta_{t}\}}\,\mathrm{d}t
=\int_{y}^{\infty}\frac{p}{u^{2}(1+pu^{2})^{3/2}}\,\mathrm{d}u
\le\frac{p}{y}.
\]
Hence, by Tonelli's theorem,
\begin{align}\label{eq-aa-07}
&\int_{0}^{\infty}\frac{e^{-t}}{\eta_{t}^{3}}
\sum_{i=1}^{n}\E\bigl[
\abs{\Delta_{i}}^{4}
\ind_{\{\abs{\Delta_{i}}\le\eta_{t}\}}\bigr]
\,\mathrm{d}t\le p\sum_{i=1}^{n}\E\abs{\Delta_{i}}^{3}
\le8p\sum_{i=1}^{n}\E\abs{X_{i}}^{3}.
\end{align}
Finally, the change of variables $u=\eta_{t}$ gives
\[
\int_{0}^{\infty}\frac{e^{-t}}{\eta_{t}}\,\mathrm{d}t
=\int_{0}^{\infty}\frac{p}{(1+pu^{2})^{3/2}}\,\mathrm{d}u
=\sqrt{p}.
\]
Substituting  \eqref{eq-aa-04}, \eqref{eq-aa-05}, \eqref{eq-aa-06} and \eqref{eq-aa-07} into
\eqref{eq-aa-02}, and using $\int_{0}^{\infty}\eta_{t}^{-1}e^{-t}\,\mathrm{d}t\leq \sqrt{p}$, we obtain
\[
\mathcal{W}_{p}(W,Z)
\le C_{p}\Bigl\{
\sum_{i=1}^{n}\E\abs{X_{i}}^{3}
+\Bigl(\sum_{i=1}^{n}\E\abs{X_{i}}^{4}\Bigr)^{1/2}
+a^{2}
\Bigr\}.
\]
This proves the lemma.
\end{proof}

Recall that 
\begin{equation}\label{eq:aux-FA}
F(A,Q)=(AQA^{\top})^{-1/2}A,
\end{equation}
where $A\in\R^{d\times d}$ is an  invertible matrix  and $Q\in\R^{d\times d}$ is a symmetric
positive definite matrix. 
The following lemma provides bounds for the derivatives
and perturbations of $F(A,Q)$, together with a bound
for matrix square roots. These bounds will be used to control the errors arising
from replacing random matrix terms in the normalization
by their conditional or unconditional expectations;
see the estimates of $I_1$ and $I_3$ in the proof of
\cref{prop:Tn-W}, particularly \eqref{eq-ta-02}
and \eqref{eq-tc-03}. It will also be used in the proof of \cref{lem:aux-multiplier}.

We write $\mathrm D_Q$ for differentiation with respect to the
symmetric matrix argument $Q$, with $A$ held fixed. For symmetric $H_1,\ldots,H_j$, the brackets indicate the directions
in which the derivative is evaluated:
\[
\mathrm D_Q^j F(A,Q)[H_1,\ldots,H_j]
=
\left.
\frac{\partial^j}{\partial t_1\cdots\partial t_j}
F\bigl(A,Q+t_1H_1+\cdots+t_jH_j\bigr)
\right|_{t_1=\cdots=t_j=0}.
\]

\begin{lemma}\label{lem:aux-matrix}
Let $A\in\R^{d\times d}$ be invertible and let $a>0$.
Then the following statements hold.

\begin{enumerate}
\item[(i)]
If $Q\succeq aI_{d}$, then, for every integer $j\ge1$
and symmetric matrices $H_{1},\dots,H_{j}$, we have
\begin{equation}\label{eq-ac-01}
\Bigl\|
\mathrm{D}_{Q}^{j}F(A,Q)[H_{1},\dots,H_{j}]
F(A,Q)^{-1}
\Bigr\|_{\HS}
\le C_{j}a^{-j}
\prod_{\ell=1}^{j}\norm{H_{\ell}}_{\HS},
\end{equation}
and
\begin{equation}\label{eq-ac-02}
\Bigl\|
\mathrm{D}_{Q}^{j}\bigl(F(A,Q)^{-1}\bigr)
[H_{1},\dots,H_{j}]
\Bigr\|_{\HS}
\le C_{j}a^{-j}\norm{Q}_{\op}^{1/2}
\prod_{\ell=1}^{j}\norm{H_{\ell}}_{\HS},
\end{equation}
where 
$C_{j}>0$ is a constant depending only on $j$.
\item[(ii)]
If $Q_{0}\succeq aI_{d}$ and $Q$ is symmetric with
$\norm{Q-Q_{0}}_{\op}\le a/2$, then
\begin{equation}\label{eq-ac-03}
\big\|
\bigl\{F(A,Q)-F(A,Q_{0})\bigr\}Q_{0}^{1/2}
\big\|_{\HS}
\le C_{a}\norm{Q-Q_{0}}_{\HS}.
\end{equation}
Consequently, for every $x\in\R^{d}$,
\begin{equation}\label{eq-ac-04}
\big|\bigl\{F(A,Q)-F(A,Q_{0})\bigr\}x\big|
\le C_{a}\norm{Q-Q_{0}}_{\HS}
\big|Q_{0}^{-1/2}x\big|,
\end{equation}
where $C_{a}>0$ is a constant depending only on $a$.
\item[(iii)]
If $P,Q\succeq aI_{d}$, then
\begin{equation}\label{eq-ac-05}
\norm{P^{1/2}-Q^{1/2}}_{\HS}
\le\frac{1}{2\sqrt{a}}\norm{P-Q}_{\HS}.
\end{equation}
\end{enumerate}
\end{lemma}
\begin{proof}
It follows from the definition of $F(A,Q)$ that
\begin{equation}\label{eq-ac-06}
F(A,Q)QF(A,Q)^{\top}=I_{d},\qquad
F(A,Q)^{\top}F(A,Q)=Q^{-1}.
\end{equation}
Since matrix square roots and inverses are smooth on positive
definite matrices, both $F(A,Q)$ and $F(A,Q)^{-1}$
are smooth in $Q$.

\medskip
\noindent
{\it (i).}
We first consider the case $H_{1}=\cdots=H_{j}=H$. For convenience,
put
\[
M=(AQA^{\top})^{1/2},\qquad N_{0}=I_{d},
\]
and, for every integer $\ell\ge1$, define
\[
N_{\ell}
=\mathrm{D}_{Q}^{\ell}F(A,Q)[H,\dots,H]F(A,Q)^{-1}.
\]
We will prove the desired upper bound on $\norm{N_\ell}_{\HS}$ by induction and the recursive representation \cref{eq-ac-07} below.

Write $G(t)=F(A,Q+tH)$ and $G_k=G^{(k)}(0)=N_kF(A,Q)$
for $k\ge0$. For $t$ sufficiently
close to zero, the first identity in \eqref{eq-ac-06} gives
$G(t)(Q+tH)G(t)^\top=I_d$. 
Differentiating the identity $\ell$ times with respect to $t$ and using $\frac{d^2}{dt^2}(Q+t H)=0$, we obtain
\[
0=\sum_{k=0}^{\ell}\binom{\ell}{k}G_k QG_{\ell-k}^{\top}
  +\ell\sum_{k=0}^{\ell-1}\binom{\ell-1}{k}
    G_k HG_{\ell-1-k}^{\top},
\]
where the second sum arises because there are $\ell$ choices for the derivative that
acts on $Q+tH$, and $\binom{\ell-1}{k}$ ways to assign $k$ of the
remaining derivatives to the left factor. Substituting $G_k=N_kF(A,Q)$
and using $F(A,Q)QF(A,Q)^\top=I_d$ (cf. \cref{eq-ac-06}), the terms $k=0$ and $k=\ell$ in the
first sum become $N_\ell^\top$ and $N_\ell$, respectively.
Isolating these terms yields
\begin{equation}\label{eq-ac-07}
\begin{aligned}
N_{\ell}+N_{\ell}^{\top}
={}&-\sum_{k=1}^{\ell-1}\binom{\ell}{k}
N_{k}N_{\ell-k}^{\top}
-\ell\sum_{k=0}^{\ell-1}\binom{\ell-1}{k}
N_{k}F(A,Q)HF(A,Q)^{\top}N_{\ell-1-k}^{\top}.
\end{aligned}
\end{equation}
Since $F(A,Q)=M^{-1}A$ and $F(A,Q)^{-1}=A^{-1}M$,
we have
\[
\begin{aligned}
MN_{\ell}
&=M\,\mathrm{D}_{Q}^{\ell}F(A,Q)[H,\dots,H]
F(A,Q)^{-1}\\
&=M\,\mathrm{D}_{Q}^{\ell}
\bigl((AQA^{\top})^{-1/2}A\bigr)[H,\dots,H]A^{-1}M\\
&=M\,\mathrm{D}_{Q}^{\ell}
\bigl((AQA^{\top})^{-1/2}\bigr)[H,\dots,H]M,
\end{aligned}
\]
which is symmetric. 
Since $M$ is symmetric positive definite, we can write
$M=U\operatorname{diag}(r_{1},\dots,r_{d})U^{\top}$,
where $U$ is orthogonal and $r_{i}>0$.
The symmetry of $MN_{\ell}$ implies that
$MN_{\ell}=N_{\ell}^{\top}M$.
Multiplying both sides by $U^{\top}$ on the left and
$U$ on the right gives
\[
\operatorname{diag}(r_{1},\dots,r_{d})(U^{\top}N_{\ell}U)
=(U^{\top}N_{\ell}U)^{\top}
\operatorname{diag}(r_{1},\dots,r_{d}).
\]
Comparing the $(u,v)$ entries, we obtain
\[
(U^{\top}N_{\ell}U)_{uv}
=\frac{r_{v}}{r_{u}+r_{v}}
\bigl(U^{\top}(N_{\ell}+N_{\ell}^{\top})U\bigr)_{uv}.
\]
Consequently, we have
\begin{align}\label{eq-ac-07a}
\norm{N_{\ell}}_{\HS}
&=\norm{U^{\top}N_{\ell}U}_{\HS}
\le\norm{U^{\top}(N_{\ell}+N_{\ell}^{\top})U}_{\HS}=\norm{N_{\ell}+N_{\ell}^{\top}}_{\HS}.
\end{align}
For $\ell=1$, combining \eqref{eq-ac-07} and
\eqref{eq-ac-07a}, we obtain
\[
\begin{aligned}
\norm{N_{1}}_{\HS}
&\le\norm{N_{1}+N_{1}^{\top}}_{\HS}=\norm{F(A,Q)HF(A,Q)^{\top}}_{\HS}\\
&\le\norm{F(A,Q)}_{\op}^{2}\norm{H}_{\HS}\\
&\le a^{-1}\norm{H}_{\HS},
\end{aligned}
\]
where we used $\norm{F(A,Q)}_{\op}^{2}=\norm{Q^{-1}}_{\op}$ (cf. \cref{eq-ac-06}) and the condition $Q\succeq a I_d$ in the last inequality.
Now suppose that, for every $1\le k<\ell$,
\[
\norm{N_{k}}_{\HS}
\le C_{k}a^{-k}\norm{H}_{\HS}^{k},
\]
where $C_{k}>0$ depends only on $k$.
Set $C_{0}=1$ and recall that $N_{0}=I_{d}$.
By \eqref{eq-ac-07} and \eqref{eq-ac-07a}, we have
\[
\begin{aligned}
\norm{N_{\ell}}_{\HS}
&\le \sum_{k=1}^{\ell-1}\binom{\ell}{k}
\norm{N_{k}}_{\HS}\norm{N_{\ell-k}}_{\op}\\
&\quad+\ell\sum_{k=0}^{\ell-1}\binom{\ell-1}{k}
\norm{N_{k}}_{\op}
\norm{F(A,Q)HF(A,Q)^{\top}}_{\HS}
\norm{N_{\ell-1-k}}_{\op}\\
&\le a^{-\ell}\norm{H}_{\HS}^{\ell}
\Biggl\{
\sum_{k=1}^{\ell-1}\binom{\ell}{k}C_{k}C_{\ell-k}
+\ell\sum_{k=0}^{\ell-1}
\binom{\ell-1}{k}C_{k}C_{\ell-1-k}
\Biggr\}\\
&\le C_{\ell}a^{-\ell}\norm{H}_{\HS}^{\ell},
\end{aligned}
\]
where we used $\norm{N_{k}}_{\op}\le\norm{N_{k}}_{\HS}$
for $k\ge1$.
Thus, by induction, we obtain
\begin{equation}\label{eq-ac-08}
\norm{N_{\ell}}_{\HS}
\le C_{\ell}a^{-\ell}\norm{H}_{\HS}^{\ell},
\qquad \ell\ge1.
\end{equation}
This proves \eqref{eq-ac-01} when
$H_{1}=\cdots=H_{j}=H$.

To prove \eqref{eq-ac-02}, we first note that the second identity in
\eqref{eq-ac-06} implies
\[
F(A,Q+tH)^{-1}=(Q+tH)F(A,Q+tH)^{\top}
\]
for all $t$ sufficiently close to zero.
Differentiating $j$ times with respect to $t$ at $t=0$ gives
\begin{align}\label{eq-ac-09}
\begin{aligned}
    \mathrm{D}_{Q}^{j}\bigl(F(A,Q)^{-1}\bigr)[H,\dots,H]
&=
Q\bigl(\mathrm{D}_{Q}^{j}F(A,Q)[H,\dots,H]\bigr)^{\top}\\
&\quad+
jH\bigl(\mathrm{D}_{Q}^{j-1}F(A,Q)[H,\dots,H]\bigr)^{\top}\\
&=
QF(A,Q)^{\top}N_{j}^{\top}
+jHF(A,Q)^{\top}N_{j-1}^{\top}\\
&=
F(A,Q)^{-1}N_{j}^{\top}
+jHF(A,Q)^{\top}N_{j-1}^{\top},
\end{aligned}
\end{align}
where the last equality follows from the second identity in \eqref{eq-ac-06}.
Moreover, \eqref{eq-ac-06} gives
\begin{align}\label{eq-ac-09a} \norm{F(A,Q)^{-1}}_{\op}^{2}=\big\|F(A,Q)^{-1}\bigl(F(A,Q)^{-1}\bigr)^{\top}\big\|_{\op}=\|Q\|_{\op}.
\end{align}
Combining \eqref{eq-ac-08}, \eqref{eq-ac-09} and \eqref{eq-ac-09a}, we obtain
\begin{equation}\label{eq-ac-10}
\begin{aligned}
&\Bigl\|
\mathrm{D}_{Q}^{j}\bigl(F(A,Q)^{-1}\bigr)[H,\dots,H]
\Bigr\|_{\HS}\\
&\quad\le
\norm{F(A,Q)^{-1}}_{\op}\norm{N_{j}}_{\HS}
+j\norm{H}_{\HS}\norm{F(A,Q)}_{\op}
\norm{N_{j-1}}_{\op}\\
&\quad\le
C_{j}\Bigl(
a^{-j}\norm{Q}_{\op}^{1/2}+a^{-j+1/2}
\Bigr)\norm{H}_{\HS}^{j}\\
&\quad\le
C_{j}a^{-j}\norm{Q}_{\op}^{1/2}\norm{H}_{\HS}^{j},
\end{aligned}
\end{equation}
where the last inequality follows from $\norm{Q}_{\op}\ge a$.
This proves \eqref{eq-ac-02} when
$H_{1}=\cdots=H_{j}=H$.

It remains to pass from repeated directions to arbitrary symmetric
matrices $H_1,\ldots,H_j$. Fix $A,Q$ and let $T$ be either of the
symmetric $j$-linear maps on the left-hand sides of \eqref{eq-ac-01}
and \eqref{eq-ac-02}, before taking norms. Write $P(H)=T(H,\ldots,H)$.
By \eqref{eq-ac-08} and \eqref{eq-ac-10}, respectively,
$\norm{P(H)}_{\HS}\le L\norm{H}_{\HS}^j$, with $L=C_j a^{-j}$
for the first map and $L=C_j a^{-j}\norm{Q}_{\op}^{1/2}$ for the second.
If any $H_k=0$, the desired bound follows by multilinearity.
Otherwise, set $U_k=H_k/\norm{H_k}_{\HS}$. The real polarization
identity gives
\[
T(U_1,\ldots,U_j)
=\frac{1}{2^j j!}\sum_{\varepsilon\in\{-1,1\}^j}
  \left(\prod_{k=1}^j\varepsilon_k\right)
  P\!\left(\sum_{k=1}^j\varepsilon_k U_k\right).
\]
Indeed, after expanding by multilinearity and summing over signs,
only terms containing each $U_k$ exactly once survive, and all $j!$
permutations give the same value by symmetry.
Since $\norm{\sum_{k=1}^j\varepsilon_k U_k}_{\HS}\le j$, the diagonal
bound and multilinearity yield
\[
\norm{T(H_1,\ldots,H_j)}_{\HS}
\le \frac{j^j}{j!}\,L\prod_{k=1}^j\norm{H_k}_{\HS}.
\]
Absorbing $j^j/j!$ into $C_j$ proves \eqref{eq-ac-01} and
\eqref{eq-ac-02}.

\medskip
\noindent
{\it (ii).}
For $0\le t\le1$, put $Q_{t}=Q_{0}+t(Q-Q_{0})$.
Since $\norm{Q-Q_{0}}_{\op}\le a/2$ and
$Q_{0}\succeq aI_{d}$, we have
\[
Q_{t}\succeq Q_{0}-\frac{a}{2}I_{d}
\succeq\frac{1}{2}Q_{0}\succeq\frac{a}{2}I_{d}.
\]
In particular, $Q_{t}$ is positive definite.
By \eqref{eq-ac-06}, we have
\begin{equation}\label{eq-ac-11}
\begin{aligned}
\norm{F(A,Q_{t})Q_{0}^{1/2}}_{\op}^{2}
&=\norm{Q_{0}^{1/2}F(A,Q_{t})^{\top}
F(A,Q_{t})Q_{0}^{1/2}}_{\op}=\norm{Q_{0}^{1/2}Q_{t}^{-1}Q_{0}^{1/2}}_{\op}
\le2.
\end{aligned}
\end{equation}
Integrating along $Q_{t}$, we have
\[
\bigl\{F(A,Q)-F(A,Q_{0})\bigr\}Q_{0}^{1/2}
=\int_{0}^{1}
\mathrm{D}_{Q}F(A,Q_{t})[Q-Q_{0}]Q_{0}^{1/2}
\,\mathrm{d}t.
\]
Applying \eqref{eq-ac-01} with $j=1$ and $a$ replaced by
$a/2$, together with \eqref{eq-ac-11}, we obtain
\begin{align*}
&\norm{\bigl\{F(A,Q)-F(A,Q_{0})\bigr\}Q_{0}^{1/2}}_{\HS}\\
&\quad\le\int_{0}^{1}
\Bigl\|
\mathrm{D}_{Q}F(A,Q_{t})[Q-Q_{0}]F(A,Q_{t})^{-1}
\Bigr\|_{\HS}
\norm{F(A,Q_{t})Q_{0}^{1/2}}_{\op}
\,\mathrm{d}t\\
&\quad\le C_{a}\norm{Q-Q_{0}}_{\HS}.
\end{align*}
This proves \eqref{eq-ac-03}.
For every $x\in\R^{d}$, writing
$x=Q_{0}^{1/2}(Q_{0}^{-1/2}x)$ gives
\[
\big|\bigl\{F(A,Q)-F(A,Q_{0})\bigr\}x\big|
\le
\big\|\bigl\{F(A,Q)-F(A,Q_{0})\bigr\}Q_{0}^{1/2}\big\|_{\HS}
\big|Q_{0}^{-1/2}x\big|.
\]
Combining this with \eqref{eq-ac-03} proves \eqref{eq-ac-04}.

\medskip
\noindent
{\it (iii).}
Put $\Delta=P^{1/2}-Q^{1/2}$.
Direct multiplication gives
\[
P^{1/2}\Delta+\Delta Q^{1/2}=P-Q.
\]
Since $P^{1/2},Q^{1/2}\succeq\sqrt{a}I_{d}$,
taking the Hilbert--Schmidt inner product with $\Delta$ and
using the Cauchy--Schwarz inequality, we obtain
\begin{align*}
2\sqrt{a}\norm{\Delta}_{\HS}^{2}
&\le
\langle \Delta,P^{1/2}\Delta\rangle_{\HS}
+\langle \Delta,\Delta Q^{1/2}\rangle_{\HS}\\
&=\langle \Delta,P-Q\rangle_{\HS}\\
&\le\norm{\Delta}_{\HS}\norm{P-Q}_{\HS}.
\end{align*}
If $\Delta\ne0$, dividing by
$2\sqrt{a}\norm{\Delta}_{\HS}$ gives \eqref{eq-ac-05}.
If $\Delta=0$, the inequality is immediate.
This completes the proof.
\end{proof}

The following lemma provides a moment bound for a random matrix perturbation acting on a centered sum of independent random vectors. It will be used to handle the $U$-part in \cref{eq-ta-02} (cf. \cref{eq-ta-03}).
\begin{lemma}\label{lem:aux-multiplier}
Let $p\ge1$, $K\ge1$, and $0<\rho\le1$.
Let $X_{1},\dots,X_{n}$ be independent random vectors in
$\R^{d}$, not necessarily centered. Suppose that
\[
\abs{X_{i}}\le K\rho
\quad\text{almost surely for all }1\le i\le n,
\]
and
\[
\sum_{i=1}^{n}\E\abs{X_{i}}^{3}\le K\rho,
\qquad
\sum_{i=1}^{n}\operatorname{Cov}(X_{i})\preceq KI_{d}.
\]
Put
\[
S=\sum_{i=1}^{n}(X_{i}-\E X_{i}),
\qquad
\Xi=\sum_{i=1}^{n}
\bigl\{X_{i}X_{i}^{\top}-\E(X_{i}X_{i}^{\top})\bigr\}.
\]
Then, for every deterministic invertible matrix
$A\in\R^{d\times d}$, we have
\[
\Bigl\|
\bigl\{F(A,I_{d}+\Xi)-F(A,I_{d})\bigr\}S
\ind_{\{\norm{\Xi}_{\HS}\le\frac{1}{8}\}}
\Bigr\|_{p}
\le C_{p,K}\rho,
\]
where $C_{p,K}>0$ is a constant depending only on $p$ and $K$.
\end{lemma}

\begin{remark}
We defer the proof of \cref{lem:aux-multiplier} to the \cref{app:lemma3.5}.
In fact, it is relatively easy to obtain a bound with an additional factor of $\sqrt{d}$ as follows.
Since $\|xx^\top\|_{\mathrm{HS}}=|x|^2$, the assumptions in \cref{lem:aux-multiplier} imply
$\|X_iX_i^\top-\mathbb E(X_iX_i^\top)\|_{\mathrm{HS}}
\le 2K^2\rho^2$ and
\[
\sum_i \mathbb E
  \|X_iX_i^\top-\mathbb E(X_iX_i^\top)\|_{\mathrm{HS}}^2
\le \sum_i \mathbb E|X_i|^4
\le K\rho\sum_i \mathbb E|X_i|^3
\le K^2\rho^2.
\]
Similarly, $|X_i-\mathbb EX_i|\le 2K\rho$ and
\[
\sum_i \mathbb E|X_i-\mathbb EX_i|^2
=\operatorname{tr}\Bigl(\sum_i\operatorname{Cov}(X_i)\Bigr)
\le Kd.
\]
Applying Lemma~3.1 with $q=2p$ in the matrix space equipped with
the Hilbert--Schmidt norm and in $\mathbb R^d$, respectively, gives
\[
\|\Xi\|_{2p,\mathrm{HS}}
\le C_p(K\rho+K^2\rho^2)
\le C_{p,K}\rho,
\qquad
\|S\|_{2p}
\le C_p(\sqrt{Kd}+K\rho)
\le C_{p,K}\sqrt d,
\]
where we used $\rho\le1$.
Consequently, a direct application of \cref{lem:aux-matrix}(ii) and
H\"older's inequality yields
\[
\bigl\|
  \{F(A,I_d+\Xi)-F(A,I_d)\}S\,
  \ind_{\{\|\Xi\|_{\mathrm{HS}}\le1/8\}}
\bigr\|_p
\le C\|\Xi\|_{2p,\mathrm{HS}}\|S\|_{2p}
\le C_{p,K}\rho\sqrt d.
\]
In the proof of \cref{lem:aux-multiplier} given in the \cref{app:lemma3.5}, a resampling argument is used to exploit the independence of the $X$'s to remove the additional $\sqrt{d}$ factor.
To motivate this approach, suppose that a random matrix \(M\) were independent of \(S\). Then
\ben{\label{eq:counter1}
\mathbb E\bigl(|MS|^2\mid M\bigr)
=
\operatorname{tr}\!\left(
M\left\{\sum_i\operatorname{Cov}(X_i)\right\}M^\top
\right)
\le K\|M\|_{\mathrm{HS}}^2,
}
where we used the assumption $\sum_{i=1}^{n}\operatorname{Cov}(X_{i})\preceq KI_{d}$ in the last inequality to avoid the additional $\sqrt{d}$ factor. See \cref{eq-ad-22} for the estimate corresponding to \cref{eq:counter1}.
\end{remark}

We now prove Proposition \ref{prop:Tn-W}.

\begin{proof}[Proof of Proposition \ref{prop:Tn-W}]
In this proof, we use $c_p$ and $C_p$ to denote positive constants that depend only on $p$. Their values may differ from line to line.
Put
\[
\xi_{i}=\Sigma_{n}^{-1/2}X_{i},\qquad
\eta_{i}=\Sigma_{n}^{-1/2}Y_{i},\qquad
D=\Sigma_{n}^{-1/2}B\Sigma_{n}^{-1/2}.
\]
Then
\[
\sum_{i=1}^{n}\operatorname{Cov}(\xi_{i})=I_{d},\qquad
\sum_{i=1}^{n}\E\abs{\xi_{i}}^{3}=\frac{\beta}{\sqrt{n}}.
\]
By the construction of $Y_{i}$, conditional Jensen's inequality,
and \eqref{eq-tt-03}, we have
\[
\sum_{i=1}^{n}\E\abs{\eta_{i}}^{3}\le\frac{\beta}{\sqrt{n}},
\qquad
\sum_{i=1}^{n}\E\abs{\eta_{i}}^{2}\le\frac{1}{64p},
\qquad
\frac{3}{4}I_{d}\preceq D\preceq I_{d}.
\]
Let
\[
\mathscr{F}_{n}=\sigma(\eta_{1},\dots,\eta_{n}),\qquad
U=\sum_{i=1}^{n}(\xi_{i}-\eta_{i}),\qquad
H=\sum_{i=1}^{n}\eta_{i}.
\]
For each index $i\in \mathcal{I}$,
we have
\[
\ind_{\{\abs{\xi_{i}}\le
\frac{128p\beta}{\sqrt{n}}\}}
=
\ind_{\{\abs{\eta_{i}}\le
\frac{128p\beta}{\sqrt{n}}\}}.
\]
Thus, the event
$\{\abs{\xi_{i}}\le128p\beta/\sqrt{n}\}$
is $\mathscr{F}_{n}$-measurable.
By the construction of $\eta_{i}$ and independence,
we have (cf. \cref{eq:conditionalcenter})
\be{
\E(\xi_{i}\mid\mathscr{F}_{n})=\eta_{i}\quad 
\forall \  1\le i\le n.
}
Therefore, conditional on $\mathscr{F}_{n}$,
the random vectors $\xi_{i}-\eta_{i}$,
$1\le i\le n$, are independent and centered.

Define
\[
D_{0}=\operatorname{Cov}(U\mid\mathscr{F}_{n}),\qquad
Q=\sum_{i=1}^{n}\xi_{i}\xi_{i}^{\top},
\]
and
\[
Q_{0}=\E(Q\mid\mathscr{F}_{n})
=D_{0}+\sum_{i=1}^{n}\eta_{i}\eta_{i}^{\top},\qquad
\bar{Q}=D+\sum_{i=1}^{n}\eta_{i}\eta_{i}^{\top}.
\]
In particular, $Q_{0}-\bar{Q}=D_{0}-D$ and $\E D_{0}=D$.
Let
$A_{i}=\{\abs{\xi_{i}}\le128p\beta/\sqrt{n}\}$.
For $i\in\mathcal{I}$, since $\P(A_{i})\ge1/2$, we have
\[
\begin{aligned}
0\preceq\Cov(\xi_{i}\mid A_{i})
\preceq\E(\xi_{i}\xi_{i}^{\top}\mid A_{i})
=\frac{\E(\xi_{i}\xi_{i}^{\top}\ind_{A_{i}})}
{\P(A_{i})}
\preceq2\E(\xi_{i}\xi_{i}^{\top}).
\end{aligned}
\]
Moreover, for $i\in\mathcal{I}$, we have
\[
\E\bigl(
(\xi_{i}-\eta_{i})(\xi_{i}-\eta_{i})^{\top}
\mid\mathscr{F}_{n}
\bigr)
=\ind_{A_{i}}\Cov(\xi_{i}\mid A_{i}),
\]
while $\xi_{i}-\eta_{i}=0$ for $i\notin\mathcal{I}$.
Thus, since the random vectors $\xi_{i}-\eta_{i}$
are conditionally independent and have conditional mean zero,
\begin{align}\label{eq-ta-00}
    \begin{aligned}
0\preceq D_{0}
&=\E(UU^{\top}\mid\mathscr{F}_{n})=\sum_{i=1}^{n}
\E\bigl(
(\xi_{i}-\eta_{i})(\xi_{i}-\eta_{i})^{\top}
\mid\mathscr{F}_{n}
\bigr)\\
&=\sum_{i\in\mathcal{I}}
\ind_{A_{i}}\Cov(\xi_{i}\mid A_{i})\preceq2\sum_{i\in\mathcal{I}}
\E(\xi_{i}\xi_{i}^{\top})\preceq2\sum_{i=1}^{n}
\E(\xi_{i}\xi_{i}^{\top})
=2I_{d}.
\end{aligned}
\end{align}
Let (think of them as good events)
\[
\mathcal{E}_{1}=\{\norm{D_{0}-D}_{\HS}\le1/8\},\qquad
\mathcal{E}=\mathcal{E}_{1}\cap\{\norm{Q-Q_{0}}_{\HS}\le1/16\}.
\]
Since $D_0=\operatorname{Cov}(U\mid\mathscr F_n)$, the event
$\mathcal E_1$ is $\mathscr F_n$-measurable, whereas $\mathcal E$
need not be. Recall that $\bar Q\succeq D\succeq 3I_d/4$ by
\eqref{eq-wz-01}. On $\mathcal E_1$, the identity $Q_0-\bar Q=D_0-D$
and the bound $\|D_0-D\|_{\op}\le\|D_0-D\|_{\HS}\le 1/8$ give
$D_0\succeq D-I_d/8$ and $Q_0\succeq\bar Q-I_d/8\succeq\bar Q/2$.
Since $Q_0\succeq D_0$ by definition, we obtain on $\mathcal E_1$
\begin{equation}\label{eq:good-E1}
 Q_0\succeq D_0\succeq \tfrac12 I_d,\qquad
 Q_0^{-1}\preceq 2\bar Q^{-1},\qquad
 \|Q_0-\bar Q\|_{\op}\le \tfrac18.
\end{equation}
On $\mathcal E$, we also have $\|Q-Q_0\|_{\HS}\le 1/16$.
Thus $Q\succeq Q_0-I_d/16$, and \eqref{eq:good-E1} gives
$\|Q_0^{-1/2}\|_{\op}^2\le 2$. Using
$\|AMB\|_{\HS}\le\|A\|_{\op}\|M\|_{\HS}\|B\|_{\op}$,
we therefore obtain on $\mathcal E$
\begin{equation}\label{eq:good-E}
 Q\succ0,\qquad
 \|Q-Q_0\|_{\op}\le \tfrac1{16},\qquad
 \bigl\|Q_0^{-1/2}(Q-Q_0)Q_0^{-1/2}\bigr\|_{\HS}\le \tfrac18.
\end{equation}

We now construct a coupling of $T_{n}$ and $W_{0}$
by choosing the Gaussian vector $G$ in
\eqref{eq:def-W} appropriately.
On $\mathcal E_1$, $D_0$ is invertible by \eqref{eq:good-E1},
and, conditionally on $\mathscr F_n$, the random vectors
$D_{0}^{-1/2}(\xi_{i}-\eta_{i})$, $1\le i\le n$,
are independent and have mean zero. Their conditional covariance matrices satisfy
\[
\begin{aligned}
&\sum_{i=1}^{n}
\Cov\bigl(
D_{0}^{-1/2}(\xi_{i}-\eta_{i})
\mid\mathscr{F}_{n}
\bigr)=D_{0}^{-1/2}D_{0}D_{0}^{-1/2}
=I_{d}.
\end{aligned}
\]
Also, for $i\in \mathcal{I}$, since $\P(A_i)\geq 1/2$, we have
\be{
\E(\abs{\xi_{i}-\eta_{i}}^{3}\mid\mathscr{F}_{n})=\ind_{A_{i}} \E(|\xi_i-\E(\xi_i|A_i)|^3 \mid A_i )\leq 2 \E(|\xi_i-\E(\xi_i|A_i)|^3)
\le16\E\abs{\xi_{i}}^{3}
}
For $i\notin \mathcal{I}$, the above bound still holds because $\xi_i=\eta_i$.
From the above bound,
$\abs{\xi_{i}-\eta_{i}}\le256p\beta/\sqrt{n}$,
and \eqref{eq:good-E1}, we obtain on $\mathcal E_1$
\begin{align*}
\abs{D_{0}^{-1/2}(\xi_{i}-\eta_{i})}
&\le C_{p}\frac{\beta}{\sqrt{n}},\\
\sum_{i=1}^{n}
\E\bigl(
\abs{D_{0}^{-1/2}(\xi_{i}-\eta_{i})}^{3}
\mid\mathscr{F}_{n}
\bigr)
&\le C_{p}\frac{\beta}{\sqrt{n}},\\
\Bigl\{
\sum_{i=1}^{n}
\E\bigl(
\abs{D_{0}^{-1/2}(\xi_{i}-\eta_{i})}^{4}
\mid\mathscr{F}_{n}
\bigr)
\Bigr\}^{1/2}
&\le C_{p}\frac{\beta}{\sqrt{n}}.
\end{align*}
On $\mathcal{E}_{1}$, applying
Lemma~\ref{lem:aux-gaussian} to the conditional
distribution of $D_{0}^{-1/2}U$ given $\mathscr{F}_{n}$ (the conditional distribution depends only on $(\ind_{A_{i}})_{i\in\mathcal{I}}$, which takes finitely many values),
we can construct a standard Gaussian vector $Z_{0}$,
independent of $\mathscr{F}_{n}$, such that
\begin{equation}\label{eq:prop-core-coupling}
\Bigl\{
\E\bigl(
\abs{D_{0}^{-1/2}U-Z_{0}}^{p}
\mid\mathscr{F}_{n}
\bigr)
\Bigr\}^{1/p}
\le C_{p}\frac{\beta}{\sqrt{n}},
\end{equation}
where we used $\beta/\sqrt{n}\le1$. 

Now take
\[
G=\Sigma_{n}^{1/2}D^{1/2}Z_{0}.
\]
Since $\Sigma_{n}^{1/2}D\Sigma_{n}^{1/2}=B$,
we have $G\sim N(0,B)$, and $G$ is independent of
$Y_{1},\dots,Y_{n}$.
Consequently,  we may realize $W_{0}$ defined in
\eqref{eq:def-W} as
\[
W_{0}
=
F(\Sigma_{n}^{1/2},\bar{Q})(D^{1/2}Z_{0}+H)=\Bigl(B+\sum_{i=1}^{n}Y_{i}Y_{i}^{\top}\Bigr)^{-1/2}
\Bigl(G+\sum_{i=1}^{n}Y_{i}\Bigr).
\]
On $\mathcal E$, \eqref{eq:good-E} gives $Q\succ0$ and hence
$T_{n}=F(\Sigma_{n}^{1/2},Q)(U+H)$.
By the triangle inequality, we have 
\begin{align}\label{eq-ta-01}
  \norm{T_{n}-W_{0}}_{p}\leq I_{1}+I_{2}+I_{3}+I_{4}, 
\end{align}
where 
\begin{align*}
 I_{1}
&:=\big\|
(F\big(\Sigma_{n}^{1/2},Q\big)-F\big(\Sigma_{n}^{1/2},Q_{0}\big))(U+H)
\ind_{\mathcal{E}}
\big\|_{p},\\
I_{2}
&:=\big\|
F\big(\Sigma_{n}^{1/2},Q_{0}\big)(U-D_{0}^{1/2}Z_{0})
\ind_{\mathcal{E}}
\big\|_{p},\\
I_{3}
&:=\big\|
\bigl(F(\Sigma_{n}^{1/2},Q_{0})(D_{0}^{1/2}Z_{0}+H)-W_{0}\bigr)
\ind_{\mathcal{E}}
\big\|_{p},\\
    I_{4}&:=\norm{(T_{n}-W_{0})\ind_{\mathcal{E}^{c}}}_{p}
\end{align*}
We now estimate $I_{1},I_{2},I_{3}$, and $I_{4}$ in turn.

\smallskip
\noindent
{\it (i) Upper bound for $I_{1}$.} 
By the triangle inequality, we have
\begin{equation}\label{eq-ta-02}
\begin{aligned}
I_{1}
&\le
\norm{
\bigl\{F(\Sigma_{n}^{1/2},Q)
-F(\Sigma_{n}^{1/2},Q_{0})\bigr\}
U\ind_{\mathcal{E}}
}_{p}\\
&\quad+
\norm{
\bigl\{F(\Sigma_{n}^{1/2},Q)
-F(\Sigma_{n}^{1/2},Q_{0})\bigr\}
H\ind_{\mathcal{E}}
}_{p}.
\end{aligned}
\end{equation}

We begin by estimating the first term on the right-hand side of
\eqref{eq-ta-02}.
Recall
$A_{i}=\{\abs{\xi_{i}}\le128p\beta/\sqrt{n}\}$
for every $1\le i\le n$.
We will apply Lemma~\ref{lem:aux-multiplier}
conditionally on $\mathscr{F}_{n}$ to
$Q_{0}^{-1/2}\xi_{i}\ind_{A_{i}}$,
$1\le i\le n$, on $\mathcal{E}_{1}$.
To this end,
we first check the assumptions of Lemma \ref{lem:aux-multiplier}.
For $i\in\mathcal{I}$, the construction of $\eta_{i}$
and $\P(A_{i})\ge1/2$ give
\[
\E\bigl(
\abs{\xi_{i}}^{3}\ind_{A_{i}}
\mid\mathscr{F}_{n}
\bigr)
=
\ind_{A_{i}}\E(\abs{\xi_{i}}^{3}\mid A_{i})
\le2\E\abs{\xi_{i}}^{3}.
\]
For $i\notin\mathcal I$, we have $\P(A_i^c)>1/2$. Hence
\[
\E\bigl(|\xi_i|^3\ind_{A_i}\mid\mathscr F_n\bigr)
\le \left(\frac{128p\beta}{\sqrt n}\right)^3
\le \frac{\E[|\xi_i|^3\ind_{A_i^c}]}{\P(A_i^c)}
\le 2\E|\xi_i|^3.
\]
Thus, using
$\sum_{i=1}^{n}\E\abs{\xi_{i}}^{3}=\beta/\sqrt{n}$
and \eqref{eq:good-E1}, we obtain on $\mathcal E_1$
\[
\begin{aligned}
\abs{Q_{0}^{-1/2}\xi_{i}\ind_{A_{i}}}
&\le C_{p}\frac{\beta}{\sqrt{n}},
\qquad 1\le i\le n,\\
\sum_{i=1}^{n}
\E\bigl(
\abs{Q_{0}^{-1/2}\xi_{i}\ind_{A_{i}}}^{3}
\mid\mathscr{F}_{n}
\bigr)
&\le C_{p}\frac{\beta}{\sqrt{n}},\\
\sum_{i=1}^{n}
\operatorname{Cov}\bigl(
Q_{0}^{-1/2}\xi_{i}\ind_{A_{i}}
\mid\mathscr{F}_{n}
\bigr)
&=Q_{0}^{-1/2}D_{0}Q_{0}^{-1/2}
\preceq I_{d}.
\end{aligned}
\]
It follows from the definitions of $\xi_{i}$ and $\eta_{i}$ that
\begin{align*}
    S:=
\sum_{i=1}^{n}\Bigl\{
Q_{0}^{-1/2}\xi_{i}\ind_{A_{i}}
-\mathbb E(
Q_{0}^{-1/2}\xi_{i}\ind_{A_{i}}
\mid\mathscr F_{n})
\Bigr\}=Q_{0}^{-1/2}\sum_{i=1}^{n}(\xi_{i}-\eta_{i})=Q_{0}^{-1/2}U
\end{align*}
and
\[
\begin{aligned}
\Xi&=Q_{0}^{-1/2}
\sum_{i=1}^{n}\Bigl\{
\xi_{i}\xi_{i}^{\top}\ind_{A_{i}}-\mathbb E(
\xi_{i}\xi_{i}^{\top}\ind_{A_{i}}
\mid\mathscr F_{n})
\Bigr\}Q_{0}^{-1/2}\\
&=Q_{0}^{-1/2}
\sum_{i=1}^{n}
\Bigl\{
\xi_{i}\xi_{i}^{\top}
-\mathbb E(\xi_{i}\xi_{i}^{\top}\mid\mathscr F_{n})
\Bigr\}Q_{0}^{-1/2}\\
&=Q_{0}^{-1/2}(Q-Q_{0})Q_{0}^{-1/2}.
\end{aligned}
\]
Taking $A=\Sigma_{n}^{1/2}Q_{0}^{1/2}$,
the definition of $F$ gives, on $\mathcal{E}$,
\[
\begin{aligned}
&\bigl\{F(A,I_{d}+\Xi)-F(A,I_{d})\bigr\}S=
\bigl\{F(\Sigma_{n}^{1/2},Q)
-F(\Sigma_{n}^{1/2},Q_{0})\bigr\}U.
\end{aligned}
\]
By \eqref{eq:good-E}, $\|\Xi\|_{\HS}\le1/8$ on $\mathcal E$.
On $\mathcal E_1$, the hypotheses of Lemma~\ref{lem:aux-multiplier}
hold conditionally on $\mathscr F_n$. Since
$\mathcal E\subseteq\{\|\Xi\|_{\HS}\le 1/8\}$, the lemma gives
the following bound on $\mathcal E_1$:
\be{
\E\!\left[
  \left|
    \bigl\{F(\Sigma_n^{1/2},Q)-F(\Sigma_n^{1/2},Q_0)\bigr\}U
  \right|^p
  \ind_{\mathcal E}
  \,\middle|\,\mathscr F_n
\right]
\le
\ind_{\mathcal E_1}
\left(C_p\frac{\beta}{\sqrt n}\right)^p.
}
Taking expectations and then $p$th roots yields
\begin{equation}\label{eq-ta-03}
\left\|
  \bigl\{F(\Sigma_n^{1/2},Q)-F(\Sigma_n^{1/2},Q_0)\bigr\}
  U\ind_{\mathcal E}
\right\|_p
\le C_p\frac{\beta}{\sqrt n}.
\end{equation}

We next estimate the second term on the right-hand side of
\eqref{eq-ta-02}. Let $r=128p\beta/\sqrt{n}.$ Conditional on $\mathscr{F}_{n}$, the random matrices
$\xi_{i}\xi_{i}^{\top}
-\E(\xi_{i}\xi_{i}^{\top}\mid\mathscr{F}_{n}), 1\le i\le n$,
are independent and centered.
Moreover, we have
\[
\norm{
\xi_{i}\xi_{i}^{\top}
-\E(\xi_{i}\xi_{i}^{\top}\mid\mathscr{F}_{n})
}_{\HS}
\le 2r^2.
\]
Using $\P(A_{i})\ge1/2$ for
$i\in\mathcal{I}$, we obtain
\[
\begin{aligned}
&\sum_{i=1}^{n}
\E\Bigl(
\norm{
\xi_{i}\xi_{i}^{\top}
-\E(\xi_{i}\xi_{i}^{\top}\mid\mathscr{F}_{n})
}_{\HS}^{2}
\Bigm|\mathscr{F}_{n}
\Bigr)\le
\sum_{i\in\mathcal{I}}
\ind_{A_{i}}
\E(\abs{\xi_{i}}^{4}\mid A_{i})\le
2r\sum_{i=1}^{n}\E\abs{\xi_{i}}^{3}
=2r\frac{\beta}{\sqrt{n}}.
\end{aligned}
\]
Thus, applying Lemma~\ref{lem:aux-concentration}
conditionally on $\mathscr{F}_{n}$ with exponent
$2p$, we obtain
\[
\begin{aligned}
&\Bigl\{
\E\bigl(
\norm{Q-Q_{0}}_{\HS}^{2p}
\mid\mathscr{F}_{n}
\bigr)
\Bigr\}^{1/(2p)}\le
C_{p}\Bigl\{
\Bigl(r\frac{\beta}{\sqrt{n}}\Bigr)^{1/2}
+r^{2}
\Bigr\}\le C_{p}\frac{\beta}{\sqrt{n}},
\end{aligned}
\]
where the last inequality uses
$\beta/\sqrt{n}\le1$.
Taking expectations yields
\begin{equation}\label{eq-ta-04}
\norm{Q-Q_{0}}_{2p,\HS}
\le C_{p}\frac{\beta}{\sqrt{n}}.
\end{equation}
Since
$\bar{Q}^{-1}
\preceq
2p(D+2p\sum_{i=1}^{n}
\eta_{i}\eta_{i}^{\top})^{-1},$
the moment generating function bound to be proved later (cf. \cref{eq-ab-01c} with $q=2p$) implies
\begin{equation}\label{eq-ta-04a}
\begin{aligned}
\norm{\bar{Q}^{-1/2}H}_{2p}
&\le (2p)^{1/2}
\Big\|
\Bigl(D+2p\sum_{i=1}^{n}
\eta_{i}\eta_{i}^{\top}\Bigr)^{-1/2}H
\Big\|_{2p}\le C_{p}.
\end{aligned}
\end{equation}
On $\mathcal E$, \eqref{eq:good-E1} and \eqref{eq:good-E}
allow us to apply \eqref{eq-ac-04} with $a=1/2$, $A=\Sigma_n^{1/2}$,
and $x=H$, and to bound $|Q_0^{-1/2}H|\le\sqrt{2}\,|\bar Q^{-1/2}H|$.
Taking $L^p$ norms, applying H\"older's inequality, and then using \eqref{eq-ta-04} and \eqref{eq-ta-04a},
we obtain
\begin{equation}\label{eq-ta-05}
\begin{aligned}
&\norm{
\bigl(F(\Sigma_{n}^{1/2},Q)
-F(\Sigma_{n}^{1/2},Q_{0})\bigr)
H\ind_{\mathcal{E}}
}_{p}\\
&\quad\le
C\big\|
\norm{Q-Q_{0}}_{\HS}
\abs{\bar{Q}^{-1/2}H}
\ind_{\mathcal{E}}
\big\|_{p}\\
&\quad\le
C\norm{Q-Q_{0}}_{2p,\HS}
\norm{\bar{Q}^{-1/2}H}_{2p}\\
&\quad\le C_{p}\frac{\beta}{\sqrt{n}}.
\end{aligned}
\end{equation}
Substituting \eqref{eq-ta-03} and \eqref{eq-ta-05} into \eqref{eq-ta-02}, we obtain
\begin{align}\label{eq-ta-05a}
    I_{1}\le C_{p}\frac{\beta}{\sqrt{n}}.
\end{align}
\smallskip
\noindent
{\it (ii) Upper bound for $I_{2}$.} 
On $\mathcal E_1$, \eqref{eq:good-E1} and the identity
$F(A,Q)^\top F(A,Q)=Q^{-1}$ give
\[
\norm{
F(\Sigma_{n}^{1/2},Q_{0})D_{0}^{1/2}
}_{\op}^{2}
=
\norm{
D_{0}^{1/2}Q_{0}^{-1}D_{0}^{1/2}
}_{\op}
\le1.
\]
Since $\mathcal{E}\subseteq\mathcal{E}_{1}$ and
$\mathcal{E}_{1}\in\mathscr{F}_{n}$,
by \eqref{eq:prop-core-coupling}, we obtain
\begin{align}\label{eq-tb-01}
    \begin{aligned}
I_{2}
&=\norm{
F(\Sigma_{n}^{1/2},Q_{0})
(U-D_{0}^{1/2}Z_{0})
\ind_{\mathcal{E}}
}_{p}\\
&\le
\norm{
(D_{0}^{-1/2}U-Z_{0})
\ind_{\mathcal{E}}
}_{p}\\
&\le
\norm{
(D_{0}^{-1/2}U-Z_{0})
\ind_{\mathcal{E}_{1}}
}_{p}\\
&=
\Big\|
\ind_{\mathcal{E}_{1}}
\Bigl\{
\E\bigl(
\abs{D_{0}^{-1/2}U-Z_{0}}^{p}
\mid\mathscr{F}_{n}
\bigr)
\Bigr\}^{1/p}
\Big\|_{p}\\
&\le C_{p}\frac{\beta}{\sqrt{n}}.
\end{aligned}
\end{align}
\smallskip
\noindent
{\it (iii) Upper bound for $I_{3}$.}
Using
$W_{0}=F(\Sigma_{n}^{1/2},\bar{Q})(D^{1/2}Z_{0}+H)$,
$\mathcal{E}\subseteq\mathcal{E}_{1}$,
and the triangle inequality, we obtain
\begin{equation}\label{eq-tc-03}
\begin{aligned}
I_{3}
&\le
\norm{
F(\Sigma_{n}^{1/2},Q_{0})
(D_{0}^{1/2}-D^{1/2})Z_{0}
\ind_{\mathcal{E}_{1}}
}_{p}\\
&\quad+
\norm{
\bigl\{
F(\Sigma_{n}^{1/2},Q_{0})
-F(\Sigma_{n}^{1/2},\bar{Q})
\bigr\}
D^{1/2}Z_{0}\ind_{\mathcal{E}_{1}}
}_{p}\\
&\quad+
\norm{
\bigl\{
F(\Sigma_{n}^{1/2},Q_{0})
-F(\Sigma_{n}^{1/2},\bar{Q})
\bigr\}
H\ind_{\mathcal{E}_{1}}
}_{p}.
\end{aligned}
\end{equation}

We first bound $\norm{D_{0}-D}_{2p,\HS}$.
By \eqref{eq-ta-00} and
$\E D_{0}=D,$
we have
\begin{equation}\label{eq-tc-01}
D_{0}-D
=
\sum_{i\in\mathcal{I}}
\bigl\{\ind_{A_{i}}-\P(A_{i})\bigr\}
\operatorname{Cov}(\xi_{i}\mid A_{i}).
\end{equation}
The summands in \eqref{eq-tc-01} are independent
and centered.
For every $i\in\mathcal{I}$,
\besn{\label{eq:forlater}
&\norm{
\bigl\{\ind_{A_{i}}-\P(A_{i})\bigr\}
\operatorname{Cov}(\xi_{i}\mid A_{i})
}_{\HS}\le
\norm{\operatorname{Cov}(\xi_{i}\mid A_{i})}_{\HS}\le
\E(\abs{\xi_{i}}^{2}\mid A_{i})
\le
\Bigl(\frac{128p\beta}{\sqrt{n}}\Bigr)^{2}.
}
Moreover, Jensen's inequality gives
\[
\begin{aligned}
&\sum_{i\in\mathcal{I}}
\E\norm{
\bigl\{\ind_{A_{i}}-\P(A_{i})\bigr\}
\operatorname{Cov}(\xi_{i}\mid A_{i})
}_{\HS}^{2}\\
&\quad=
\sum_{i\in\mathcal{I}}
\P(A_{i})\bigl\{1-\P(A_{i})\bigr\}
\norm{\operatorname{Cov}(\xi_{i}\mid A_{i})}_{\HS}^{2}\\
&\quad\le
\sum_{i\in\mathcal{I}}
\P(A_{i})\E(\abs{\xi_{i}}^{4}\mid A_{i})\\
&\quad=
\sum_{i\in\mathcal{I}}
\E\bigl[\abs{\xi_{i}}^{4}\ind_{A_{i}}\bigr]\\
&\quad\le
\frac{128p\beta}{\sqrt{n}}
\sum_{i=1}^{n}\E\abs{\xi_{i}}^{3}
=
\frac{128p\beta^{2}}{n}.
\end{aligned}
\]
Applying Lemma~\ref{lem:aux-concentration}
in the space of matrices equipped with the
Hilbert--Schmidt norm, with exponent $2p$, we obtain
\begin{equation}\label{eq-tc-02}
\begin{aligned}
\norm{D_{0}-D}_{2p,\HS}
&\le
C_{p}\Bigl(
\frac{\beta}{\sqrt{n}}+\frac{\beta^{2}}{n}
\Bigr)\le C_{p}\frac{\beta}{\sqrt{n}},
\end{aligned}
\end{equation}
where the last inequality follows from $\beta/\sqrt{n}\le1$.

For the first term in \eqref{eq-tc-03},
note that on $\mathcal E_1$, \eqref{eq:good-E1} gives $Q_0\succeq D_0\succeq I_d/2$. Since also $D\succeq 3I_d/4$, we obtain from
\eqref{eq-ac-06} and Lemma~\ref{lem:aux-matrix}(iii) that, on $\mathcal E_1$,
\[
\begin{aligned}
\norm{F(\Sigma_{n}^{1/2},Q_{0})}_{\op}^{2}
&=\norm{Q_{0}^{-1}}_{\op}\le2,\qquad
\norm{D_{0}^{1/2}-D^{1/2}}_{\HS}
\le C\norm{D_{0}-D}_{\HS}.
\end{aligned}
\]
Since $Z_{0}$ is independent of $\mathscr{F}_{n}$,
for every $\mathscr{F}_{n}$-measurable random matrix $M$,
we have
\begin{equation}\label{eq-tc-04}
\begin{aligned}
\norm{MZ_{0}}_{p}
&=\Bigl\{
\E\bigl[\E(\abs{MZ_{0}}^{p}\mid\mathscr{F}_{n})\bigr]
\Bigr\}^{1/p}\le C_{p}\norm{M}_{p,\HS}.
\end{aligned}
\end{equation}
Since
$F(\Sigma_{n}^{1/2},Q_{0})(D_{0}^{1/2}-D^{1/2})
\ind_{\mathcal{E}_{1}}$
is $\mathscr{F}_{n}$-measurable,
\eqref{eq-tc-04} and
\eqref{eq-tc-02} imply
\begin{equation}\label{eq-tc-05}
\begin{aligned}
&\norm{
F(\Sigma_{n}^{1/2},Q_{0})
(D_{0}^{1/2}-D^{1/2})Z_{0}
\ind_{\mathcal{E}_{1}}
}_{p}\\
&\quad\le
C_{p}\norm{
F(\Sigma_{n}^{1/2},Q_{0})
(D_{0}^{1/2}-D^{1/2})
\ind_{\mathcal{E}_{1}}
}_{p,\HS}\\
&\quad\le
C_{p}\norm{D_{0}-D}_{p,\HS}
\le C_{p}\frac{\beta}{\sqrt{n}}.
\end{aligned}
\end{equation}

For the second term in \eqref{eq-tc-03}, we use $\bar Q\succeq 3I_d/4$
and \eqref{eq:good-E1} to apply \cref{eq-ac-03} in Lemma~\ref{lem:aux-matrix}(ii) with
$a=1/2$ and $(Q,Q_0)$ replaced by $(Q_0,\bar Q)$. Since
$Q_0-\bar Q=D_0-D$, we obtain on $\mathcal E_1$
\begin{equation}\label{eq-tc-06}
\norm{
\bigl\{
F(\Sigma_{n}^{1/2},Q_{0})
-F(\Sigma_{n}^{1/2},\bar{Q})
\bigr\}\bar{Q}^{1/2}
}_{\HS}
\le C\norm{D_{0}-D}_{\HS}.
\end{equation}
Since $\bar{Q}\succeq D$, we have
\[
\norm{\bar{Q}^{-1/2}D^{1/2}}_{\op}^{2}
=
\norm{D^{1/2}\bar{Q}^{-1}D^{1/2}}_{\op}
\le1.
\]
Combining this with
\eqref{eq-tc-06} gives
\begin{align}\label{eq-tc-07}
 \norm{
\bigl\{
F(\Sigma_{n}^{1/2},Q_{0})
-F(\Sigma_{n}^{1/2},\bar{Q})
\bigr\}D^{1/2}
}_{\HS}
\le C\norm{D_{0}-D}_{\HS}
\quad\text{on }\mathcal{E}_{1}.   
\end{align}
Since
$\bigl\{F(\Sigma_{n}^{1/2},Q_{0})
-F(\Sigma_{n}^{1/2},\bar{Q})\bigr\}
D^{1/2}\ind_{\mathcal{E}_{1}}$
is $\mathscr{F}_{n}$-measurable,
by \eqref{eq-tc-02}, \eqref{eq-tc-04} and \eqref{eq-tc-07}, we obtain
\begin{equation}\label{eq-tc-08}
\begin{aligned}
&\norm{
\bigl\{
F(\Sigma_{n}^{1/2},Q_{0})
-F(\Sigma_{n}^{1/2},\bar{Q})
\bigr\}
D^{1/2}Z_{0}\ind_{\mathcal{E}_{1}}
}_{p}\\
&\quad\le
C_{p}\norm{
\bigl\{
F(\Sigma_{n}^{1/2},Q_{0})
-F(\Sigma_{n}^{1/2},\bar{Q})
\bigr\}
D^{1/2}\ind_{\mathcal{E}_{1}}
}_{p,\HS}\\
&\quad\le
C_{p}\norm{D_{0}-D}_{p,\HS}
\le C_{p}\frac{\beta}{\sqrt{n}}.
\end{aligned}
\end{equation}

For the third term in \eqref{eq-tc-03},
write $H=\bar{Q}^{1/2}(\bar{Q}^{-1/2}H)$.
By \eqref{eq-tc-06},
H\"{o}lder's inequality,
\eqref{eq-tc-02}, and
\eqref{eq-ta-04a}, we obtain
\begin{equation}\label{eq-tc-09}
\begin{aligned}
&\norm{
\bigl\{
F(\Sigma_{n}^{1/2},Q_{0})
-F(\Sigma_{n}^{1/2},\bar{Q})
\bigr\}
H\ind_{\mathcal{E}_{1}}
}_{p}\\
&\quad\le
C\norm{
\norm{D_{0}-D}_{\HS}
\abs{\bar{Q}^{-1/2}H}
\ind_{\mathcal{E}_{1}}
}_{p}\\
&\quad\le
C\norm{D_{0}-D}_{2p,\HS}
\norm{\bar{Q}^{-1/2}H}_{2p}\\
&\quad\le C_{p}\frac{\beta}{\sqrt{n}}.
\end{aligned}
\end{equation}
Substituting \eqref{eq-tc-05},
\eqref{eq-tc-08}, and \eqref{eq-tc-09}
into \eqref{eq-tc-03}, we obtain
\begin{equation}\label{eq-tc-10}
I_{3}\le C_{p}\frac{\beta}{\sqrt{n}}.
\end{equation}
\smallskip
\noindent
{\it (iv) Upper bound for $I_{4}$.}
We first bound $\P(\mathcal E^c)$. Recall that
$r=128p\beta/\sqrt n$ and, by \eqref{eq-tc-01},
\[
D_0-D=\sum_{i\in\mathcal I}M_i,\qquad
M_i=(\ind_{A_i}-\P(A_i))\Cov(\xi_i\mid A_i).
\]
The covariance matrices $\Cov(\xi_i\mid A_i)$ are deterministic,
so the $M_i$ are independent and centered. From \cref{eq:forlater} and the second-moment calculation immediately following it, we have
\[
\|M_i\|_{\HS}\le r^2,\qquad
\sum_{i\in\mathcal I}\E\|M_i\|_{\HS}^2
\le \sum_{i\in\mathcal I}\E\bigl[|\xi_i|^4\ind_{A_i}\bigr]
\le r\sum_{i=1}^n\E|\xi_i|^3
= r\frac{\beta}{\sqrt n}.
\]
Applying the exponential inequality in Lemma~\ref{lem:aux-concentration}
in the Hilbert space of matrices equipped with the Hilbert--Schmidt
norm with $t=1/8$ and using the bounds established above \cref{eq-tc-02}, we obtain
\begin{equation}\label{eq-td-01}
\begin{aligned}
\P(\mathcal E_1^c)
&=\P\bigl(\|D_0-D\|_{\HS}>1/8\bigr)\\
&\le C\exp\!\left\{-\frac{c(1/8)^2}{r\beta/\sqrt n+r^2/8}\right\}
 \le C_p\exp\!\left\{-\frac{c_p n}{\beta^2}\right\}.
\end{aligned}
\end{equation}
Similarly, applying the exponential inequality in
Lemma~\ref{lem:aux-concentration}
conditionally on $\mathscr{F}_{n}$ with $t=1/16$ and
using the bounds established above
\eqref{eq-ta-04}, we obtain
\begin{equation}\label{eq-td-02}
\P\bigl(
\norm{Q-Q_{0}}_{\HS}>1/16
\mid\mathscr{F}_{n}
\bigr)
\le C_{p}\exp\Bigl\{-\frac{c_{p}n}{\beta^{2}}\Bigr\}.
\end{equation}
Since
$\mathcal{E}
=\mathcal{E}_{1}\cap
\{\norm{Q-Q_{0}}_{\HS}\le1/16\}$,
the union bound, \eqref{eq-td-01}
and \eqref{eq-td-02} yield
\begin{equation}\label{eq-td-03}
\begin{aligned}
\P(\mathcal{E}^{c})
&\le
\P(\mathcal{E}_{1}^{c})
+
\E\Bigl[
\P\bigl(
\norm{Q-Q_{0}}_{\HS}>1/16
\mid\mathscr{F}_{n}
\bigr)
\Bigr]\le
C_{p}\exp\Bigl\{-\frac{c_{p}n}{\beta^{2}}\Bigr\}.
\end{aligned}
\end{equation}

We next bound $|T_{n}|$ and $\norm{W_{0}}_{2p}$.
By the definition of $T_{n}$, the Cauchy--Schwarz
inequality, and
$V_{n}^{\dagger}V_{n}V_{n}^{\dagger}=V_{n}^{\dagger}$, we have
\[
\begin{aligned}
\abs{T_{n}}^{2}
&=\sum_{i=1}^{n}X_{i}^{\top}V_{n}^{\dagger}S_{n}\le
\sqrt{n}\Bigl\{
\sum_{i=1}^{n}
\abs{X_{i}^{\top}V_{n}^{\dagger}S_{n}}^{2}
\Bigr\}^{1/2}
=
\sqrt{n}
\bigl(
S_{n}^{\top}V_{n}^{\dagger}
V_{n}V_{n}^{\dagger}S_{n}
\bigr)^{1/2}=\sqrt{n}\abs{T_{n}}.
\end{aligned}
\]
Consequently,
\begin{equation}\label{eq-td-04}
\abs{T_{n}}\le\sqrt{n}
\quad\text{almost surely}.
\end{equation}
From the second identity in \cref{eq-ac-06}, we have
\be{
|F(\Sigma_{n}^{1/2},\bar{Q})D^{1/2}z|^2=z^\top D^{1/2} \bar{Q}^{-1} D^{1/2}z\leq z^\top D^{1/2} D^{-1} D^{1/2}z=|z|^2
}
and $|F(\Sigma_{n}^{1/2},\bar{Q})H|^2=|\bar{Q}^{-1/2}H|^2$.
Together with the representation
$W_{0}=F(\Sigma_{n}^{1/2},\bar{Q})(D^{1/2}Z_{0}+H)$, the triangle inequality, \eqref{eq-ta-04a} and \eqref{eq-tc-04},
we obtain
\begin{equation}\label{eq-td-05}
\begin{aligned}
\norm{W_{0}}_{2p}
&\le
\norm{
F(\Sigma_{n}^{1/2},\bar{Q})D^{1/2}Z_{0}
}_{2p}
+
\norm{F(\Sigma_{n}^{1/2},\bar{Q})H}_{2p}\\
&\le
\norm{Z_{0}}_{2p}
+
\norm{\bar{Q}^{-1/2}H}_{2p}\\
&\le C_{p}(\sqrt{d}+1).
\end{aligned}
\end{equation}
By H\"{o}lder's inequality and $\beta/\sqrt{n}\le1$, we have
\[
\begin{aligned}
d
=\sum_{i=1}^{n}\E\abs{\xi_{i}}^{2}
\le
n^{1/3}
\Bigl(\sum_{i=1}^{n}\E\abs{\xi_{i}}^{3}\Bigr)^{2/3}
=\beta^{2/3}
\le n^{1/3}\le n.
\end{aligned}
\]
Therefore, combining
\eqref{eq-td-03},
\eqref{eq-td-04}, and
\eqref{eq-td-05}, and applying
H\"{o}lder's inequality, we obtain
\begin{equation}\label{eq-td-06}
\begin{aligned}
I_{4}
&=
\norm{
(T_{n}-W_{0})\ind_{\mathcal{E}^{c}}
}_{p}\\
&\le
\norm{T_{n}\ind_{\mathcal{E}^{c}}}_{p}
+
\norm{W_{0}\ind_{\mathcal{E}^{c}}}_{p}\\
&\le
\sqrt{n}\,\P(\mathcal{E}^{c})^{1/p}
+
\norm{W_{0}}_{2p}\,
\P(\mathcal{E}^{c})^{1/(2p)}\\
&\le
C_{p}\sqrt{n}
\exp\Bigl\{-\frac{c_{p}n}{\beta^{2}}\Bigr\},
\end{aligned}
\end{equation}
after decreasing $c_{p}$ if necessary.

Combining \eqref{eq-ta-05a}, \eqref{eq-tb-01}, \eqref{eq-tc-10}
and \eqref{eq-td-06}, we obtain
\[
\begin{aligned}
\mathcal{W}_{p}(T_{n},W_{0})
&\le\norm{T_{n}-W_{0}}_{p}\le C_{p}\frac{\beta}{\sqrt{n}}
+C_{p}\sqrt{n}
\exp\Big\{-\frac{c_{p}n}{\beta^{2}}\Big\}.
\end{aligned}
\]
This completes the proof.
\end{proof}

\subsection{Proof of Proposition \ref{gs:prop}}
\label{gs:subsec}
Throughout this subsection, $C$ denotes positive absolute constants.
Subscripts indicate the only parameters on which a constant may depend:
for example, $C_s$ depends only on $s$, and $C_{p,s}$ only on $p$ and $s$.
These constants may change from line to line. In particular, none
depends on the dimension $d$, the number of summands $n$, or the
choice of the invertible matrix $A$.

To prove \cref{gs:prop}, we use the transportation inequality of \cite[Proposition~2.1]{goldfeld2024limit} and
\cite[Supplementary Material, Lemma~5]{nietert2021smooth},
which builds on the earlier work by
\cite{dolbeault2009new}.

Let $\varphi_{d}$ denote the density of $N(0,I_{d})$.
For a measurable function $g$ taking scalar or vector values,
define
\begin{equation}\label{eq-ww-05}
\norm{g}_{p,\varphi}
=\Bigl\{\int_{\R^{d}}\abs{g(z)}^{p}
\varphi_{d}(z)^{1-p}\,\mathrm{d}z\Bigr\}^{1/p}.
\end{equation}
For $p>1$, put $q=p/(p-1)$. For an integrable scalar function
$g$ with $\int_{\R^d}g(z)\,\mathrm{d}z=0$, we write
$\|g\|_{-1,p;\varphi}$ for the homogeneous negative Sobolev norm
of the signed measure $g(z)\,dz$ relative to the standard Gaussian
measure, defined by
\begin{equation}\label{eq-ww-06}
\norm{g}_{-1,p;\varphi}
=\sup_{\substack{h\in C_c^\infty(\R^d)\\
\norm{\nabla h}_{L^q(\varphi_d)}\le1}}
\left|\int_{\R^d}h(z)g(z)\,\mathrm{d}z\right|,
\end{equation}
where $\norm{\nabla h}_{L^q(\varphi_d)}
=\{\int_{\R^d}\abs{\nabla h(z)}^q\varphi_d(z)\,\mathrm{d}z\}^{1/q}$.
The following is a direct application of
\cite[Proposition~2.1]{goldfeld2024limit},
with the reference measure and one endpoint both equal to
$\varphi_d(z)\,\mathrm{d}z$.  
\begin{lemma}\label{gs:flux-lemma}\label{gs:sobolev-lemma}
Let $p>1$, and let $f$ be a probability density on $\R^d$
with finite $p$th moment. Then
\begin{equation}\label{eq-ww-07}
\mathcal{W}_p\bigl(f(z)\,\mathrm{d}z,
\varphi_d(z)\,\mathrm{d}z\bigr)
\le p\norm{f-\varphi_d}_{-1,p;\varphi}.
\end{equation}
\end{lemma}

\begin{remark}
A related transportation inequality, commonly used in Stein's method, is
\ben{\label{eq:usualtransport}
\mathcal{W}_p\bigl(f(z)\,\mathrm{d}z,
\varphi_d(z)\,\mathrm{d}z\bigr)
\le\int_0^\infty
\Bigl\{\int_{\R^d}\abs{\nabla\log\rho_t(z)}^p
\rho_t(z)\varphi_d(z)\,\mathrm{d}z\Bigr\}^{1/p}
\,\mathrm{d}t,
}
where $\rho_t=P_t(f/\varphi_d)$ and $(P_t)_{t\ge0}$ is the
Ornstein--Uhlenbeck semigroup with generator
$\Delta-z\cdot\nabla$
; see \cite[Lemma~2]{otto2000general},
\cite[Eq.(3.8)]{LeNoPe15}, \cite[Eq.(18)]{Bonis2020} and \cite[Eq.(6.13)]{fang2023p}.
Both \cref{gs:sobolev-lemma} and \cref{eq:usualtransport} arise from the dynamical formulation of optimal transport.
However, a direct application of \cref{eq:usualtransport} using Bonis-type expansions (cf. \cite{Bonis2020}) involves higher moments that may not exist in our setting.

We instead use \cref{gs:sobolev-lemma} together with Lindeberg's swapping argument. The independent Gaussian component in \cref{eq-ww-03} gives explicit conditional densities, which allow
centering and covariance matching to cancel the low-order terms (cf. \cref{eq-wa-21}).
The remaining terms can then be estimated using third moments (cf. \cref{lem:aux-remainder}, \eqref{eq-wa-24} and \eqref{eq-wa-34}).
As far as we know, this is the first time that transportation inequalities are used for the self-normalized CLT. 
Not surprisingly, several ingredients have analogues in the one-dimensional
self-normalized Cram\'er-type moderate deviation literature,
notably splitting at unit size and using quadratically
damped exponential estimates; see
\citet[Lemmas~5.1 and~5.2]{jing2003self}.
In our proof, the increment is split into $\abs{y}\le1$
and $\abs{y}>1$: Taylor expansion is used in the former
case, while the quadratic contribution $yy^{\top}$ to the
normalization is retained in the latter
(cf.\ \eqref{eq-wa-18} and \eqref{eq:st-path}).
This permits both parts to be controlled by third moments.

We also remark that by the Gaussian Poincar\'e inequality, the right-hand side of \cref{eq-ww-07} is bounded by $C_p \|f-\varphi_d\|_{p,\varphi}$. Thus, an estimate of the stronger weighted $L^p$ norm in \eqref{eq-ww-05} would also suffice to bound the Wasserstein distance in \eqref{eq-ww-07}. In the proof of \cref{gs:prop}, we estimate the dual Sobolev norm directly.
\end{remark}

For an invertible matrix $A\in\R^{d\times d}$,
a positive definite matrix $\Lambda$,
a positive semidefinite matrix $V$,
and a vector $u\in\R^{d}$, define
\begin{equation}\label{eq-wa-10}
K_{A}(\Lambda,u,V;z)
=\det(\Lambda+V)^{1/2}
\varphi_{\Lambda}\bigl(
F(A,\Lambda+V)^{-1}z-u
\bigr),
\end{equation}
where $\varphi_{\Lambda}$ denotes the density of $N(0,\Lambda)$.
Note that $K_A(\Lambda,u,V;\cdot)$ is the density of the
Gaussian random vector
\[
F(A,\Lambda+V)(\Lambda^{1/2}Z_0+u),
\qquad Z_0\sim N(0,I_d).
\]
In the proof of \cref{gs:prop}, we will need to estimate
weighted norms $\norm{K_A(\Lambda,u,V;\cdot)g}_{p,\varphi}$ (recall \cref{eq-ww-05}),
where $g$ is a scalar- or vector-valued function arising
in the remainder estimates
(cf.\ \eqref{eq-wa-12} and \eqref{eq:st-vv}).
For the probability measure $\nu_p$ defined in
\eqref{eq-wa-28} below, we have
\ben{\label{eq-wa-29}
\norm{K_A(\Lambda,u,V;\cdot)g}_{p,\varphi}
=
\norm{K_A(\Lambda,u,V;\cdot)}_{p,\varphi}
\norm{g}_{L^p(\nu_p)}.
}
Thus, it suffices to bound the weighted norm of $K_A$
and the relevant moments of $g$ under $\nu_p$.
The following lemma prepares for such bounds.

\begin{lemma}\label{gs:gaussian-lemma}
Let $p\ge2$, and let $A\in\R^{d\times d}$ be an
invertible matrix. Let $\Lambda,V\in\R^{d\times d}$ be
symmetric matrices and let $u\in\R^{d}$ be
a vector satisfying
\[
\frac{1}{2}I_{d}\preceq\Lambda\preceq I_{d},
\qquad V\succeq0.
\]
Put $Q=\Lambda+V$ and $r:=r(z)=F(A,Q)^{-1}z-u$, where $F(A,Q)$ is defined by \eqref{eq:aux-FA}.
Let $\nu_{p}$ be the probability measure defined by
\begin{equation}\label{eq-wa-28}
\nu_{p}(\mathrm{d}z)
=
\frac{
K_{A}(\Lambda,u,V;z)^{p}\varphi_{d}(z)^{1-p}
}{
\norm{K_{A}(\Lambda,u,V;\cdot)}_{p,\varphi}^{p}
}\,\mathrm{d}z.
\end{equation}
Put
\begin{equation}\label{eq-wa-26}
 D_p=\frac{\det(\Lambda+pV)}{\det\Lambda},\qquad
 J_p=u^\top (\Lambda+pV)^{-1}u.
\end{equation}
Then
\begin{equation}\label{eq-wa-27}
 \norm{K_A(\Lambda,u,V;\cdot)}_{p,\varphi}\le D_p^{(p-1)/(2p)}\exp\{(p-1)J_p/2\}.
\end{equation}
Moreover, for every $s\ge2$, $b\in\R^d$, $M\in\R^{d\times d}$ and
symmetric $H\succeq0$, we have
\begin{equation}\label{eq-wa-31}
\begin{aligned}
 \norm{b^\top r}_{L^s(\nu_p)}&\le C_{p,s}|b|(1+J_p)^{1/2},\\
 \norm{Mz}_{L^s(\nu_p)}&\le C_{p,s}\norm M_{\HS}(1+J_p)^{1/2},\\
 \norm{\mathrm D_V\bigl(\log K_A(\Lambda,u,V;z)\bigr)[H]}_{L^s(\nu_p)}
 &\le C_{p,s}(1+\tr V)^{1/2}\tr(H)(1+J_p),
\end{aligned}
\end{equation}
where the moments are computed with respect to the probability measure $\nu_p$ of $z$.
\end{lemma}
\begin{proof}
By completing the square in $K_A(\Lambda,u,V;z)^p\varphi_d(z)^{1-p}$, we obtain
\ben{\label{eq:kernelnorm}
\norm{K_A(\Lambda,u,V;\cdot)}_{p,\varphi}=\left(\frac{\det Q}{\det\Lambda}\right)^{1/2}
 D_p^{-1/(2p)}\exp\{(p-1)J_p/2\}.
}
Since $Q\preceq\Lambda+pV$, this implies \eqref{eq-wa-27}. 

Completing the square in the exponent of
$K_{A}(\Lambda,u,V;z)^{p}\varphi_{d}(z)^{1-p}$
shows that both $z$ and $r$ are Gaussian under $\nu_{p}$, with the means and
covariances given by
\begin{equation}\label{eq-wa-30}
\begin{aligned}
\E_{\nu_{p}}z
&=
p\bigl(F(A,Q)^{-1}\bigr)^{\top}
(\Lambda+pV)^{-1}u,\\
\E_{\nu_{p}}r
&=(p-1)\Lambda(\Lambda+pV)^{-1}u,\\
\operatorname{Cov}_{\nu_{p}}(z)
&=
\Bigl\{
p\bigl(F(A,Q)^{-1}\bigr)^{\top}
\Lambda^{-1}F(A,Q)^{-1}
-(p-1)I_{d}
\Bigr\}^{-1}
\preceq I_{d},\\
\operatorname{Cov}_{\nu_{p}}(r)
&=Q(\Lambda+pV)^{-1}\Lambda
\preceq\Lambda,
\end{aligned}
\end{equation}
where $\E_{\nu_{p}}$ and $\operatorname{Cov}_{\nu_{p}}$
denote expectation and covariance under $\nu_{p}$,
respectively, and we used 
\be{
\bigl(F(A,Q)^{-1}\bigr)^\top\Lambda^{-1}F(A,Q)^{-1}
 \succeq \bigl(F(A,Q)^{-1}\bigr)^\top Q^{-1}F(A,Q)^{-1}
 = I_d  
}
by \eqref{eq-ac-06} and 
\be{
\Lambda\preceq Q, \quad p\Lambda^{-1}-(p-1)Q^{-1}\succeq\Lambda^{-1}
}
for the two covariance bounds.
Since $F(A,Q)^{-1}\bigl(F(A,Q)^{-1}\bigr)^\top=Q\preceq\Lambda+pV$ and
$\Lambda^2\preceq\Lambda\preceq\Lambda+pV$, it follows that
\ben{\label{eq:meanboundrz}
\max\bigl\{|\E_{\nu_p}r|,\,|\E_{\nu_p}z|\bigr\}
\le C_p\sqrt{J_p}.
}
Gaussian moment bounds now give the first two
inequalities in \eqref{eq-wa-31}.

For the last inequality in \cref{eq-wa-31}, differentiating the logarithm of \cref{eq-wa-10} gives (the two terms below come from the derivatives of the log determinant and the Gaussian exponent, respectively)
\ben{\label{eq:ellH}
 \ell_H:=\mathrm D_V\bigl(\log K_A(\Lambda,u,V;z)\bigr)[H]=\tfrac12\tr(Q^{-1}H)-r^\top\Lambda^{-1}\mathrm D_Q\bigl(F(A,Q)^{-1}\bigr)[H]z.
}
We will bound $|\E_{\nu_p} \ell_H|$ and $\|\ell_H-\E_{\nu_p} \ell_H\|_{L^s(\nu_p)}$ separately.

Differentiating
\[
\int_{\R^d}K_A(\Lambda,u,V;z)^p\varphi_d(z)^{1-p}\,\mathrm dz=\norm{K_A(\Lambda,u,V;\cdot)}_{p,\varphi}^p
\]
in the direction $H$, we can compute
\[
 \E_{\nu_p}\ell_H=\int_{\R^d}\ell_H(z)\,\nu_p(\mathrm dz)=\mathrm D_V\!\left(\log\norm{K_A(\Lambda,u,V;\cdot)}_{p,\varphi}\right)[H].
\]
By the exact formula \cref{eq:kernelnorm}, the terms in $\log\norm{K_A(\Lambda,u,V;\cdot)}_{p,\varphi}$ that depend on $V$ are
\[
 \tfrac12\log\det Q-\tfrac1{2p}\log\det(\Lambda+pV)
 +\tfrac{p-1}{2}u^\top(\Lambda+pV)^{-1}u.
\]
As $V$ varies in direction $H$, $Q$ varies in direction $H$ and
$\Lambda+pV$ in direction $pH$. Therefore,
\ben{\label{eq:Evpell}
\begin{aligned}
 \E_{\nu_p}\ell_H
 ={}&\tfrac12\tr\!\left(\bigl[Q^{-1}-(\Lambda+pV)^{-1}\bigr]H\right)-\tfrac{p(p-1)}2\,u^\top(\Lambda+pV)^{-1}H(\Lambda+pV)^{-1}u.
\end{aligned}
}
Since $I_d/2\preceq Q\preceq\Lambda+pV$, the matrix in square
brackets lies between $0$ and $2I_d$. Thus the first term in \cref{eq:Evpell} is between
$0$ and $\tr H$. For the second term in \cref{eq:Evpell}, $H\succeq0$ gives
\[
 u^\top(\Lambda+pV)^{-1}H(\Lambda+pV)^{-1}u
 \le (\tr H)\,|(\Lambda+pV)^{-1}u|^2
 \le 2(\tr H)J_p,
\]
where the last inequality follows from $(\Lambda+pV)^{-1}\preceq2I_d$
and \eqref{eq-wa-26}. Hence
\ben{\label{eq:meanbound}
|\E_{\nu_p}\ell_H|\le C_p\tr(H)(1+J_p).
}

Recall the expression of $\ell_H$ in \cref{eq:ellH}. 
Write $\mu_r=\E_{\nu_p}r$, $\mu_z=\E_{\nu_p}z$,
$r_c=r-\mu_r$, $z_c=z-\mu_z$, and put
\[
 T=\Lambda^{-1}\mathrm D_Q\bigl(F(A,Q)^{-1}\bigr)[H].
\]
The trace term in \cref{eq:ellH} is deterministic.
Centering the bilinear
term $r^\top Tz$ therefore gives
\ben{\label{eq:flucdecomp}
 -(\ell_H-\E_{\nu_p}\ell_H)
 =\bigl(r_c^\top Tz_c-\E_{\nu_p}[r_c^\top Tz_c]\bigr)
  +\mu_r^\top Tz_c+r_c^\top T\mu_z.
}
Since both marginal covariances of $z$ and $r$ are bounded by $I_d$ (cf. \cref{eq-wa-30}), the last two
terms in \cref{eq:flucdecomp} are centered scalar Gaussians with standard deviations at most
$|T^\top\mu_r|$ and $|T\mu_z|$, respectively. Their $L^s(\nu_p)$ norms
thus sum to at most $C_{p,s}\norm T_{\HS}\sqrt{J_p}$ by the bounds on
$|\mu_r|$ and $|\mu_z|$ (cf. \cref{eq:meanboundrz}).

For the first term on the right-hand side of \cref{eq:flucdecomp}, let $X=(r_c^\top,z_c^\top)^\top$ and
$\Sigma_X=\Cov_{\nu_p}(X)$. For any $a,b\in\R^d$, since marginal covariances of $z$ and $r$ are bounded by $I_d$, Cauchy--Schwarz gives
\[
 \operatorname{Var}_{\nu_p}(a^\top r_c+b^\top z_c)
 \le (|a|+|b|)^2\le 2(|a|^2+|b|^2),
\]
so $\norm{\Sigma_X}_{\op}\le2$. The symmetric matrix
\[
 L=\tfrac12\begin{pmatrix}0&T\\ T^\top&0\end{pmatrix}
\]
satisfies $X^\top LX=r_c^\top Tz_c$ and
$\norm L_{\HS}=\norm T_{\HS}/\sqrt2$.
For a standard Gaussian vector $G$ and any symmetric matrix $U$, considering an independent copy $G'$ of $G$ and using the independence of $G-G'$ and $G+G'$, we have
\bes{
 &\norm{G^\top UG-\E(G^\top UG)}_s
 =\norm{\E[G^\top UG-G'^\top UG' \mid G]}_s\\
 \leq& \norm{G^\top UG- G'^\top UG'}_s=\norm{(G-G')^\top U(G+G')}_s \\
 \le& C_s\norm{|U(G+G')|}_s\leq  C_s\norm U_{\HS},
}
where we used \cref{eq-tc-04} in the last inequality.
Since $X$ has the same law as $\Sigma_X^{1/2}G$, applying this estimate
with $U=\Sigma_X^{1/2}L\Sigma_X^{1/2}$ yields
\[
 \norm{r_c^\top Tz_c-\E_{\nu_p}[r_c^\top Tz_c]}_{L^s(\nu_p)}
 \le C_s\norm{\Sigma_X}_{\op}\norm L_{\HS}\le C_s\norm T_{\HS}.
\]
Combining the above estimates for the right-hand side of \cref{eq:flucdecomp}, we obtain
\ben{\label{eq:fluxbound}
 \norm{\ell_H-\E_{\nu_p}\ell_H}_{L^s(\nu_p)}
 \le C_{p,s}\norm T_{\HS}(1+\sqrt{J_p}).
}
Finally, $\norm{\Lambda^{-1}}_{\op}\le2$ and \eqref{eq-ac-02} with
$j=1$ and $a=1/2$ give
\[
 \norm T_{\HS}
 \le 2\norm{\mathrm D_Q\bigl(F(A,Q)^{-1}\bigr)[H]}_{\HS}
 \le C\norm Q_{\op}^{1/2}\norm H_{\HS}
 \le C(1+\tr V)^{1/2}\tr H,
\]
where we used $Q=\Lambda+V$, $\Lambda\preceq I_d$, and $V,H\succeq0$.

Adding the mean and fluctuation bounds in \cref{eq:meanbound} and \cref{eq:fluxbound} and using
$1+\sqrt{J_p}\le2(1+J_p)$ proves the last inequality in \eqref{eq-wa-31}.
\end{proof}

Lemma~\ref{gs:gaussian-lemma} bounds the Gaussian kernel and its
logarithmic derivative for fixed $u$ and $V$. In the proof of
\cref{gs:prop}, we must average these bounds over the observations
not yet replaced (cf. \cref{eq-wa-01}). The following lemma controls the determinant and
exponential factors in \eqref{eq-wa-27} together with the factor
$(1+\tr V)^{1/2}$ in \eqref{eq-wa-31}, using only a bound on the
sum of the second moments of those observations. Thus the third
moment in the one-step bound \eqref{eq-wa-04} comes only from the observation replaced at each Lindeberg swapping step.

\begin{lemma}\label{lem:aux-remainder}
Let $q\ge2$ and let $X_{1},\dots,X_{m}$ be independent centered
random vectors in $\R^{d}$ satisfying
\[
q\sum_{i=1}^{m}\E\abs{X_{i}}^{2}\le\frac{1}{32}.
\]
Let $\Lambda$ be a deterministic symmetric matrix satisfying
$\Lambda\succeq\frac{1}{2}I_{d}$. Put
\[
S=\sum_{i=1}^{m}X_{i},\qquad
V=\sum_{i=1}^{m}X_{i}X_{i}^{\top},
\qquad
J_{q}=S^{\top}(\Lambda+qV)^{-1}S,\qquad
D_{q}=\frac{\det(\Lambda+qV)}{\det\Lambda}.
\]
Then
\begin{equation}\label{eq-ab-01c}
 \E\!\left[(1+\tr V)^{1/2}D_q^{(q-1)/(2q)}
      \exp\{13qJ_q/20\}\right]\le C,
\end{equation}
where $C$ is an absolute constant.
\end{lemma}

\begin{proof}
Put $\Sigma=\E V$. We first establish the estimate without the square-root factor $(1+\tr V)^{1/2}$, at a slightly larger exponential coefficient:
\begin{equation}\label{eq-ab-01b}
 \E\bigl[D_q^{(q-1)/(2q)}\exp\{2qJ_q/3\}\bigr]\le C.
\end{equation}
From the elementary inequality $\exp(x-x^2/8)\le 1+x+x^2$,
independence and centering, we have, for $\theta\in\R^d$,
\ben{\label{eq-ab-03}
 \E\exp\{\theta^\top S-\theta^\top V\theta/8\}
 \le\prod_i\{1+\E(\theta^\top X_i)^2\}
 \le\exp\{\theta^\top\Sigma\theta\}.
}
Since $\Lambda\succeq\frac{1}{2}I_{d}$ and
$q\operatorname{tr}(\Sigma)\le 1/32$, we have
\[
\operatorname{tr}\bigl(
8q\Lambda^{-1/2}\Sigma\Lambda^{-1/2}
\bigr)
\le16q\operatorname{tr}(\Sigma)
\le\frac{1}{2}.
\]
Thus the eigenvalues of $8q\Lambda^{-1/2}\Sigma\Lambda^{-1/2}$
are nonnegative and have sum at most $1/2$, so
\[
\det\bigl(I_{d}-8q\Lambda^{-1/2}\Sigma\Lambda^{-1/2}\bigr)
\ge
1-\operatorname{tr}\bigl(8q\Lambda^{-1/2}\Sigma\Lambda^{-1/2}\bigr)
\ge\frac{1}{2}.
\]
Integrating \eqref{eq-ab-03} with respect to $\theta$
against the density of $N(0,4q\Lambda^{-1})$,
and using Tonelli's theorem and completing the square, we obtain
\begin{equation}\label{eq-ab-04}
 \E[D_q^{-1/2}\exp\{2qJ_q\}]
 \le\det(I_d-8q\Lambda^{-1/2}\Sigma\Lambda^{-1/2})^{-1/2}
 \le\sqrt2.
\end{equation}
Since $V=\sum_{i=1}^{m}X_{i}X_{i}^{\top}$,
by the multiplicative property of determinants and
Sylvester's determinant identity, we have
\[
\begin{aligned}
D_{q}
&=\frac{\det\Bigl(
\Lambda^{1/2}
\bigl(I_{d}+q\Lambda^{-1/2}V\Lambda^{-1/2}\bigr)
\Lambda^{1/2}
\Bigr)}{\det\Lambda}\\
&=\det\bigl(I_{d}+q\Lambda^{-1/2}V\Lambda^{-1/2}\bigr)\\
&=\det\bigl(I_{m}
+q(X_{i}^{\top}\Lambda^{-1}X_{j})_{1\le i,j\le m}\bigr)\\
&\le\prod_{i=1}^{m}
\bigl(1+qX_{i}^{\top}\Lambda^{-1}X_{i}\bigr),
\end{aligned}
\]
where the last inequality follows from Hadamard's inequality.
By independence, the inequality $1+x\le e^{x}$, and
$\Lambda^{-1}\preceq2I_{d}$, we obtain
\begin{align}\label{eq-ab-05}
\begin{aligned}
\E D_{q}
&\le\prod_{i=1}^{m}
\bigl(1+q\E[X_{i}^{\top}\Lambda^{-1}X_{i}]\bigr)\le\exp\bigl\{q\operatorname{tr}(\Lambda^{-1}\Sigma)\bigr\}
\le\exp\Bigl\{\frac{1}{16}\Bigr\}.
\end{aligned}
\end{align}
By H\"{o}lder's inequality and Jensen's inequality, we have
\begin{align*}
&\E\Bigl[D_{q}^{(q-1)/(2q)}
\exp\Bigl\{\frac{2q}{3}J_{q}\Bigr\}\Bigr]\\
&\quad=
\E\Bigl[
\bigl(D_{q}^{-1/2}\exp\{2qJ_{q}\}\bigr)^{1/3}
D_{q}^{(q-1)/(2q)+1/6}
\Bigr]\\
&\quad\le
\Bigl\{\E\bigl[D_{q}^{-1/2}\exp\{2qJ_{q}\}\bigr]\Bigr\}^{1/3}
\bigl(\E D_{q}^{1-3/(4q)}\bigr)^{2/3}\\
&\quad\le
\Bigl\{\E\bigl[D_{q}^{-1/2}\exp\{2qJ_{q}\}\bigr]\Bigr\}^{1/3}
(\E D_{q})^{2/3-1/(2q)}
\le C,
\end{align*}
where the last inequality follows from \eqref{eq-ab-04}
and \eqref{eq-ab-05}.
This proves \eqref{eq-ab-01b}.

To include the square-root factor $(1+\tr V)^{1/2}$, observe that
\ben{\label{eq:trVbound}
 (1+\tr V)^{1/2}-1
 =\frac{\sum_i|X_i|^2}{1+\sqrt{1+\tr V}}
 \le \sum_i\frac{|X_i|^2}{\sqrt{1+|X_i|^2}}.
}
For each $i$, define $J_{q,-i}$ and $D_{q,-i}$
in the same way as $J_{q}$ and $D_{q}$,
respectively, but with $X_{i}$ omitted.
 Thus,
\[
\begin{aligned}
J_{q,-i}
&=(S-X_{i})^{\top}
\bigl(\Lambda+q(V-X_{i}X_{i}^{\top})\bigr)^{-1}(S-X_{i}),\\
D_{q,-i}
&=\frac{\det\bigl(\Lambda+q(V-X_{i}X_{i}^{\top})\bigr)}
{\det\Lambda}.
\end{aligned}
\]
By the matrix determinant lemma and
$\Lambda^{-1}\preceq2I_{d}$, we have
\begin{align*}
D_{q}
&=D_{q,-i}\Bigl\{
1+qX_{i}^{\top}
\bigl(\Lambda+q(V-X_{i}X_{i}^{\top})\bigr)^{-1}X_{i}
\Bigr\}\\
&\le D_{q,-i}(1+2q\abs{X_{i}}^{2}).
\end{align*}
Also,
$qX_iX_i^\top\preceq\Lambda+qV$ implies
$X_i^\top(\Lambda+qV)^{-1}X_i\le1/q$.

For every $\delta>0$, expanding
$S=(S-X_{i})+X_{i}$ and applying the
Cauchy--Schwarz and Young inequalities, we obtain
\begin{align*}
J_{q}
&=(S-X_{i})^{\top}(\Lambda+qV)^{-1}(S-X_{i})+2(S-X_{i})^{\top}(\Lambda+qV)^{-1}X_{i}
+X_{i}^{\top}(\Lambda+qV)^{-1}X_{i}\\
&\le(1+\delta)(S-X_{i})^{\top}
(\Lambda+qV)^{-1}(S-X_{i})+(1+\delta^{-1})X_{i}^{\top}
(\Lambda+qV)^{-1}X_{i}\\
&\le(1+\delta)J_{q,-i}
+\frac{1+\delta^{-1}}{q},
\end{align*}
where the last inequality follows from
$(\Lambda+qV)^{-1}
\preceq
\bigl(\Lambda+q(V-X_{i}X_{i}^{\top})\bigr)^{-1}$
and
$X_{i}^{\top}(\Lambda+qV)^{-1}X_{i}\le1/q$.
Take $\delta=1/64$, so that $(13/20)(1+\delta)<2/3$.
Using the above bounds on $D_q$ and $J_q$, and the independence
of $X_i$ and $(D_{q,-i},J_{q,-i})$, we obtain
\begin{align*}
&\E\!\left[
  \frac{|X_i|^2}{\sqrt{1+|X_i|^2}}
  D_q^{(q-1)/(2q)}\exp\!\left\{\frac{13q}{20}J_q\right\}\right]\\
&\quad\le \exp\!\left\{\frac{13}{20}(1+\delta^{-1})\right\}
  \E\!\left[|X_i|^2\frac{(1+2q|X_i|^2)^{(q-1)/(2q)}}
                         {\sqrt{1+|X_i|^2}}\right]\\
&\qquad\quad\times
  \E\!\left[D_{q,-i}^{(q-1)/(2q)}
       \exp\!\left\{\frac{13q}{20}(1+\delta)J_{q,-i}\right\}\right]\\
&\quad\le C\E\!\left[|X_i|^2\frac{(1+2q|X_i|^2)^{(q-1)/(2q)}}
                                  {\sqrt{1+|X_i|^2}}\right]
 \le C(2q)^{(q-1)/(2q)}\E|X_i|^2,
\end{align*}
where the second inequality followed from \eqref{eq-ab-01b} applied with
$X_i$ omitted and the last inequality used
$1+2q|X_i|^2\le 2q(1+|X_i|^2)$ and $(q-1)/(2q)<1/2$.
Summing over $i$ and using \cref{eq:trVbound}, $q\operatorname{tr}(\Sigma)\le 1/32$, and
\eqref{eq-ab-01b}, we obtain \eqref{eq-ab-01c}.
\end{proof}

Now, we are ready to prove  Proposition~\ref{gs:prop}.

\begin{proof}[Proof of Proposition~\ref{gs:prop}]
Fix a deterministic invertible matrix $A\in\R^{d\times d}$.
For $0\le i\le n$, put
\begin{equation}\label{eq-wa-01}
D^{(i)}=D+\sum_{j=1}^{i}\Gamma_{j},\qquad
U_{i}=\sum_{j=i+1}^{n}\eta_{j},\qquad
V_{i}=\sum_{j=i+1}^{n}\eta_{j}\eta_{j}^{\top},
\end{equation}
where empty sums are understood to be zero.
Define
\begin{equation}\label{eq-wa-02}
W_{A,i}
=F(A,D^{(i)}+V_{i})(\bigl(D^{(i)}\bigr)^{1/2}Z_{0}+U_{i}),
\end{equation}
and let $f_{i}$ denote the probability density of $W_{A,i}$.
By \eqref{eq-ac-06} and the Cauchy--Schwarz inequality,
\[
\begin{aligned}
\abs{W_{A,i}}
&\le\{U_i^\top(D^{(i)}+V_i)^{-1}U_i\}^{1/2}
+\norm{F(A,D^{(i)}+V_i)\bigl(D^{(i)}\bigr)^{1/2}}_{\op}\abs{Z_0}\\
&\le\sqrt{n-i}+\abs{Z_0}.
\end{aligned}
\]
Thus all these distributions have finite $p$th moments.
Moreover, $W_{A,0}=W_A$, whereas $D^{(n)}=I_d$ and $U_n=V_n=0$.
Since $F(A,I_d)$ is orthogonal, $f_n=\varphi_d$, and hence
\begin{equation}\label{eq-wa-03}
f_0-\varphi_d=\sum_{i=1}^n(f_{i-1}-f_i).
\end{equation}
We shall prove that, for each $1\le i\le n$,
\begin{equation}\label{eq-wa-04}
\norm{f_{i-1}-f_i}_{-1,p;\varphi}
\le C_p\E\abs{\eta_i}^3.
\end{equation}
The triangle inequality then gives
\begin{equation}\label{eq-wa-05}
\norm{f_0-\varphi_d}_{-1,p;\varphi}
\le\sum_{i=1}^n\norm{f_{i-1}-f_i}_{-1,p;\varphi}
\le C_p\gamma.
\end{equation}
Consequently, Lemma~\ref{gs:sobolev-lemma} yields
\begin{equation}\label{eq-wa-05a}
\mathcal{W}_p(W_A,Z)
\le p\norm{f_0-\varphi_d}_{-1,p;\varphi}
\le C_p\gamma,
\end{equation}
as required.

Fix $1\le i\le n$ and $h\in C_c^\infty(\R^d)$ with
$\norm{\nabla h}_{L^q(\varphi_d)}\le1$ (recall \cref{eq-ww-06}), where $q=p/(p-1)$.
We divide the proof of \eqref{eq-wa-04} into two steps.

\medskip
\noindent
{\it Step 1. Expansion against a test function.}
Let $K_A$ be defined by \eqref{eq-wa-10}, and put
\[
\Psi_h(\Lambda,u,V)
=\int_{\R^d}h(z)K_A(\Lambda,u,V;z)\,\mathrm{d}z.
\]
As noted below its definition in \cref{eq-wa-10}, $K_A(\Lambda,u,V;\cdot)$
is the density of $F(A,\Lambda+V)(\Lambda^{1/2}Z_0+u)$.
Conditioning on $\eta_{i+1},\dots,\eta_n$ therefore gives
$f_i(z)=\E[K_A(D^{(i)},U_i,V_i;z)]$ and
\begin{equation}\label{eq-wa-11}
\begin{aligned}
\int_{\R^d}h(z)\{f_{i-1}(z)-f_i(z)\}\,\mathrm{d}z
=\E\bigl[&\Psi_h(D^{(i-1)},U_i+\eta_i,V_i+\eta_i\eta_i^\top)\\
&-\Psi_h(D^{(i-1)}+\Gamma_i,U_i,V_i)\bigr].
\end{aligned}
\end{equation}
We compare the two terms in \eqref{eq-wa-11} by expanding both about
$(D^{(i-1)},u,V)$. Because $\E \eta_i=0$ and $\Gamma_i=\Cov(\eta_i)$, we have
\begin{equation}\label{eq-wa-21}
\begin{aligned}
 \E_{\eta_i}\mathrm D_u\Psi_h(D^{(i-1)},u,V)[\eta_i]&=0,\\
 \E_{\eta_i}\mathrm D_\Lambda\Psi_h(D^{(i-1)},u,V)[\eta_i\eta_i^\top]
 &=\mathrm D_\Lambda\Psi_h(D^{(i-1)},u,V)[\Gamma_i],
\end{aligned}
\end{equation}
and hence
\[
 \int_{\R^d}h(z)\{f_{i-1}(z)-f_i(z)\}\,\mathrm dz
 =\E\bigl[R_{i,1}(h;U_i,V_i;\eta_i)-R_{i,2}(h;U_i,V_i)\bigr],
\]
where
\begin{equation}\label{eq-wa-17}
\begin{aligned}
 R_{i,1}(h;u,V;y)
 & =\Psi_h(D^{(i-1)},u+y,V+yy^\top)-\Psi_h(D^{(i-1)},u,V)\\
 &\quad-\mathrm D_u\Psi_h(D^{(i-1)},u,V)[y]
       -\mathrm D_\Lambda\Psi_h(D^{(i-1)},u,V)[yy^\top],\\
 R_{i,2}(h;u,V)
 & =\Psi_h(D^{(i-1)}+\Gamma_i,u,V)-\Psi_h(D^{(i-1)},u,V)\\
 &\quad-\mathrm D_\Lambda\Psi_h(D^{(i-1)},u,V)[\Gamma_i].
\end{aligned}
\end{equation}
By independence, it therefore suffices to prove,
uniformly over the test functions $h$ and for each deterministic $y$,
\begin{equation}\label{eq-wa-24}
\begin{aligned}
 \E|R_{i,1}(h;U_i,V_i;y)|&\le C_p|y|^3,\\
 \E|R_{i,2}(h;U_i,V_i)|&\le C_p(\tr\Gamma_i)^2,
\end{aligned}
\end{equation}
where the expectations are over $(U_i,V_i)$. Indeed,
using $\tr\Gamma_i=\E|\eta_i|^2\le\tr\Theta$, we obtain
\begin{equation}\label{eq-wa-25}
 (\tr\Gamma_i)^2\le(\tr\Theta)^{1/2}(\E|\eta_i|^2)^{3/2}
 \le(\tr\Theta)^{1/2}\E|\eta_i|^3.
\end{equation}
Taking the supremum over $h$ as in \eqref{eq-ww-06} gives \eqref{eq-wa-04}.

\medskip
\noindent
{\it Step 2. Bounds for the two remainders $R_{i,1}$ and $R_{i,2}$.}

\smallskip
\noindent
{\it (i) Derivative computation.}
We first compute the derivatives of $\Psi_h(\Lambda,u,V)$.
For deterministic $\Lambda,u,V$, let $v\in\R^d$ and symmetric $H\succeq0$ be fixed
directions. In $\mathrm D_Q F(A,\Lambda+V)[H]$, the derivative acts on
the second argument of $F$ and is evaluated at $\Lambda+V$.
Differentiating the Gaussian expectation defining $\Psi_h(\Lambda,u,V)$ gives
\begin{equation}\label{eq-wa-12}
\begin{aligned}
 \mathrm D_u\Psi_h(\Lambda,u,V)[v]
 &=\int_{\R^d}\nabla h(z)^\top F(A,\Lambda+V)v\,
             K_A(\Lambda,u,V;z)\,\mathrm dz,\\
 \mathrm D_V\Psi_h(\Lambda,u,V)[H]
 &=\int_{\R^d}\nabla h(z)^\top
    \bigl(\mathrm D_Q F(A,\Lambda+V)[H]\bigr)F(A,\Lambda+V)^{-1}z\,
    K_A(\Lambda,u,V;z)\,\mathrm dz.
\end{aligned}
\end{equation}
To compute $\mathrm D_\Lambda\Psi_h$, rewrite
\[
 \Psi_h(\Lambda,u,V)
 =\int_{\R^d}h\bigl(F(A,\Lambda+V)x\bigr)
             \varphi_\Lambda(x-u)\,\mathrm dx.
\]
When $\Lambda$ varies in direction $H$, differentiating the first
factor gives exactly $\mathrm D_V\Psi_h(\Lambda,u,V)[H]$ after
integration, since this factor depends on $\Lambda$ and $V$ only
through their sum. For the second factor, the Gaussian heat equation
gives
\[
 \mathrm D_\Lambda\varphi_\Lambda(x-u)[H]
 =\tfrac12\sum_{a,b=1}^d H_{ab}\,
   \partial_{u_a}\partial_{u_b}\varphi_\Lambda(x-u).
\]
This yields 
\besn{\label{eq-wa-14a}
\mathrm D_\Lambda\Psi_h(\Lambda,u,V)[H]
 & =\mathrm D_V\Psi_h(\Lambda,u,V)[H]
   +\tfrac12\sum_{a,b=1}^d H_{ab}\,\partial_{u_a u_b}\Psi_h(\Lambda,u,V).
}
Differentiating it once more
in the same direction and commuting the mixed derivatives yields
\begin{equation}\label{eq-wa-14b}
\begin{aligned}
 \mathrm D_\Lambda^2\Psi_h(\Lambda,u,V)[H,H]
 & =\mathrm D_V^2\Psi_h(\Lambda,u,V)[H,H]\\
 &\quad+\sum_{a,b=1}^d H_{ab}\,\partial_{u_a u_b}
          \bigl(\mathrm D_V\Psi_h(\Lambda,u,V)[H]\bigr)\\
 &\quad+\tfrac14\sum_{a,b,c,e=1}^d H_{ab}H_{ce}\,
          \partial_{u_a u_b u_c u_e}\Psi_h(\Lambda,u,V).
\end{aligned}
\end{equation}

\smallskip
\noindent
{\it (ii) Derivative estimates.}
We next establish the derivative estimates used to bound both remainders $R_{i,1}$ and $R_{i,2}$.
Let $I_d/2\preceq\Lambda\preceq I_d$ and $V\succeq0$, and let $D_p$ and
$J_p$ be as in \eqref{eq-wa-26}, evaluated at $(\Lambda,u,V)$.
Let $H$ be a symmetric positive semidefinite matrix (we will let $H=y y^\top$ or $H=\Gamma_i$). In the mixed derivative below, the
directions before the semicolon act on $u$ and the direction after it
acts on $V$. We claim that
\begin{equation}\label{eq:st-der}
\begin{aligned}
 &|\mathrm D_u^k\Psi_h(\Lambda,u,V)[v_1,\ldots,v_k]|\\
 &\quad\le C_p D_p^{(p-1)/(2p)}\exp\{3pJ_p/5\}
       \prod_{j=1}^k|v_j|, \qquad 1\le k\le4,\\
 &|\mathrm D_u^k\mathrm D_V\Psi_h(\Lambda,u,V)[v_1,\ldots,v_k;H]|\\
 &\quad\le C_p D_p^{(p-1)/(2p)}\exp\{3pJ_p/5\}\,\tr(H)
       \prod_{j=1}^k|v_j|, \qquad 0\le k\le2,\\
 &|\mathrm D_V^2\Psi_h(\Lambda,u,V)[H,H]|
  +|\mathrm D_\Lambda^2\Psi_h(\Lambda,u,V)[H,H]|\\
 &\quad\le C_p(1+\tr V)^{1/2}D_p^{(p-1)/(2p)}\exp\{3pJ_p/5\}\,(\tr H)^2,
\end{aligned}
\end{equation}
where for $k=0$, the empty product $\prod_{j=1}^0 |v_j|$ equals 1.
The key to these estimates is to use \eqref{eq-wa-12} before taking
further derivatives. Thus the
normalization $\|\nabla h\|_{L^q(\varphi_d)}\le1$ in \cref{eq-ww-06} suffices even for
the higher-order derivatives of $\Psi_h(\Lambda,u,V)$.
Indeed, by the normalization of $h$, H\"older's inequality, \eqref{eq-wa-29} and \eqref{eq-wa-27}, we have
\besn{\label{eq:boundbyg}
 &\left|\int_{\R^d}\nabla h(z)^\top g(z)K_A(\Lambda,u,V;z)\,\mathrm dz\right|\\
 \le& \norm{K_A(\Lambda,u,V;\cdot)}_{p,\varphi}\norm{g}_{L^p(\nu_p)}\\
 \leq &\norm{g}_{L^p(\nu_p)} D_p^{(p-1)/(2p)}\exp\{(p-1)J_p/2\}
}
and it remains to bound $\norm{g}_{L^p(\nu_p)}$ for $g(z)$ appearing in the derivatives.

Recall from \cref{eq-wa-10} that
\be{
K_{A}(\Lambda,u,V;z)
=\det(\Lambda+V)^{1/2}
\varphi_{\Lambda}\bigl(
F(A,\Lambda+V)^{-1}z-u
\bigr).
}
At fixed $z$, the mean $u$ enters $K_A$ only through
$r=F(A,\Lambda+V)^{-1}z-u$. Thus
\[
 \mathrm D_u K_A(\Lambda,u,V;z)[v]
 =K_A(\Lambda,u,V;z)\,v^\top\Lambda^{-1}r,
 \qquad
 \mathrm D_u(v^\top\Lambda^{-1}r)[w]=-v^\top\Lambda^{-1}w.
\]
Consequently, each further  derivative with respect to $u$ either introduces a linear
form $v_j^\top\Lambda^{-1}r$ or replaces one such form by a scalar
$-v_j^\top\Lambda^{-1}v_\ell$. Each direction occurs exactly once in
every term. By \eqref{eq-wa-31} and $\|\Lambda^{-1}\|_{\op}\le2$,
\[
 \|v_j^\top\Lambda^{-1}r\|_{L^s(\nu_p)}
 \le C_{p,s}|v_j|(1+J_p)^{1/2},\qquad
 |v_j^\top\Lambda^{-1}v_\ell|\le 2|v_j|\,|v_\ell|.
\]
In the first identity of \eqref{eq-wa-12} with $v$ replaced by $v_1$, the vector
$F(A,\Lambda+V)v_1$ does not involve $u$ and has length at most
$\sqrt2\,|v_1|$ by \eqref{eq-ac-06}. Thus the $k-1$ further
derivatives act only on $K_A$. 
Applying H\"older's inequality to the products therefore bounds the $L^p(\nu_p)$ norm of the corresponding function $g$ appearing in \cref{eq:boundbyg} by 
\ben{\label{eq:case1}
C_p(1+J_p)^{(k-1)/2}\prod_{j=1}^k|v_j|
 \quad(1\le k\le4).
}

For the second identity of \cref{eq-wa-12}, the vector
multiplying the kernel also does not involve $u$, but depends on $z$.
By \eqref{eq-ac-01} and $H\succeq0$,
\[
 \norm{\bigl(\mathrm D_Q F(A,\Lambda+V)[H]\bigr)
       F(A,\Lambda+V)^{-1}}_{\HS}
 \le C\norm{H}_{\HS}\le C\tr(H).
\]
Hence \eqref{eq-wa-31} bounds the $L^s(\nu_p)$ norm of this matrix
applied to $z$ by $C_{p,s}\tr(H)(1+J_p)^{1/2}$.
Applying H\"older's inequality to the products again 
therefore bounds the $L^p(\nu_p)$ norm of the corresponding function $g$ appearing in \cref{eq:boundbyg} by
\ben{\label{eq:case2}
 C_p\tr(H)(1+J_p)^{(k+1)/2}\prod_{j=1}^k|v_j|
 \quad(0\le k\le2).
}
Both exponents of $1+J_p$ in \cref{eq:case1} and \cref{eq:case2} are at most
$3/2$. Combining \cref{eq:boundbyg} with
\[
 (1+x)^{3/2}\exp\{(p-1)x/2\}\le C_p\exp\{3px/5\},\qquad x\ge0,
\]
we obtain the first two bounds in \eqref{eq:st-der}.

To prove the last bound in \eqref{eq:st-der}, differentiate the second
identity in \eqref{eq-wa-12} once more in the direction $H$. The
product rule gives
\begin{equation}\label{eq:st-vv}
\begin{aligned}
 &\mathrm D_V^2\Psi_h(\Lambda,u,V)[H,H]\\
 =&\int_{\R^d}\nabla h(z)^\top\Bigl\{
    \mathrm D_V\!\left[
       \bigl(\mathrm D_Q F(A,\Lambda+V)[H]\bigr)F(A,\Lambda+V)^{-1}
    \right][H]z\\
 &\quad+
    \bigl(\mathrm D_Q F(A,\Lambda+V)[H]\bigr)F(A,\Lambda+V)^{-1}z\,
    \mathrm D_V\bigl(\log K_A(\Lambda,u,V;z)\bigr)[H]
    \Bigr\}K_A(\Lambda,u,V;z)\,\mathrm dz.
\end{aligned}
\end{equation}
Differentiating the matrix product, with $H$ held fixed, yields
\besn{\label{eq:twoterms}
 &\mathrm D_V\!\left[
    \bigl(\mathrm D_Q F(A,\Lambda+V)[H]\bigr)F(A,\Lambda+V)^{-1}
  \right][H]\\
 &\quad=\bigl(\mathrm D_Q^2 F(A,\Lambda+V)[H,H]\bigr)F(A,\Lambda+V)^{-1}
 -\Bigl(\bigl(\mathrm D_Q F(A,\Lambda+V)[H]\bigr)F(A,\Lambda+V)^{-1}\Bigr)^2.
}
By \eqref{eq-ac-01} with $j=2$ and $j=1$, respectively, and using submultiplicativity of the Hilbert--Schmidt norm for the square, the two terms
on the right-hand side of \cref{eq:twoterms} have Hilbert--Schmidt norms at most $C(\tr H)^2$.
By \eqref{eq-wa-31},
\[
\begin{aligned}
 \norm{\bigl(\mathrm D_Q F(A,\Lambda+V)[H]\bigr)F(A,\Lambda+V)^{-1}z}_{L^{2p}(\nu_p)}
 &\le C_p\tr(H)(1+J_p)^{1/2},\\
 \norm{\mathrm D_V\bigl(\log K_A(\Lambda,u,V;z)\bigr)[H]}_{L^{2p}(\nu_p)}
 &\le C_p(1+\tr V)^{1/2}\tr(H)(1+J_p).
\end{aligned}
\]
The bound on
$|\mathrm D_V^2\Psi_h(\Lambda,u,V)[H,H]|$ in \cref{eq:st-der} then follows from \cref{eq:boundbyg}. 

Finally, we bound $|\mathrm D_\Lambda^2\Psi_h(\Lambda,u,V)[H,H]|$ using \cref{eq-wa-14b}. 
Because we have already bounded the first term on the right-hand side of \cref{eq-wa-14b}, it remains to bound the second and third terms.
Since $H$ is symmetric and positive semidefinite, we can write
$H=\sum_j\lambda_j e_je_j^\top$ in an orthonormal eigenbasis. In \eqref{eq-wa-14b}, we apply the second estimate
in \eqref{eq:st-der} with $k=2$ to the second term, and the
first estimate with $k=4$ to the third term. Since
$\sum_j\lambda_j=\tr H$ and $\lambda_j\ge0$, the second and third terms on the right-hand side of \cref{eq-wa-14b} are
bounded by $C_pD_p^{(p-1)/(2p)}\exp\{3pJ_p/5\}\,(\tr H)^2$. This proves \eqref{eq:st-der}.

For later use, take $(u,V)=(U_i,V_i)$ in $D_p,J_p$. For any
deterministic $I_d/2\preceq\Lambda\preceq I_d$, the condition \eqref{eq-ww-02}
gives $p\sum_{j>i}\E|\eta_j|^2\le1/64$. Hence
Lemma~\ref{lem:aux-remainder} with $q=p$ gives
\begin{equation}\label{eq-wa-34}
 \E\!\left[(1+\tr V_i)^{1/2}D_p^{(p-1)/(2p)}e^{13pJ_p/20}\right]\le C.
\end{equation}

\smallskip
\noindent
{\it (iii) Upper bounds for $R_{i,1}$ and $R_{i,2}$.}
In bounding $R_{i,1}$, we
first suppose $|y|\le1$. Put $H=yy^\top$.
The remainder in \eqref{eq-wa-17} can be computed as
\begin{equation}\label{eq-wa-18}
\begin{aligned}
 R_{i,1}(h;u,V;y)
 ={}&\tfrac12\int_0^1(1-s)^2
       \mathrm D_u^3\Psi_h(D^{(i-1)},u+sy,V)[y,y,y]\,\mathrm ds\\
 &+\int_0^1\mathrm D_u\mathrm D_V\Psi_h(D^{(i-1)},u+sy,V)[y;yy^\top]\,\mathrm ds\\
 &+\int_0^1(1-t)\mathrm D_V^2\Psi_h(D^{(i-1)},u+y,V+t yy^\top)
              [yy^\top,yy^\top]\,\mathrm dt.
\end{aligned}
\end{equation}
Then the direction factors corresponding to $\prod |v_j|$ and $(\tr H)^2$ in \eqref{eq:st-der} are respectively
$|y|^3$, $|y|\tr H=|y|^3$ and $(\tr H)^2=|y|^4\le |y|^3$.
To control the factors in front of these direction factors in \cref{eq:st-der}, evaluate $D_p,J_p$ at $(D^{(i-1)},u,V)$ and
denote their values at $(D^{(i-1)},u+sy,V+tH)$ by $D_{p,t},J_{p,s,t}$.
For $0\le s,t\le1$ the matrix determinant lemma and Young's inequality, together with $|y|\leq 1$, give
\[
 D_{p,t}\le D_p(1+2p|y|^2),\qquad
 J_{p,s,t}\le\tfrac{17}{16}J_p+34.
\]
Also $1+\tr(V+tH)\le2(1+\tr V)$. 
Combining \cref{eq:st-der} with the above bounds, we obtain
\be{
|R_{i,1}(h;u,V;y)|\leq C_p|y|^3\sqrt{1+\tr V}\,D_p^{(p-1)/(2p)}e^{51pJ_p/80}.
}
Taking $(u,V)=(U_i,V_i)$ and applying \eqref{eq-wa-34}, since
$51/80<13/20$, proves the first estimate in \eqref{eq-wa-24}
for $|y|\le1$.

For $|y|>1$, in place of \eqref{eq-wa-18}, we 
rewrite $R_{i,1}$ in \cref{eq-wa-17} as 
\begin{equation}\label{eq:st-path}
\begin{aligned}
 R_{i,1}(h;u,V;y)
 ={}&\int_0^1
     \mathrm D_V\Psi_h(D^{(i-1)},u,V+t yy^\top)[yy^\top]\,\mathrm dt\\
 &+\int_0^1
     \mathrm D_u\Psi_h(D^{(i-1)},u+sy,V+yy^\top)[y]\,\mathrm ds\\
 &-\mathrm D_u\Psi_h(D^{(i-1)},u,V)[y]
  -\mathrm D_\Lambda\Psi_h(D^{(i-1)},u,V)[yy^\top].
\end{aligned}
\end{equation}
As in the case $|y|\leq 1$, we have $J_{p,0,t}\le J_p$ and $D_{p,t}\le D_p(1+2p|y|^2)$. 
For the second integral on the right-hand side of \cref{eq:st-path}, the matrix inverted in \(J_{p,s,1}\) is \(D^{(i-1)}+p(V+yy^\top)\), which dominates \(pyy^\top\), so
\[
 y^\top(D^{(i-1)}+pV+p yy^\top)^{-1}y\le 1/p.
\]
Young's inequality with parameter $1/16$ therefore gives
$J_{p,s,1}\le (17/16)J_p+17/p$ for $0\le s\le1$. 
Using the first two bounds of
\eqref{eq:st-der} (which have no $(1+\tr V)^{1/2}$ factor) and
\eqref{eq-wa-34}, the sum of the expected absolute values of the two integrals in
\eqref{eq:st-path} at $(U_i,V_i)$ is at most
\[
 C_p(|y|^2+|y|)(1+2p|y|^2)^{(p-1)/(2p)}\le C_p|y|^3,
\]
where we used $|y|>1$ in the last inequality.
By \eqref{eq:st-der},
\eqref{eq-wa-14a} and \eqref{eq-wa-34},
the expected absolute
values of the last two terms subtracted in \eqref{eq-wa-17}
are at most $C_p|y|$ and $C_p|y|^2$, again bounded further by $C_p|y|^3$ in the case $|y|>1$. This proves the first estimate
in \eqref{eq-wa-24} for all $y$.

Finally, we turn to $R_{i,2}$. Take $H=\Gamma_i$ and $\Lambda_t=D^{(i-1)}+t\Gamma_i$.
From \cref{eq-wa-17}, we have
\[
 R_{i,2}(h;u,V)=\int_0^1(1-t)\,
 \mathrm D_\Lambda^2\Psi_h(D^{(i-1)}+t\Gamma_i,u,V)[\Gamma_i,\Gamma_i]\,
 \mathrm dt.
\]
Since $I_d/2\preceq\Lambda_t\preceq D^{(i)}\preceq I_d$, applying the
last bound in \eqref{eq:st-der} and \eqref{eq-wa-34} gives the
second estimate in \eqref{eq-wa-24}.
\end{proof}

\section{Proof of the moderate deviation result}\label{sec:moderateproof}

\begin{proof}[Proof of \cref{eq:ball-md} assuming \cref{conj:linear-p}]
We follow the coupling argument in
\cite[proof of Theorem~4.2]{fang2023p}, with a modification to handle
the exponentially small bad-event probability in \cref{eq:conj-bad}.
Write $\Delta=\beta/\sqrt n$ and let $Z\sim N(0,I_d)$.
Throughout the proof, $C>0$ denotes an absolute constant that may change
from line to line, and $c>0$ is the constant in \cref{conj:linear-p}.
We assume that $\Delta(1+x)^3\le c_1<1$, where the absolute constant
$c_1>0$ will be chosen sufficiently small.

Let $f$ be the density of $|Z|$. Since $|Z|\ge |Z_1|$, where $Z_1$
is the first coordinate of $Z$, we have, for $s\ge0$,
\begin{equation}
 \mathbb P(|Z|>s)\ge\mathbb P(|Z_1|>s)
 =\sqrt{\frac2\pi}\int_s^\infty e^{-u^2/2}\,du
 \ge\sqrt{\frac2\pi}\,e^{-(1+s)^2/2}.
 \label{eq:fkmd-tail-lower}
\end{equation}
For $d\ge2$, \cite[Eq.~(7.24)]{fang2023p} gives
$f(s)/\mathbb P(|Z|>s)\le s$.
For $d=1$, the elementary Gaussian Mills ratio bound
$\int_s^\infty e^{-u^2/2}\,du\ge e^{-s^2/2}/(1+s)$ gives
$f(s)/\mathbb P(|Z|>s)\le1+s$.
Thus, for every $d\ge1$,
\begin{equation}
 \frac{f(s)}{\mathbb P(|Z|>s)}\le 1+s,\qquad s>0.
 \label{eq:fkmd-hazard}
\end{equation}
We claim that, for $x\ge0$ and $h>0$ with $h(1+x)\le1/2$,
\begin{equation}
 \frac{\mathbb P\bigl((x-h)_+\le |Z|\le x+h\bigr)}{\mathbb P(|Z|>x)}
 \le Ch(1+x).
 \label{eq:fkmd-shell}
\end{equation}
Indeed, using
$\frac{d}{ds}\log\mathbb P(|Z|>s)=-f(s)/\mathbb P(|Z|>s)$ and
\eqref{eq:fkmd-hazard}, we obtain
\[
 \begin{aligned}
 \frac{\mathbb P((x-h)_+\le |Z|\le x+h)}{\mathbb P(|Z|>x)}
 &=\exp\!\left\{\int_{(x-h)_+}^x\frac{f(s)}{\mathbb P(|Z|>s)}\,ds\right\}\\
 &\quad-\exp\!\left\{-\int_x^{x+h}\frac{f(s)}{\mathbb P(|Z|>s)}\,ds\right\}\\
 &\le e^{h(1+x)}-e^{-h(1+x+h)}
 \le Ch(1+x).
 \end{aligned}
\]
The last inequality uses $h(1+x)\le1/2$.

Fix an absolute constant $K\ge2$ and set
\begin{equation}
 p=K\left\{\log\frac e\Delta+(1+x)^2\right\}.
 \label{eq:fkmd-p-choice}
\end{equation}
In particular, $0<\Delta\le c_1<1$ and $p\ge1$.
By \eqref{eq:fkmd-tail-lower}, we have
\begin{equation}
 \frac{e^{-p}}{\mathbb P(|Z|>x)}
 \le\sqrt{\frac\pi2}\,
      \exp\!\left\{-K\log\frac e\Delta
                   -\left(K-\frac12\right)(1+x)^2\right\}
 \le\Delta.
 \label{eq:fkmd-markov-relative}
\end{equation}
Since $(1+x)^2\le\Delta^{-2/3}$ and
$\log(e/\Delta)\le C\Delta^{-2/3}$, the choice of $p$ gives
$p\Delta^2\le C\Delta^{4/3}$.
Consequently, if $c_1$ is chosen sufficiently small, then
\begin{equation}
 1\le p\le c\Delta^{-2}.
 \label{eq:fkmd-p-admissible}
\end{equation}
Using \eqref{eq:conj-bad} and
\eqref{eq:fkmd-tail-lower}, we obtain
\begin{equation}
 \frac{\mathbb P(\mathcal E_p^c)}{\mathbb P(|Z|>x)}
 \le C\exp\!\left\{-\frac{c}{\Delta^2}+\frac{(1+x)^2}{2}\right\}
 \le C\exp\!\left\{-\frac{c}{2\Delta^2}\right\}
 \le C\Delta,
 \label{eq:fkmd-bad-relative}
\end{equation}
where we used $(1+x)^2\le\Delta^{-2/3}$ and chose $c_1$ sufficiently small.

Using the coupling at the order $p$ chosen in \eqref{eq:fkmd-p-choice},
for every $h>0$, we have
\begin{equation}
 \begin{aligned}
 \bigl|\mathbb P(|T_n|>x)-\mathbb P(|Z|>x)\bigr|
 &\le\mathbb P\bigl((x-h)_+\le|Z_p|\le x+h\bigr)\\
 &\quad+\mathbb P\bigl(|T_n^{(p)}-Z_p|>h,\mathcal E_p\bigr)
       +\mathbb P(\mathcal E_p^c),
 \end{aligned}
 \label{eq:fkmd-comparison}
\end{equation}
where we used $T_n^{(p)}\stackrel{\mathrm d}=T_n$.
Moreover, Markov's inequality gives
\begin{equation}
 \mathbb P\bigl(|T_n^{(p)}-Z_p|>h,\mathcal E_p\bigr)
 \le\left(
 \frac{\bigl\|(T_n^{(p)}-Z_p)\ind_{\mathcal E_p}\bigr\|_{L^p}}{h}
 \right)^p.
 \label{eq:fkmd-markov}
\end{equation}
By \eqref{eq:conj-linear-p} and \eqref{eq:fkmd-p-admissible},
there is an absolute constant $A>0$ such that
\begin{equation}
 \bigl\|(T_n^{(p)}-Z_p)\ind_{\mathcal E_p}\bigr\|_{L^p}
 \le Ap\Delta.
 \label{eq:fkmd-low-d-moment}
\end{equation}
Take $h=eAp\Delta$. Then \eqref{eq:fkmd-markov} implies
\[
 \mathbb P\bigl(|T_n^{(p)}-Z_p|>h,\mathcal E_p\bigr)\le e^{-p}.
\]
To verify the condition $h(1+x)\le1/2$ for \eqref{eq:fkmd-shell}, observe that
\begin{equation}
 \begin{aligned}
 &\Delta(1+x)\left\{\log\frac e\Delta+(1+x)^2\right\}\\
 &\quad=\Delta(1+x)^3+\Delta(1+x)
       \left\{\log\frac e{\Delta(1+x)^3}+3\log(1+x)\right\}\\
 &\quad\le C\Delta(1+x)^3\log\frac e{\Delta(1+x)^3}
 \le Cc_1\log\frac e{c_1},
 \end{aligned}
 \label{eq:fkmd-shell-condition}
\end{equation}
where we used $\log(1+x)/(1+x)^2\le1/(2e)$ and
$0<\Delta(1+x)^3\le c_1<1$.
Therefore
\[
 h(1+x)=eAK\Delta(1+x)
 \left\{\log\frac e\Delta+(1+x)^2\right\}\le\frac12
\]
if $c_1$ is chosen sufficiently small.
Dividing \eqref{eq:fkmd-comparison} by $\mathbb P(|Z|>x)$ and applying
\eqref{eq:fkmd-shell}, \eqref{eq:fkmd-markov-relative}, and
\eqref{eq:fkmd-bad-relative}, we conclude that
\begin{equation}
 \begin{aligned}
 \left|\frac{\mathbb P(|T_n|>x)}{\mathbb P(|Z|>x)}-1\right|
 &\le Ch(1+x)+C\Delta\le Cp\Delta(1+x)+C\Delta\\
 &\le C\Delta(1+x)\left\{\log\frac e\Delta+(1+x)^2\right\}.
 \end{aligned}
 \label{eq:fkmd-low-d-final}
\end{equation}
Since $\Delta=\beta/\sqrt n$, this proves \cref{eq:ball-md}.
\end{proof}

\appendix
\section*{Appendix: Proof of \cref{lem:aux-multiplier}}
\refstepcounter{section}\label[singleappendix]{app:lemma3.5}

In this appendix, we give the technical proof of \cref{lem:aux-multiplier}. The main idea is to use a Taylor expansion and exploit the cancellation arising from the independence of the $X_i$'s. In particular, we expand an even moment and use successive applications of the fundamental theorem of calculus to represent each term as a sum over subsets $\mathcal K$ of indices (cf. \cref{eq-ad-07}). Then, for each fixed $\mathcal K$, we sum over the indices outside $\mathcal K$ before taking absolute values (see \cref{eq-ad-09}). This preserves the centered sum $\sum_{\ell\notin\mathcal K}(X_\ell-\E X_\ell)$. Finally, in \cref{eq-ad-22}, we bound the conditional $L^q$ norm of each matrix applied to this sum by a constant times its Hilbert--Schmidt norm, avoiding the extra factor of $\sqrt d$.

\begin{proof}[Proof of \cref{lem:aux-multiplier}]
Let $q$ be the smallest even integer with $q\ge p$.
Throughout the proof, $C$ denotes a positive constant
depending only on $p$ and $K$, which may vary from line to line.
Choose a smooth function $\chi:[0,\infty)\to[0,1]$ such that
$\chi=1$ on $[0,1/64]$ and $\chi=0$ on $[1/16,\infty)$.
For every symmetric matrix $M$, define
\[
g(M)=
\begin{cases}
\chi(\norm{M}_{\HS}^{2})
\bigl\{F(A,I_{d}+M)-F(A,I_{d})\bigr\},
& \norm{M}_{\HS}<\frac{1}{4},\\
0, & \norm{M}_{\HS}\ge\frac{1}{4}.
\end{cases}
\]
Since $g(\Xi)=F(A,I_{d}+\Xi)-F(A,I_{d})$ when
$\norm{\Xi}_{\HS}\le\frac{1}{8}$, it suffices to prove
\begin{equation}\label{eq-ad-02}
\E\abs{g(\Xi)S}^{q}\le C\rho^{q}.
\end{equation}
Expanding $S=\sum_{i=1}^{n}(X_{i}-\E X_{i})$, we obtain
\begin{equation}\label{eq-ad-06}
\E\abs{g(\Xi)S}^{q}
=\sum_{i_{1},\dots,i_{q}=1}^{n}
\E\prod_{r=1}^{q/2}
\bigl\langle
g(\Xi)(X_{i_{2r-1}}-\E X_{i_{2r-1}}),
g(\Xi)(X_{i_{2r}}-\E X_{i_{2r}})
\bigr\rangle.
\end{equation}

Fix a tuple $\boldsymbol{i}=(i_{1},\dots,i_{q})$ in
\eqref{eq-ad-06}, and let
$\mathcal{J}_{\boldsymbol{i}}=\{i_{1},\dots,i_{q}\}$
be the set of distinct indices appearing in this tuple.
For each $j\in\mathcal{J}_{\boldsymbol{i}}$, let $k_{j}$
denote its multiplicity.
Then $\sum_{j\in\mathcal{J}_{\boldsymbol{i}}}k_{j}=q$.
For this tuple, define
\[
\Psi_{\boldsymbol{i}}(M)
=\prod_{r=1}^{q/2}
\bigl\langle
g(M)(X_{i_{2r-1}}-\E X_{i_{2r-1}}),
g(M)(X_{i_{2r}}-\E X_{i_{2r}})
\bigr\rangle,
\]
where $M$ is a symmetric matrix.
Let $(X_{1}^{\prime},\dots,X_{n}^{\prime})$ be an independent
copy of $(X_{1},\dots,X_{n})$, and let 
\[
\Xi^{\prime}=\sum_{i=1}^{n}
\bigl\{X_{i}^{\prime}(X_{i}^{\prime})^{\top}
-\E(X_{i}X_{i}^{\top})\bigr\},
\qquad
\Delta_{i}=X_{i}X_{i}^{\top}
-X_{i}^{\prime}(X_{i}^{\prime})^{\top}.
\]
Then, we have
\begin{equation*}
\begin{aligned}
\Xi^{\prime}+\sum_{j\in\mathcal{J}_{\boldsymbol{i}}}\Delta_{j}
={}&\sum_{j\in\mathcal{J}_{\boldsymbol{i}}}
\bigl\{X_{j}X_{j}^{\top}-\E(X_{j}X_{j}^{\top})\bigr\}+\sum_{j\notin\mathcal{J}_{\boldsymbol{i}}}
\bigl\{X_{j}^{\prime}(X_{j}^{\prime})^{\top}
-\E(X_{j}X_{j}^{\top})\bigr\}.
\end{aligned}
\end{equation*}
By the independence of $X_{1},\dots,X_{n}$ and
$X_{1}^{\prime},\dots,X_{n}^{\prime}$, and the fact that
$X_{i}^{\prime}$ has the same distribution as $X_{i}$,
we obtain
\[
\E\Psi_{\boldsymbol{i}}(\Xi)
=\E\Psi_{\boldsymbol{i}}\Bigl(\Xi^{\prime}
+\sum_{j\in\mathcal{J}_{\boldsymbol{i}}}\Delta_{j}\Bigr).
\]
Hence, for any $\ell\in\mathcal{J}_{\boldsymbol{i}}$,
applying the fundamental theorem of calculus, we have
\[
\begin{aligned}
\E\Psi_{\boldsymbol{i}}(\Xi)
&=\E\Psi_{\boldsymbol{i}}\Bigl(\Xi^{\prime}
+\sum_{j\in\mathcal{J}_{\boldsymbol{i}}\setminus\{\ell\}}
\Delta_{j}\Bigr)+\E\biggl[
\Psi_{\boldsymbol{i}}\Bigl(\Xi^{\prime}
+\sum_{j\in\mathcal{J}_{\boldsymbol{i}}}\Delta_{j}\Bigr)
-\Psi_{\boldsymbol{i}}\Bigl(\Xi^{\prime}
+\sum_{j\in\mathcal{J}_{\boldsymbol{i}}\setminus\{\ell\}}
\Delta_{j}\Bigr)
\biggr]\\
&=\E\Psi_{\boldsymbol{i}}\Bigl(\Xi^{\prime}
+\sum_{j\in\mathcal{J}_{\boldsymbol{i}}\setminus\{\ell\}}
\Delta_{j}\Bigr)+\int_{0}^{1}\E\biggl[
\mathrm{D}\Psi_{\boldsymbol{i}}\Bigl(\Xi^{\prime}
+\sum_{j\in\mathcal{J}_{\boldsymbol{i}}\setminus\{\ell\}}
\Delta_{j}+t_{\ell}\Delta_{\ell}\Bigr)[\Delta_{\ell}]
\biggr]\,\mathrm{d}t_{\ell}.
\end{aligned}
\]
Applying this identity successively to all the remaining terms,
we obtain
\begin{equation}\label{eq-ad-07}
\E\Psi_{\boldsymbol{i}}(\Xi)
=\sum_{\mathcal{K}\subseteq\mathcal{J}_{\boldsymbol{i}}}
\int_{[0,1]^{\mathcal{K}}}
\E\biggl[
\mathrm{D}^{|\mathcal{K}|}\Psi_{\boldsymbol{i}}
\Bigl(\Xi^{\prime}+\sum_{j\in\mathcal{K}}t_{j}\Delta_{j}\Bigr)
[\Delta_{j}:j\in\mathcal{K}]
\biggr]
\prod_{j\in\mathcal{K}}\mathrm{d}t_{j},
\end{equation}
where the term on the right-hand side of \eqref{eq-ad-07}
corresponding to $\mathcal{K}=\varnothing$ is understood
as $\E\Psi_{\boldsymbol{i}}(\Xi^{\prime})$.

For $\mathcal K\subseteq\mathcal J_{\boldsymbol{i}}$ and
$t=(t_{j})_{j\in\mathcal{K}}\in[0,1]^{\mathcal{K}}$, put
\[
M_{\mathcal K}(t)=\Xi^{\prime}+\sum_{j\in\mathcal K}t_{j}\Delta_{j},
\qquad
\mathcal U=\{r\in\{1,\ldots,q\}:i_{r}\notin\mathcal K\}.
\]
Substituting \eqref{eq-ad-07} into \eqref{eq-ad-06}
and rearranging the sums, we obtain
\begin{equation}\label{eq-ad-09}
\begin{aligned}
&\E|g(\Xi)S|^{q}\\
&\quad=\sum_{\substack{\mathcal K\subseteq\{1,\ldots,n\}\\|\mathcal K|\le q}}
\sum_{\mathcal U\subseteq\{1,\ldots,q\}}
\sum_{\substack{i_{r}, \ r\notin\mathcal U:\\
                \{i_{r}:r\notin\mathcal U\}=\mathcal K}}
\int_{[0,1]^{\mathcal K}}
\E\biggl[\mathrm D^{|\mathcal K|}
 \biggl(\sum_{\substack{i_{r}\notin\mathcal K,\\r\in\mathcal U}}
 \Psi_{\boldsymbol{i}}\biggr)(M_{\mathcal K}(t))
 [\Delta_{j}:j\in\mathcal K]\biggr]\prod_{j\in\mathcal K}\mathrm{d}t_{j}.
\end{aligned}
\end{equation}
Fix $\mathcal K$, $\mathcal U$ and $(i_{r})_{r\notin\mathcal U}$. 
From the definition of $\Psi_{\boldsymbol{i}}(M)$, we have
\begin{equation}\label{eq-ad-11}
\begin{aligned}
&\sum_{\substack{i_{j}\notin\mathcal K,\\j\in\mathcal U}}
  \Psi_{\boldsymbol{i}}(M)=
\prod_{r=1}^{q/2}
\Biggl(
  \sum_{\substack{i_{j}\notin\mathcal K,\\
                  j\in\{2r-1,2r\}\cap\mathcal U}}
  \bigl\langle
    g(M)(X_{i_{2r-1}}-\E X_{i_{2r-1}}),
    g(M)(X_{i_{2r}}-\E X_{i_{2r}})
  \bigr\rangle
\Biggr).
\end{aligned}
\end{equation}
For each integrand in \cref{eq-ad-09},
we differentiate the right-hand side of \eqref{eq-ad-11} using the product
rule. 
Using $\sum_{\mathcal K_1,\ldots,\mathcal K_q}$ to denote the sum over all ordered partition $(\mathcal K_{1},\ldots,\mathcal K_{q})$ of
$\mathcal K$, with empty sets $\varnothing$ allowed, we have
\begin{equation}\label{eq-ad-24a}
\begin{aligned}
&\biggl|\E\biggl[
 \mathrm D^{|\mathcal K|}\biggl(\sum_{\substack{i_{r}\notin\mathcal K,\\r\in\mathcal U}}
 \Psi_{\boldsymbol{i}}\biggr)(M_{\mathcal K}(t))
 [\Delta_{j}:j\in\mathcal K]\biggr]\biggr|\\
&\quad=
\Biggl|
\sum_{\mathcal K_1,\ldots,\mathcal K_q}
\E\Biggl[
  \prod_{r=1}^{q/2}
  \sum_{\substack{i_j\notin\mathcal K\\
                  j\in\{2r-1,2r\}\cap\mathcal U}}
  \Bigl\langle
  \mathrm D^{|\mathcal K_{2r-1}|}g(M_{\mathcal K}(t))
  [\Delta_j:j\in\mathcal K_{2r-1}]
  (X_{i_{2r-1}}-\E X_{i_{2r-1}}),
\\
&\qquad\qquad\qquad\qquad\qquad\qquad\qquad\qquad\quad
  \phantom{\Bigl\langle}
  \mathrm D^{|\mathcal K_{2r}|}g(M_{\mathcal K}(t))
  [\Delta_j:j\in\mathcal K_{2r}]
  (X_{i_{2r}}-\E X_{i_{2r}})
  \Bigr\rangle
\Biggr]\Biggr|\\
&=
\Biggl|
\sum_{\mathcal K_1,\ldots,\mathcal K_q}
\E\Biggl[
  \prod_{r=1}^{q/2}
  \Bigl\langle
  \mathrm D^{|\mathcal K_{2r-1}|}g(M_{\mathcal K}(t))
  [\Delta_j:j\in\mathcal K_{2r-1}]
  \sum_{\ell\in I_{2r-1}}(X_\ell-\E X_\ell),
\\
&\qquad\qquad\qquad\qquad\qquad
  \phantom{\Bigl\langle}
  \mathrm D^{|\mathcal K_{2r}|}g(M_{\mathcal K}(t))
  [\Delta_j:j\in\mathcal K_{2r}]
  \sum_{\ell\in I_{2r}}(X_\ell-\E X_\ell)
  \Bigr\rangle
\Biggr]\Biggr|
\\
&\quad\le
\sum_{\mathcal K_1,\ldots,\mathcal K_q}
\E\Biggl[
  \prod_{r=1}^{q}
  \Bigl|
    \mathrm D^{|\mathcal K_r|}g(M_{\mathcal K}(t))
    [\Delta_j:j\in\mathcal K_r]
    \sum_{\ell\in I_r}(X_\ell-\E X_\ell)
  \Bigr|
\Biggr],
\end{aligned}
\end{equation}
where, for each position $j$, $I_j=\{i_j\}$ if $j\notin\mathcal U$
and $I_j=\{1,\ldots,n\}\setminus\mathcal K$ if $j\in\mathcal U$ and we used Cauchy--Schwarz in the last inequality.

Let $\mathscr F_{\mathcal U}=\sigma(X_{1}^{\prime},\ldots,X_{n}^{\prime},
(X_{i_{r}})_{r\notin\mathcal U})$.
Since $M_{\mathcal K}(t)$ and $(\Delta_{j})_{j\in\mathcal K}$ are
$\mathscr F_{\mathcal U}$-measurable, so are the resulting matrices
at $M=M_{\mathcal K}(t)$.
Also, the vectors $(X_{\ell})_{\ell\notin\mathcal K}$ are independent of
$\mathscr F_{\mathcal U}$. For any $\mathscr F_{\mathcal U}$-measurable
matrix $B$, we have
\[
\begin{aligned}
\sum_{\ell\notin\mathcal K}\E\bigl[|B(X_{\ell}-\E X_{\ell})|^{2}
 \mid\mathscr F_{\mathcal U}\bigr]
 &=\operatorname{tr}\biggl(B\Bigl(\sum_{\ell\notin\mathcal K}
 \operatorname{Cov}(X_{\ell})\Bigr)B^{\top}\biggr)
 \le K\|B\|_{\HS}^{2},\\
|B(X_{\ell}-\E X_{\ell})|&\le 2K\rho\|B\|_{\HS}.
\end{aligned}
\]
Thus, applying \cref{lem:aux-concentration} conditionally gives
\begin{equation}\label{eq-ad-22}
\biggl\{\E\biggl[\biggl|B\sum_{\ell\notin\mathcal K}
(X_{\ell}-\E X_{\ell})\biggr|^{q}\,\biggm|\,\mathscr F_{\mathcal U}\biggr]\biggr\}^{1/q}
\le C\bigl(\sqrt{qK}+2qK\rho\bigr)\|B\|_{\HS}\le C\|B\|_{\HS}.
\end{equation}
Applying conditional H\"older's inequality to \cref{eq-ad-24a}, we obtain (recall that $k_j=\#\{r\notin\mathcal U:i_r=j\}$ is the multiplicity
of $j$ in $(i_1,\ldots,i_q)$)
\begin{equation}\label{eq-ad-24}
\begin{aligned}
&\biggl|\E\biggl[
 \mathrm D^{|\mathcal K|}\biggl(\sum_{\substack{i_{r}\notin\mathcal K,\\r\in\mathcal U}}
 \Psi_{\boldsymbol{i}}\biggr)(M_{\mathcal K}(t))
 [\Delta_{j}:j\in\mathcal K]\biggr]\biggr|\\
&\ \le\sum_{\mathcal K_{1},\ldots,\mathcal K_{q}}
 \E\Biggl[\prod_{r\notin\mathcal U}
 \Bigl|\mathrm D^{|\mathcal K_{r}|}g(M_{\mathcal K}(t))[\Delta_{j}:j\in\mathcal K_{r}](X_{i_{r}}-\E X_{i_{r}})\Bigr|\\
&\hspace{35pt}\times
 \prod_{r\in\mathcal U}\biggl\{\E\biggl[
 \Bigl|\mathrm D^{|\mathcal K_{r}|}g(M_{\mathcal K}(t))[\Delta_{j}:j\in\mathcal K_{r}]\sum_{\ell\notin\mathcal K}(X_{\ell}-\E X_{\ell})\Bigr|^{q}
 \,\biggm|\,\mathscr F_{\mathcal U}\biggr]\biggr\}^{1/q}\Biggr]\\
&\ \le C\sum_{\mathcal K_{1},\ldots,\mathcal K_{q}}
 \E\biggl[\prod_{r=1}^{q}\bigl\|\mathrm D^{|\mathcal K_{r}|}g(M_{\mathcal K}(t))[\Delta_{j}:j\in\mathcal K_{r}]\bigr\|_{\HS}
 \prod_{j\in\mathcal K}|X_{j}-\E X_{j}|^{k_{j}}\biggr],
\end{aligned}
\end{equation}
where  the second inequality follows from \eqref{eq-ad-22} and $|Bx|\le\|B\|_{\HS}|x|$.

For any ordered partition $(\mathcal K_{1},\ldots,\mathcal K_{q})$ of
$\mathcal K$, with empty sets allowed, and any $t\in[0,1]^{\mathcal K}$,
we claim that
\begin{equation}\label{eq-ad-20a}
\begin{aligned}
&\E\biggl[
\prod_{r=1}^{q}
\Bigl\|\mathrm{D}^{|\mathcal{K}_{r}|}g(M_{\mathcal{K}}(t))
[\Delta_{j}:j\in\mathcal{K}_{r}]\Bigr\|_{\HS}
\prod_{\ell\in\mathcal{K}}
\abs{X_{\ell}-\E X_{\ell}}^{k_{\ell}}
\biggr]\\
&\quad\le C\rho^{q-|\mathcal{K}|}
\prod_{\ell\in\mathcal{K}}
\bigl(\rho^{k_{\ell}-1}\E\abs{X_{\ell}}^{3}\bigr).
\end{aligned}
\end{equation}
We first use \cref{eq-ad-20a} to conclude \cref{eq-ad-02}.
For fixed $\mathcal K$, there are $q^{|\mathcal K|}$ ordered
partitions. 
On the right-hand side of \cref{eq-ad-09}, there are at most $(1+|\mathcal K|)^q$ choices of $\mathcal U$
and $(i_r)_{r\notin\mathcal U}$ together. Since $|\mathcal K|\le q$,
both factors can be absorbed into $C$. Using
$\rho^{k_j-1}\le1$ for $j\in\mathcal K$ and the fact that
$[0,1]^{\mathcal K}$ has volume one, we obtain from
\eqref{eq-ad-09}, \eqref{eq-ad-24} and \eqref{eq-ad-20a} that
\[
 \E|g(\Xi)S|^q
 \le C\sum_{\substack{\mathcal K\subseteq\{1,\ldots,n\}\\
                       |\mathcal K|\le q}}
       \rho^{q-|\mathcal K|}\prod_{j\in\mathcal K}\E|X_j|^3
 \le C\left(\rho+\sum_{j=1}^n\E|X_j|^3\right)^q
 \le C\rho^q.
\]
This proves
\eqref{eq-ad-02} assuming \eqref{eq-ad-20a}.

It remains to prove \eqref{eq-ad-20a}.
The key is to use \cref{lem:aux-matrix} to deduce the derivative bound \cref{eq-ad-17}.
When $\norm{M}_{\HS}\le\frac{1}{4}$, we have
$\frac{3}{4}I_{d}\preceq I_{d}+M\preceq\frac{5}{4}I_{d}$.
By \eqref{eq-ac-03} and \eqref{eq-ac-06}, we have
\[
\begin{aligned}
\norm{F(A,I_{d}+M)-F(A,I_{d})}_{\HS}
&\le C\norm{M}_{\HS},\\
\norm{F(A,I_{d}+M)}_{\op}^{2}
&=\norm{(I_{d}+M)^{-1}}_{\op}\le\frac{4}{3}.
\end{aligned}
\]
For every integer $1\le j\le q$ and symmetric matrices
$H_{1},\dots,H_{j}$, \eqref{eq-ac-01} therefore gives
\begin{align}\label{eq-ad-07c}
\begin{aligned}
   &\Bigl\|\mathrm{D}_{Q}^{j}F(A,I_{d}+M)
[H_{1},\dots,H_{j}]\Bigr\|_{\HS}\\
&\quad\le
\Bigl\|\mathrm{D}_{Q}^{j}F(A,I_{d}+M)
[H_{1},\dots,H_{j}]F(A,I_{d}+M)^{-1}\Bigr\|_{\HS}
\norm{F(A,I_{d}+M)}_{\op}\\
&\quad\le C\prod_{\ell=1}^{j}\norm{H_{\ell}}_{\HS}.
\end{aligned} 
\end{align}
Moreover, 
by the chain rule and the Cauchy--Schwarz inequality, we have
\begin{align}\label{eq-ad-07d}
    \Bigl|\mathrm{D}^{j}\bigl(\chi(\norm{M}_{\HS}^{2})\bigr)
[H_{1},\dots,H_{j}]\Bigr|
\le C\prod_{\ell=1}^{j}\norm{H_{\ell}}_{\HS},
\qquad 1\le j\le q,
\end{align}
where we use the boundedness of the derivatives of the fixed function $\chi$, the fact that $\chi^{(k)}(u)=0$ for $u\ge1/16$ and $k\ge1$, and
\[
\begin{aligned}
&\mathrm{D}(\norm{M}_{\HS}^{2})[H_{1}]
=2\langle M,H_{1}\rangle_{\HS},\quad
\mathrm{D}^{2}(\norm{M}_{\HS}^{2})[H_{1},H_{2}]
=2\langle H_{1},H_{2}\rangle_{\HS},\\
&\mathrm{D}^{j}(\norm{M}_{\HS}^{2})=0,\quad j\ge3.
\end{aligned}
\]
Combining \eqref{eq-ac-03}, \eqref{eq-ad-07c} and
\eqref{eq-ad-07d}, and applying the product rule to the
definition of $g$, we obtain
\begin{equation}\label{eq-ad-08}
\begin{aligned}
\norm{g(M)}_{\HS}
&\le C\min\{1,\norm{M}_{\HS}\},\\
\norm{\mathrm{D}^{j}g(M)[H_{1},\dots,H_{j}]}_{\HS}
&\le C\prod_{\ell=1}^{j}\norm{H_{\ell}}_{\HS},
\qquad 1\le j\le q.
\end{aligned}
\end{equation}
Consequently, for any ordered partition $(\mathcal{K}_{1},\dots,\mathcal{K}_{q})$ of $\mathcal{K}$, with empty sets allowed, we have
\begin{align}\label{eq-ad-08a}
    \begin{aligned}
\prod_{r=1}^{q}
\Bigl\|\mathrm{D}^{|\mathcal{K}_{r}|}g(M)
[\Delta_{j}:j\in\mathcal{K}_{r}]\Bigr\|_{\HS}
&\le C^{q}
\prod_{\substack{1\le r\le q:\\\mathcal{K}_{r}=\varnothing}}
\min\{1,\norm{M}_{\HS}\}
\prod_{\substack{1\le r\le q:\\\mathcal{K}_{r}\ne\varnothing}}
\prod_{j\in\mathcal{K}_{r}}\norm{\Delta_{j}}_{\HS}\\
&=C^{q}\min\{1,\norm{M}_{\HS}\}^{
\sum_{r=1}^{q}\ind_{\{\mathcal{K}_{r}=\varnothing\}}}
\prod_{j\in\mathcal{K}}\norm{\Delta_{j}}_{\HS}\\
&\le C\min\{1,\norm{M}_{\HS}\}^{q-|\mathcal{K}|}
\prod_{j\in\mathcal{K}}\norm{\Delta_{j}}_{\HS},
\end{aligned}
\end{align}
where we used the inequality 
\[
\sum_{r=1}^{q}\ind_{\{\mathcal{K}_{r}=\varnothing\}}
=q-\sum_{r=1}^{q}\ind_{\{\mathcal{K}_{r}\ne\varnothing\}}
\ge q-\sum_{r=1}^{q}|\mathcal{K}_{r}|
=q-|\mathcal{K}|.
\]
Moreover, we can write
\[
\begin{aligned}
M_{\mathcal{K}}(t)
&=\sum_{j\notin\mathcal{K}}
\bigl\{X_{j}^{\prime}(X_{j}^{\prime})^{\top}
-\E(X_{j}X_{j}^{\top})\bigr\}+\sum_{j\in\mathcal{K}}
\bigl\{t_{j}X_{j}X_{j}^{\top}
+(1-t_{j})X_{j}^{\prime}(X_{j}^{\prime})^{\top}
-\E(X_{j}X_{j}^{\top})\bigr\}.
\end{aligned}
\]
Thus, by the triangle inequality and
$|\mathcal{K}|\le q$, we obtain
\begin{align}\label{eq-ad-08b}
    \norm{M_{\mathcal{K}}(t)}_{\HS}
\le\Bigl\|\sum_{j\notin\mathcal{K}}
\bigl\{X_{j}^{\prime}(X_{j}^{\prime})^{\top}
-\E(X_{j}X_{j}^{\top})\bigr\}\Bigr\|_{\HS}
+2qK^{2}\rho^{2}.
\end{align}
Substituting \eqref{eq-ad-08b} into \eqref{eq-ad-08a}, we have
\begin{equation}\label{eq-ad-17}
\begin{aligned}
&\prod_{r=1}^{q}
\Bigl\|\mathrm{D}^{|\mathcal{K}_{r}|}g(M_{\mathcal{K}}(t))
[\Delta_{j}:j\in\mathcal{K}_{r}]\Bigr\|_{\HS}\\
&\quad\le C\biggl(
\Bigl\|\sum_{j\notin\mathcal{K}}
\bigl\{X_{j}^{\prime}(X_{j}^{\prime})^{\top}
-\E(X_{j}X_{j}^{\top})\bigr\}\Bigr\|_{\HS}
+\rho^{2}\biggr)^{q-|\mathcal{K}|}
\prod_{j\in\mathcal{K}}\norm{\Delta_{j}}_{\HS}.
\end{aligned}
\end{equation}
Since
\[
\begin{aligned}
\sum_{j\notin\mathcal{K}}
\E\norm{X_{j}^{\prime}(X_{j}^{\prime})^{\top}
-\E(X_{j}X_{j}^{\top})}_{\HS}^{2}
&\le\sum_{j=1}^{n}\E\abs{X_{j}}^{4}
\le K^{2}\rho^{2},\\
\norm{X_{j}^{\prime}(X_{j}^{\prime})^{\top}
-\E(X_{j}X_{j}^{\top})}_{\HS}
&\le2K^{2}\rho^{2},
\end{aligned}
\]
by Lemma~\ref{lem:aux-concentration} and $0<\rho\le1$, we have
\[
\biggl\{\E\Bigl\|\sum_{j\notin\mathcal{K}}
\bigl\{X_{j}^{\prime}(X_{j}^{\prime})^{\top}
-\E(X_{j}X_{j}^{\top})\bigr\}\Bigr\|_{\HS}^{q}
\biggr\}^{1/q}
\le C\bigl(\sqrt{q}K\rho+2qK^{2}\rho^{2}\bigr)
\le C\rho,
\]
and hence
\begin{equation}\label{eq-ad-18}
\E\biggl(
\Bigl\|\sum_{j\notin\mathcal{K}}
\bigl\{X_{j}^{\prime}(X_{j}^{\prime})^{\top}
-\E(X_{j}X_{j}^{\top})\bigr\}\Bigr\|_{\HS}
+\rho^{2}\biggr)^{q-|\mathcal{K}|}
\le C\rho^{q-|\mathcal{K}|}.
\end{equation}
For $1\le\ell\le n$ and $1\le k\le q$, using Jensen's and
H\"older's inequalities and the fact that $X_{\ell}^{\prime}$ is an
independent copy of $X_{\ell}$, we obtain
\begin{equation}\label{eq-ad-19}
\begin{aligned}
&\E\bigl[\abs{X_{\ell}-\E X_{\ell}}^{k}
         \norm{\Delta_{\ell}}_{\HS}\bigr]\\
&\quad\le 2^{k-1}\E\Bigl[
  \bigl(\abs{X_{\ell}}^{k}+\abs{\E X_{\ell}}^{k}\bigr)
  \bigl(\abs{X_{\ell}}^{2}+\abs{X_{\ell}^{\prime}}^{2}\bigr)
  \Bigr]\\
&\quad= 2^{k-1}\Bigl\{
  \E\abs{X_{\ell}}^{k+2}
  +\E\abs{X_{\ell}}^{k}\E\abs{X_{\ell}}^{2}
  +2\abs{\E X_{\ell}}^{k}\E\abs{X_{\ell}}^{2}
  \Bigr\}\\
&\quad\le 2^{k+1}\E\abs{X_{\ell}}^{k+2}
  \le C\rho^{k-1}\E\abs{X_{\ell}}^{3},
\end{aligned}
\end{equation}
where the last inequality follows from $\abs{X_{\ell}}\le K\rho$.
Combining \eqref{eq-ad-17}, \eqref{eq-ad-18}, \eqref{eq-ad-19} and using independence between $X'$ and $X$, we obtain
\begin{equation}\label{eq-ad-20}
\begin{aligned}
&\E\biggl[
\prod_{r=1}^{q}
\Bigl\|\mathrm{D}^{|\mathcal{K}_{r}|}g(M_{\mathcal{K}}(t))
[\Delta_{j}:j\in\mathcal{K}_{r}]\Bigr\|_{\HS}
\prod_{\ell\in\mathcal{K}}
\abs{X_{\ell}-\E X_{\ell}}^{k_{\ell}}
\biggr]\\
&\quad\le
C\E\biggl(
\Bigl\|\sum_{j\notin\mathcal{K}}
\bigl\{X_{j}^{\prime}(X_{j}^{\prime})^{\top}
-\E(X_{j}X_{j}^{\top})\bigr\}\Bigr\|_{\HS}
+\rho^{2}\biggr)^{q-|\mathcal{K}|}
\prod_{\ell\in\mathcal{K}}
\E\bigl[\abs{X_{\ell}-\E X_{\ell}}^{k_{\ell}}
\norm{\Delta_{\ell}}_{\HS}\bigr]\\
&\quad\le C\rho^{q-|\mathcal{K}|}
\prod_{\ell\in\mathcal{K}}
\bigl(\rho^{k_{\ell}-1}\E\abs{X_{\ell}}^{3}\bigr).
\end{aligned}
\end{equation}
This proves \eqref{eq-ad-20a} and completes the proof.

\end{proof}

\begingroup
\interlinepenalty=10000
\raggedright
\bibliographystyle{plainnat}
\bibliography{reference}
\endgroup
\end{document}